\documentclass[12pt,reqno,a4paper]{amsart}
\date{24th December 2026}

\usepackage{amsmath,amsfonts,amsthm,amssymb,amsxtra,enumerate,mathtools,mathabx}
\usepackage[normalem]{ulem}
\usepackage[utf8]{inputenc}
\usepackage[T1]{fontenc}
\usepackage{lmodern}
\ifdefined\XeTeXversion
	\usepackage{dsfont}
	\let\mathbbm\mathds
\else
	\usepackage{bbm}
\fi
\usepackage{mathrsfs}
\usepackage{enumerate}
\usepackage{comment}
\usepackage{placeins}
\usepackage{pgfplots}
\pgfplotsset{compat=newest}
\usepgfplotslibrary{fillbetween}
\usepackage{csquotes}
\usepackage{tikz}
\usetikzlibrary{arrows.meta, positioning}

\usepackage{float}

\usepackage{blindtext}

\makeatletter

\newtheorem{theorem}{Theorem}[section]
\newtheorem{maintheorem}{Theorem}

\newtheorem{proposition}[theorem]{Proposition}
\newtheorem{lemma}[theorem]{Lemma}

\newtheorem{corollary}[theorem]{Corollary}
\theoremstyle{definition}

\newtheorem{example}[theorem]{Example}

\theoremstyle{remark}

\newtheorem{remark}[theorem]{Remark}

\numberwithin{equation}{section}

\newcommand{\HH}{\mathcal H}

\newcommand{\Chat}{\widehat{\C}}
\newcommand{\1}{\mathbbm{1}}

\newcommand{\C}{\mathbb{C}}

\newcommand{\dd}{\, \mathrm{d}}
\newcommand{\eps}{\varepsilon}
\renewcommand{\epsilon}{\varepsilon}
\newcommand{\e}{\mathrm{e}}
\newcommand{\ii}{\mathrm{i}}

\newcommand{\loc}{{\rm loc}}

\newcommand{\N}{\mathbb{N}}
\newcommand{\norm}[2][]{{\left\|#2\right\|_{#1}}}

\renewcommand{\phi}{\varphi}
\newcommand{\R}{\mathbb{R}}

\newcommand{\sclp}[2][]{{\left\langle#2\right\rangle} _{#1}}

\newcommand{\T}{\mathbb{T}}

\newcommand{\Gs}{\mathcal{G}}

\DeclareMathOperator{\dist}{dist}

\DeclareMathOperator{\dom}{dom}
\DeclareMathOperator{\im}{Im}
\DeclareMathOperator{\ran}{ran}
\DeclareMathOperator{\re}{Re}

\DeclareMathOperator{\supp}{supp}
\DeclareMathOperator{\sgn}{sgn}

\newcommand{\BOop}[1][q]{L_{#1}}

\usetikzlibrary{decorations.markings}

\tikzset{
	mid arrow/.style={
		decoration={
			markings,
			mark= at position 0.50 with {\arrow{>}} 
		},
		postaction=decorate
	}
}

\tikzset{
	rev mid arrow/.style={
		decoration={
			markings,
			mark= at position 0.5 with {\arrow{<}} 
		},
		postaction=decorate
	}
}
\let\oldtocsection=\tocsection
\let\oldtocsubsection=\tocsubsection
\let\oldtocsubsubsection=\tocsubsubsection
\renewcommand{\tocsection}[2]{\hspace{0em}\oldtocsection{#1}{#2}}
\renewcommand{\tocsubsection}[2]{\hspace{0.75cm}\oldtocsubsection{#1}{#2}}
\renewcommand{\tocsubsubsection}[2]{\hspace{2em}\oldtocsubsubsection{#1}{#2}}

\usepackage{hyperref}
\begin{document}

\begin{abstract}
	We establish an inverse scattering transform for the Benjamin–Ono equation under the sole assumption that the initial data belong to $L^2(\mathbb R;\mathbb R)$. Our treatment of the direct scattering problem includes the construction of Jost solutions and a distorted Fourier transform for the associated Lax operator. We also prove modified soliton resolution in $H^s(\mathbb R; \mathbb R)$ for all $s\geq 0$.
\end{abstract}

\title[Direct and inverse scattering for the Benjamin--Ono equation
]
{Direct and inverse scattering\\ for the Benjamin--Ono equation}

\author[Rupert L. Frank]{Rupert L. Frank}
\address[Rupert L. Frank]{Mathematisches Institut, Ludwig-Maximilians-Universit\"at M\"unchen, Theresienstr. 39, 80333 M\"unchen, Germany, and Munich Center for Quantum Science and Technology, Schellingstr. 4, 80799 M\"unchen, Germany}
\email{r.frank@lmu.de}

\author[Larry Read]{Larry Read}
\address[Larry Read]{Laboratoire de mathématiques d’Orsay, CNRS, Université Paris-Saclay, 91405 Orsay, France}
\email{larry.read@universite-paris-saclay.fr}
\subjclass[2020]{37K15, 35P25, 37K40}

\maketitle
\vspace{-19pt}

\setcounter{tocdepth}{1}	

\phantomsection
\addcontentsline{toc}{part}{Overview}

\tableofcontents    

\section{Introduction}

We study direct and inverse scattering for the Benjamin--Ono Lax operator
\begin{align*}
	\BOop=-\ii\partial_x-C_+q\quad \text{in } L^2_+(\R)\,.
\end{align*}
Here $L^2_+(\R)$ denotes the Hardy space on the real line, that is, the subspace of $L^2(\R)$ consisting of functions whose Fourier transforms are supported in $[0,\infty)$, and $C_+$ denotes the orthogonal projection in $L^2(\R)$ onto $L^2_+(\R)$. Throughout, we assume that $q$ is real-valued and that
\[
	q\in L^2(\R)\,.
\]
Under this assumption, it is well known that $L_q$ can be defined as a self-adjoint, lower semi-bounded operator in $L^2_+(\R)$; see for example \cite{badreddine_orbital_2025}.

Our interest in the operator $L_q$ comes from the Benjamin--Ono equation, given by
\begin{equation}\label{eqn:BOeqn}
	\partial_t q=H \partial_{x}^2 q-2q\partial_x q\,,
\end{equation}
where $H=\ii(1-2C_+)$ denotes the Hilbert transform.

The Benjamin--Ono equation arose in the study of long internal waves in stratified fluids of great depth. Benjamin \cite{benjamin_internal_1967} and Davis and Acrivos \cite{davis_solitary_1967} studied solitary waves in this setting, and Ono \cite{ono_algebraic_1975} derived the time-dependent equation \eqref{eqn:BOeqn}.

Matsuno \cite{matsuno_exact_1979} gave an explicit formula for the $N$-soliton solutions (see also \cite{Case79,chen_lee_pereira_algebraic_1979,joseph_multisoliton_1977,meiss_pereira_internal_1978}). In 1979, Nakamura \cite{nakamura_backlund_1979} and, independently, Bock and Kruskal \cite{bock_two-parameter_1979} identified $L_q$ as the Lax operator for \eqref{eqn:BOeqn}.

In 1983, Fokas and Ablowitz \cite{fokas_inverse_1983} proposed using the Lax pair to solve the initial value problem via the inverse scattering transform. They introduced Jost solutions for $\BOop$ and identified the associated scattering data. It remained to prove, under explicit conditions on the potential, that the Jost solutions exist with the prescribed asymptotics and that the scattering coefficients have the required behaviour at zero energy. Kaup and Matsuno \cite{kaup_inverse_1998} extended this analysis to nongeneric potentials, including the multisolitons. Miller and Wetzel \cite{miller_direct_2016} computed the scattering data explicitly for a class of rational potentials.

The most complete rigorous treatment of the direct problem in this framework is due to Wu \cite{wu_simplicity_2016,wu_jost_2017}. For real potentials satisfying suitable decay assumptions, but with no restriction on their size, Wu proved existence and uniqueness of the Jost solutions, constructed the scattering data, and established their asymptotics at both zero and high energy.

For the inverse problem, Fokas and Ablowitz \cite{fokas_inverse_1983} proposed recovering the potential from the scattering data by solving a nonlocal Riemann--Hilbert problem. Anderson and Taflin \cite{anderson_benjamin-ono_1985} derived a power series for the inverse transform. Coifman and Wickerhauser \cite{coifman_scattering_1990} used a regularised version of the inverse scattering transform to solve the initial value problem for real initial data that, together with their first two derivatives, are small in suitable weighted $L^1$ norms.

\emph{We construct an inverse scattering transform for arbitrary real $L^2$ initial data. This scattering transform is a homeomorphism onto the space of scattering data and linearises the Benjamin--Ono flow.}

Independently of inverse scattering, Killip, Laurens and Vi\c{s}an \cite{killip_sharp_2023} proved global well-posedness of \eqref{eqn:BOeqn} in $H^s(\R)$ for every $s>-1/2$. Their proof combines conservation laws and commuting flows from the Benjamin--Ono hierarchy with techniques from dispersive PDE and harmonic analysis, in particular a new gauge transformation. For earlier results on the line, see \cite{koch_local_2003,tao_global_2004,burq_benjaminono_2007,ionescu_global_2007,talbut_conservation_2021}. For the sharp well-posedness result in the periodic setting, we refer to G\'erard, Kappeler, and Topalov \cite{GKT} and the references therein.

In a different direction, G\'erard achieved a major conceptual breakthrough by finding an explicit formula for the Benjamin--Ono flow \cite{gerard_explicit_2023}. His formula expresses the solution at any given time directly in terms of the initial potential and its Lax operator, without first computing the scattering data. Extensions of this formula to initial data of low regularity and to the Benjamin--Ono hierarchy appeared in \cite{chen_explicit_2025,pan_tian_2026} and \cite{killip_sharp_2023,gerard_he_hierarchy_2026}, respectively. The explicit formula has also been used to study the zero-dispersion limit \cite{chen_explicit_2025,gassot_explicit_survey_2026}.

A principal application of G\'erard's formula is to soliton resolution. The soliton resolution conjecture predicts that, at large times, a solution separates into solitons travelling at different speeds and radiation that evolves according to the linearised equation. Gassot, G\'erard, and Miller \cite{gassot_soliton_resolution_2026} proved this for sufficiently regular and decaying initial data, with finitely many solitons and convergence in $H^1(\R)$. Pan and Tian \cite{pan_tian_2026} obtained a corresponding result in $H^s(\R)$ for $s>-1/2$ under a spatial decay assumption. For a local version in moving windows with arbitrary real $L^2(\R)$ initial data, see Badreddine, Killip and Vi\c{s}an \cite{badreddine_asymptotic_2026}.

Without a decay assumption, the radiation need not be asymptotic in $L^2$ to any solution of the linearised equation. This can happen even for smooth $L^2$ initial data for which the Lax operator has just one negative eigenvalue \cite[Theorem~1.11]{pan_tian_2026}. Moreover, if there are infinitely many solitons, their sum need not belong to $L^2(\R)$ for any $t\in\R$.

\emph{We prove modified soliton resolution for arbitrary real initial data in $H^s(\R)$, $s\geq0$. The modification consists in multiplying the positive-frequency part of the free radiation by a time-independent phase determined by the initial data. The soliton part is the reflectionless solution with the same discrete scattering data.}

In the next section we describe our results in more detail.

\section{Description of results}\label{sec:mainres}

Let $q\in L^2(\R;\R)$. The essential spectrum of $\BOop$ is $[0,\infty)$ \cite[Proposition~3.2]{killip_sharp_2023}. Wu's identity (Lemma~\ref{lem:qeigenfuncinprod}) implies that $\BOop$ has no positive eigenvalues and that its negative eigenvalues $\lambda_j$ are simple.

\subsection*{Spectral theory}

We show that, at any nonzero energy, a solution of the eigenvalue equation tending to zero at both infinities belongs to $L^2$, irrespective of its rate of decay (Theorem~\ref{thm:fixptdecay}). At positive energies the only such solution is therefore zero.

In Section~\ref{sec:lap} we use this fact to obtain boundary values of the resolvent on either side of $(0,\infty)$ as operators from $L^1_+$ to $L^\infty$. Here the subscript $+$ indicates Fourier support in $[0,\infty)$. This limiting absorption principle implies pure absolute continuity on $(0,\infty)$ (Theorem~\ref{thm:nosc-current}) and hence the absence of singular continuous spectrum. Pure absolute continuity was previously established by Pan and Tian \cite[Theorem~1.7]{pan_tian_2026} for $q\in H^s(\R)$, $s>-1/2$. We give a self-contained proof for $s=0$.

Proofs of the limiting absorption principle in one dimension often assume integrability of the potential at infinity, as in \cite[Chapters~4 and~5]{yafaev_mathematical_2010} and \cite{frank_read_cm_2025}. To work with square-integrable potentials, we use the splitting
\begin{align*}
	\BOop=(D-q)+C_-q\,,\qquad D=-\ii\partial_x\,,\quad C_-= 1-C_+\,.
\end{align*}
We can then express the resolvent in terms of the two operators (see~\eqref{eq:resolventformula}--\eqref{eq:backgroundcomplement})
\begin{align*}
	(D-k)^{-1}C_-\qquad\text{and}\qquad (D-q-k)^{-1}\,.
\end{align*}
Since $C_-$ projects onto negative frequencies, the first operator is holomorphic across $(0,\infty)$. To obtain boundary values of the second operator, we set
\begin{align}\label{draft:eq:phase}
	a(x):=\exp\left(\ii\int_0^x q(y)\dd y\right)\,,
\end{align}
so that, for $k\notin\R$,
\begin{align*}
	(D-q-k)^{-1}=a(D-k)^{-1}a^{-1}\,,\qquad |a|=1\,.
\end{align*}

The choice of the lower limit in \eqref{draft:eq:phase} fixes the normalisation of our generalised eigenfunctions, which we call \emph{Jost solutions}. For each $\lambda>0$ and either choice of sign, there is a unique bounded, locally absolutely continuous solution $m_\e(\lambda\pm0\ii)$ of
\[
	-\ii\partial_x m_\e-C_+(qm_\e)=\lambda m_\e
\]
satisfying
\[
	m_\e(x,\lambda\pm0\ii)-a(x)\e^{\ii\lambda x}\to0\qquad\text{as }x\to\mp\infty\,.
\]
The two solutions are related by
\[
	m_\e(\lambda+0\ii)=\Gamma(\lambda)m_\e(\lambda-0\ii)
\]
with a unimodular constant $\Gamma(\lambda)$, called the \emph{scattering matrix}.

If $q\in L^1(\R)$, dividing by $a(\mp\infty)$ gives the usual normalisation of $m_\e(\lambda\pm0\ii)$ (Remark~\ref{rem:wucomparison}). For general $q$ the limits need not exist.

The Jost solutions define the \emph{distorted Fourier transform}
\[
	(\Phi h)(\lambda)=\frac1{\sqrt{2\pi}}\int_\R h(x)\overline{m_\e(x,\lambda-0\ii)}\dd x\,.
\]
For $q=0$ this is just the usual unitary Fourier transform $\widehat h$.

Initially defined on $L^1_+(\R)\cap L^2_+(\R)$, $\Phi$ extends to a surjective partial isometry from $L^2_+(\R)$ to $L^2(0,\infty)$ which diagonalises the absolutely continuous part of $\BOop$ (Theorem~\ref{thm:meFT-current}).

For earlier work on the distorted Fourier transform, see \cite{anderson_benjamin-ono_1985,coifman_scattering_1990}. Blackstone, Gassot, G\'erard and Miller \cite{blackstone_rational_2025} introduced a distorted Fourier transform for potentials satisfying $q,xq\in L^2(\R)$ and formulated a corresponding Plancherel identity.

For $-1/2<s<0$, Pan and Tian constructed Jost solutions and the corresponding distorted Fourier transforms for $q\in H^s(\R)$ assuming either $\langle x\rangle^\sigma q\in H^s(\R)$ for some $\sigma>1/2$ \cite[Sections~8.3 and~8.4]{pan_tian_2026} or $q\in L^1(\R)$ \cite[Lemma~5.4]{pan_tian_gases_2026}.

\subsection*{Direct scattering}

The continuous part of the scattering data is the function
\begin{equation*}
	\beta=\sqrt{2\pi}\,\ii\Phi(C_+q)\in L^2(0,\infty)\,.
\end{equation*}
This definition has a simple spectral interpretation. If $\nu$ denotes the spectral measure of $\BOop$ associated with $C_+q$, then
\[
	\dd\nu(\lambda)=2\pi\sum_{j\geq 1}|\lambda_j|\delta_{\lambda_j}(\mathrm{d}\lambda)+\frac1{2\pi}\1_{(0,\infty)}(\lambda)|\beta(\lambda)|^2\dd\lambda\,.
\]
A possible eigenvalue at zero makes no contribution. Taking the total mass of this measure gives the trace formula
\begin{equation}
	\label{eq:traceformulaintro}
	\|q\|_2^2=4\pi\sum_{j\geq 1}|\lambda_j|+\frac1\pi\int_0^\infty|\beta(\lambda)|^2\dd\lambda\,.
\end{equation}
In particular, the negative eigenvalues are summable. Taking moments gives the higher order trace formulas in Lemma~\ref{lem:higher-trace-identities}, originally suggested in \cite{kaup_inverse_1998}.

A second interpretation of $\beta$ comes from the \emph{inhomogeneous Jost function}
\[
	m_1(k)=1+(\BOop-k)^{-1}C_+q\,,\qquad k\in\rho(\BOop)\,.
\]
Here $\rho(\BOop)$ denotes the resolvent set of $\BOop$. In Section \ref{sec:jostinhom-current}, we prove that $m_1$ has boundary values on both sides of the positive axis for almost every $\lambda>0$. The proof uses Carleson's maximal theorem for the Fourier transform. The existence of these boundary values for arbitrary $L^2$-potentials appears to be new.

For almost every $\lambda>0$, the jump of $m_1$ across the positive half-line is given by
\begin{equation*}\label{draft:eq:jump}
	m_1(\lambda+0\ii)-m_1(\lambda-0\ii)=\beta(\lambda)m_\e(\lambda-0\ii)\,.
\end{equation*}
Conversely, $m_1$ determines the dependence of $m_\e$ on the energy through the identity
\begin{equation}\label{draft:eq:jost-differential}
	\partial_\lambda\bigl(\e^{-\ii\lambda x}m_\e(x,\lambda-0\ii)\bigr)=\frac{\overline{\beta(\lambda)}}{2\pi\ii\lambda}\e^{-\ii\lambda x}m_1(x,\lambda-0\ii)\,.
\end{equation}
The condition at high energy is $\e^{-\ii\lambda x}m_\e(x,\lambda-0\ii)\to a(x)$ uniformly in $x$. We prove these assertions in Sections~\ref{sec:jostinhom-current} and~\ref{sec:highenergyL2}. We also show there that $|\beta|$ determines the scattering matrix by
\[
	\Gamma(\lambda)=\exp\left(\frac{\ii}{2\pi}\int_\lambda^\infty\frac{|\beta(\mu)|^2}{\mu}\dd \mu\right),\qquad \lambda>0\,.
\]

The discrete part of the scattering data consists of the negative eigenvalues $\lambda_j$, discussed above, as well as the numbers $\gamma_j$, called \emph{norming constants}. The latter appear in the regular term of the Laurent expansion of $m_1$ at $\lambda_j$. With an appropriate normalisation of the eigenfunction $\phi_j$, we prove in Section~\ref{sec:expansionevs} that
\begin{equation}\label{draft:eq:laurent}
	m_1(x,k)=-\frac{\phi_j(x)}{k-\lambda_j}-\ii(x+\gamma_j)\phi_j(x)+O_{H^1}(|k-\lambda_j|)\,,\qquad \im\gamma_j=-\frac1{2\lambda_j}\,.
\end{equation}

\subsection*{Inverse scattering}

We now come to the main question of this paper. \emph{Which functions $\beta$ and which collections of numbers $\{\lambda_j,\gamma_j\}_j$ occur as scattering data for $L^2$-potentials, and how do they determine the potential $q$?}

The (surprisingly simple) answer to the first question is that the conditions we have already encountered are sufficient. Namely, $\beta$ is an arbitrary complex-valued function in $L^2(0,\infty)$, the $\lambda_j$ form a strictly increasing, finite or infinite sequence of negative numbers with $\sum_{j\geq 1}|\lambda_j|<\infty$, and the $\gamma_j$ are arbitrary complex numbers subject to $\im\gamma_j=-1/(2\lambda_j)$. The sequence of eigenvalues may also be empty.

We denote the set of these data by $\mathrm{S}_{\mathrm{data}}$, and extend finite sequences of pairs $(\lambda_j,\gamma_j)$ by zeros. Convergence in $\mathrm{S}_{\mathrm{data}}$ means convergence of the scattering coefficients in $L^2(0,\infty)$, of the eigenvalue sequences in $\ell^1$, and of $\gamma_j^{(n)}$ to $\gamma_j$ for every $j$ such that $\lambda_j<0$.

One of the main results of our paper is that, with this topology, the map
\begin{align*}
	q\mapsto\bigl(\beta,\{\lambda_j,\gamma_j\}_{j\geq1}\bigr)
\end{align*}
is a homeomorphism from $L^2(\R;\R)$ onto $\mathrm{S}_{\mathrm{data}}$ (Theorem~\ref{inv:thm:main}).

To recover $q$ from its scattering data, we use the spectral expansion (see~\eqref{inv:eq:source})
\begin{align}\label{draft:eq:source}
	C_+q=\sum_{j\geq1}\phi_j+\frac{1}{2\pi\ii}\int_0^\infty\beta(\lambda)m_\e(\lambda-0\ii)\dd\lambda\,,
\end{align}
where the series and the integral converge in $L^2_+(\R)$. Since $q=2\re C_+q$, it suffices to determine the functions $\phi_j$ and $m_\e(\lambda-0\ii)$. The key observation is that these same functions occur in the spectral representation of $m_1$ (see~\eqref{inv:eq:linear}),
\begin{align*}
	m_1(x,k)=1+\sum_{j\geq 1}\frac{\phi_j(x)}{\lambda_j-k}+\frac1{2\pi\ii}\int_0^\infty\frac{\beta(\lambda)m_\e(x,\lambda-0\ii)}{\lambda-k}\dd\lambda\,.
\end{align*}
For fixed $x$, we combine this formula with \eqref{draft:eq:jost-differential} and \eqref{draft:eq:laurent} to obtain the \emph{inverse equations}, a system of linear equations for $m_\e(x,\cdot-0\ii)$ and the numbers $\phi_j(x)$. As the phase $a(x)$ in the high-energy condition depends on $q$, we initially treat it as a parameter. For $\beta\in C_c^\infty(0,\infty)$ and finitely many negative eigenvalues, we solve this system using the resolvent of a self-adjoint operator.

We denote the resulting candidates for $m_\e(x,\lambda-0\ii)$ and $\phi_j(x)$ by $N(x,\lambda;a)$ and $\Psi_j(x;a)$, respectively. The spectral expansion \eqref{draft:eq:source} of $C_+q$ suggests setting
\[
	Q(x,a)=\sum_{j\geq 1}\Psi_j(x;a)+\frac1{2\pi\ii}\int_0^\infty\beta(\lambda)N(x,\lambda;a)\dd\lambda\,.
\]
We then solve for the phase and recover the potential by
\begin{align*}
	a'(x)=2\ii\re Q(x,a(x))\,a(x)\,,\qquad a(0)=1\,,\qquad q(x)=2\re Q(x,a(x))\,.
\end{align*}

For general scattering data we obtain existence by approximation and compactness, and prove uniqueness by comparing the Jost functions of two potentials with the same scattering data.

\subsection*{Time evolution}

Fokas and Ablowitz \cite{fokas_inverse_1983} observed that the Benjamin--Ono flow preserves the eigenvalues, translates the norming constants at constant speeds, and multiplies the scattering coefficient by an explicit phase. To work with arbitrary $L^2$ initial data, we normalise $a$ by $a(0)=1$. The price to pay for this choice is that the evolution of our scattering coefficient is much less explicit.

Let $q(t)$ be the solution of \eqref{eqn:BOeqn} with initial value $q_0\in L^2(\R;\R)$ \cite{ionescu_global_2007}, and denote its scattering coefficient by $\beta_t$, with $\beta=\beta_0$. Then
\begin{equation}\label{draft:eq:beta-evolution}
	\beta_t(\lambda)=\e^{\ii t\lambda^2+\ii\theta_{q_0}(t)}\beta(\lambda)\,,\qquad \theta_{q_0}(t)=\lim_{R\to\infty}\int_0^R\bigl(q_0(x)-q(t,x)\bigr)\dd x\,.
\end{equation}
We show that the limit exists for every $t$, even when the two half-line integrals do not exist separately. In Section~\ref{sec:timeevolution} we also show that $\theta_{q_0}(t)$ depends continuously on $(q_0,t)$. When $q_0$ and $q(t)$ belong to Wu's weighted class, normalisation at $+\infty$ removes this phase (Remark~\ref{rem:timewu}).

For general $L^2$ data, we remove the phase by choosing a reference time on each orbit with $\beta\ne0$ (Lemma~\ref{lem:passagetime}). This replaces $\beta$ by a coefficient $b$ with $|b|=|\beta|$ and gives the following form of the inverse scattering transform.

\begin{maintheorem}\label{thm:intro-homeomorphism}
	There is a homeomorphism $\mathscr{S}\colon L^2(\R;\R)\to\mathrm{S}_{\mathrm{data}}$ such that, if
	\[
		\mathscr{S}(q_0)=\bigl(b,\{\lambda_j,\gamma_j\}_{j\geq1}\bigr),
	\]
	then the solution of \eqref{eqn:BOeqn} with initial value $q_0$ is given, for every $t\in\R$, by
	\[
		q(t)= \mathscr{S}^{-1}\bigl(\e^{\ii t\lambda^2}b(\lambda),\{\lambda_j,\gamma_j+2t\lambda_j\}_{j\geq1}\bigr).
	\]
	Moreover, \eqref{eq:traceformulaintro} holds with $q$ and $\beta$ replaced by $q_0$ and $b$, respectively.
\end{maintheorem}

Theorem~\ref{thm:intro-homeomorphism} is proved in Section~\ref{sec:passagetime}.

We turn to soliton resolution. Recall that the solution of the linearised Benjamin--Ono equation with initial value $v\in L^2(\R;\R)$ is given by $2\re(\e^{\ii tD^2}C_+v)$.

\begin{maintheorem}
	\label{thm:intro-soliton-resolution}
	Let $s\geq0$ and $q_0\in H^s(\R;\R)$. Denote by $q(t)$ the solution of \eqref{eqn:BOeqn} with initial value $q_0$ and by $q_{\mathrm{sol}}(t)$ the reflectionless solution with the same initial discrete scattering data. Then there exist $u_\pm\in H^s_+(\R)$ such that
	\begin{align*}
		\lim_{t\to\pm\infty}\norm[H^s]{q(t)-q_{\mathrm{sol}}(t)-2\re\bigl(a_{q_0}\e^{\ii tD^2}u_\pm\bigr)}=0\,,
	\end{align*}
	where $a_{q_0}$ is the phase defined in \eqref{draft:eq:phase}.
\end{maintheorem}

In terms of the scattering coefficient $\beta$ and scattering matrix $\Gamma$ of $q_0$, the profiles $u_\pm$ are given by
\begin{align}\label{eq:sr-profiles}
		\widehat u_-(\lambda):=\frac{\beta(\lambda)}{\ii\sqrt{2\pi}}\,,\qquad \widehat u_+(\lambda):=\,\frac{\overline{\Gamma(\lambda)}\beta(\lambda)}{\ii\sqrt{2\pi}},\qquad \lambda>0\,.
\end{align}

For each pair $(\lambda_j,\gamma_j)$ in the discrete scattering data of $q_0$, let $q_j$ be the corresponding one-soliton solution. If there are only finitely many negative eigenvalues, we may replace $q_{\mathrm{sol}}(t)$ in the theorem by $\sum_{j\geq 1} q_j(t)$. If there are infinitely many, this sum need not belong to $L^2(\R)$ for any $t$. By Remark~\ref{rem:sr-tail} we still have
\begin{align*}
	\lim_{N\to\infty}\lim_{|t|\to\infty}\bigg\|q_{\mathrm{sol}}(t)-\sum_{j=1}^N q_j(t)\bigg\|_{H^s}=0\,.
\end{align*}
For this order of limits, see also \cite[Theorem~1.3]{gassot_gerard_infinite_2026} and \cite[Theorem~1.9]{pan_tian_2026}. Under the additional assumption $q_0\in L^1(\R)$, a decomposition into the full soliton series and free radiation was obtained in \cite[Theorem~1.3]{pan_tian_gases_2026}.

Theorem~\ref{thm:intro-soliton-resolution} is proved in Section~\ref{sec:soliton-resolution}.

\newpage

\part{Spectral theory}

In this part we construct a distorted Fourier transform for the Lax operator $\BOop$ and show that its spectrum is purely absolutely continuous on $(0,\infty)$. The main step is the proof of a limiting absorption principle.

Unless otherwise specified, we assume throughout this part that
\begin{align*}
	q\in L^2(\R;\R)\,.
\end{align*}

\section{Eigenfunctions}\label{sec:eigenfunctions}

By \cite[Proposition~3.2]{killip_sharp_2023}, the Lax operator $\BOop=-\ii\partial_x-C_+q$ is self-adjoint on $L^2_+(\R)$ with domain $H^1_+(\R)$ and essential spectrum $[0,\infty)$. In particular, the graph norm of $\BOop$ is equivalent to the $H^1$ norm. 

Our first result is that a qualitative vanishing property for generalised eigenfunctions forces a quantitative $L^2$ property.

\begin{theorem}\label{thm:fixptdecay}
	Let $\lambda\in \R\backslash\{0\}$ and let $\psi\in L^\infty (\R)$ be locally absolutely continuous with 
	\begin{align*}
		-\ii\psi'-C_+(q\psi)=\lambda \psi\,\quad \text{in }\R
	\end{align*}
	and $\psi(x)\rightarrow 0$ as $|x|\rightarrow \infty$. Then $\psi\in H^1_+(\R)$. Moreover:
	\begin{itemize}
		\item[(a)] If $\lambda>0$, then 
		\begin{align}\label{eqn:embedeigenfunctionasympt}
			\psi(x)=o(|x|^{-1/2})\quad \text{as}\quad |x|\rightarrow\infty\,.
		\end{align}
		\item[(b)] If $\lambda<0$, then 
		\begin{align}\label{eqn:eigenweightedregularity}
			x\psi(x)+\frac{\ii}{2\pi \lambda}\int_\R q(y)\psi(y)\dd y \in H^1_+(\R)\,.
		\end{align}
		In particular,
		\begin{align}\label{eqn:eigenfncasymptot}
			\psi(x)=-\frac{\ii}{2\pi \lambda x}\int_\R q(y)\psi(y)\dd y+o(|x|^{-1}) \quad \text{as}\quad |x|\rightarrow\infty\,.
		\end{align}
	\end{itemize}
\end{theorem}

This theorem, which does not cover the case $\lambda=0$, will be enough for our purposes. It appears to us that eigenfunctions corresponding to an eigenvalue zero can decay much slower. We do not investigate this further.

We have proved a result similar to Theorem \ref{thm:fixptdecay} in the CCM setting in \cite[Theorem 3.1]{frank_read_cm_2025} and now explain how to adapt the underlying idea to the present BO setting.

\begin{proof}
	\emph{Step 1.} Suppose first that $\lambda>0$. With $C_{-}=1-C_{+}$, we rewrite the eigenvalue equation as
	\begin{align*}
		(-\ii\psi'-q\psi-\lambda\psi)+C_{-}(q\psi)=(-\ii\psi'-\lambda\psi)-C_+(q\psi)=0 \,.
	\end{align*}
	Taking
	\begin{align*}
		a(x)= \exp\left(\ii \int_0^x q(y)\dd y\right)\,,
	\end{align*}
	we obtain 
	\begin{align}\label{eqn:psiequationAE}
		(a^{-1}\e^{-\ii\lambda x}\psi)'=-\ii a^{-1}\e^{-\ii\lambda x} C_{-}q\psi\,.
	\end{align}

	Now introduce $u\in H^1(\R)$ through
	\begin{align*}
		u(x):=\widetilde{G}_\lambda\ast (q\psi)\,,\qquad \widetilde{G}_\lambda(x)\coloneqq \frac{1}{2\pi}\int_{-\infty}^0\frac{\e^{\ii x\xi}}{\xi-\lambda}\dd\xi\,,
	\end{align*}
	so that 
	\begin{align*}
		-\ii u'-\lambda u=C_{-}(q\psi)\,,
	\end{align*}
	and 
	\begin{align}\label{eqn:uequationAE}
		(a^{-1}\e^{-\ii\lambda x}u)'=-\ii q a^{-1} \e^{-\ii \lambda x}u+\ii \e^{-\ii \lambda x} a^{-1}C_{-}q\psi\,.
	\end{align}

	Combining \eqref{eqn:psiequationAE} and \eqref{eqn:uequationAE} gives
	\begin{align*}
		(a^{-1}\e^{-\ii\lambda x}(\psi+u))'=-\ii a^{-1}\e^{-\ii\lambda x} q u\,.
	\end{align*}
	The right-hand side belongs to $L^1(\R)$. Since $\psi$ and $u$ vanish at infinity, we have two different representations
	\begin{align*}
		\psi(x)+u(x)=-\ii\int_{-\infty}^x\frac{a(x)}{a(y)}\e^{\ii\lambda (x-y)}q(y)u(y)\dd y=\ii\int_{x}^\infty\frac{a(x)}{a(y)}\e^{\ii\lambda (x-y)}q(y) u(y)\dd y\,,
	\end{align*}
	and so 
	\begin{align*}
		|\psi(x)|\leq |u(x)|+\int_{|y|>|x|}|q(y) u(y)|\dd y \,.
	\end{align*}

	\emph{Step 2.} First note some properties of $\widetilde{G}_\lambda$. For $f\in L^2(\R)$, Plancherel's theorem gives
	\begin{align}\label{eqn:GtildeL2L2map}
		\|\widetilde{G}_\lambda\ast f\|_2\leq \lambda^{-1}\|f\|_2\,,
	\end{align}
	and $\|\widetilde{G}_\lambda\|_2^2=(2\pi\lambda)^{-1}$. Integration by parts gives
	\begin{align*}
		|\widetilde{G}_\lambda(x)|\leq \frac{1}{\pi \lambda |x|}\,,\qquad\widetilde{G}_\lambda(x)=\frac{\ii}{2\pi\lambda  x}-\frac{\ii}{2\pi  x}\int_{-\infty}^0\frac{\e^{\ii x\xi}}{(\xi-\lambda)^2}\dd\xi\,.
	\end{align*}

	For $R>0$, set
	\begin{align*}
		M(R):=\sup_{|x|>R}|\psi(x)|\,,\qquad Q(R):=\|q\|_{L^2(|y|>R)}\,,\qquad F(R):=\|\psi\|_{L^2(|y|<R)}\,.
	\end{align*}
	We split $u=u_{0,R}+u_{1,R}$, with
	\begin{align*}
		u_{0,R}(x):= \int_{|y|<R/2}\widetilde{G}_\lambda(x-y) q(y)\psi(y)\dd y\,,\\
		u_{1,R}(x):= \int_{|y|\geq R/2}\widetilde{G}_\lambda(x-y) q(y)\psi(y)\dd y\,.
	\end{align*}
	For $|x|>R$ and $|y|<R/2$, we have $|x-y|>|x|/2$, so that 
	\begin{align*}
		|u_{0,R}(x)|\leq \frac{2\|q\|_2 F(R/2)}{\pi\lambda|x|}\,.
	\end{align*}
	Applying Cauchy--Schwarz and \eqref{eqn:GtildeL2L2map}, respectively,
	\begin{align*}
		\|u_{1,R}\|_\infty\leq \|\widetilde G_\lambda\|_2 Q(R/2)M(R/2)\,,\qquad \|u_{1,R}\|_{2}\leq \lambda^{-1}Q(R/2) M(R/2)\,.
	\end{align*}

	Set 
	\begin{align*}
		A(R):=\int_{|y|>R}\frac{|q(y)|}{|y|}\dd y\,.
	\end{align*}
	Then
	\begin{align*}
		\int_{|y|>R}|q(y)u_{0,R}(y)|\dd y\leq \frac{2\|q\|_2 F(R/2)A(R)}{\pi\lambda}\,,
	\end{align*}
	and 
	\begin{align*}
		\int_{|y|>R}|q(y)u_{1,R}(y)|\dd y\leq Q(R)\|u_{1,R}\|_2\leq \lambda^{-1}Q(R)Q(R/2) M(R/2)\,.
	\end{align*}

	Combining these estimates, we arrive at 
	\begin{align}\label{eqn:Mdecaybound}
		M(R)\leq C Q(R/2)M(R/2) +CF(R/2)(R^{-1}+A(R)) \,,
	\end{align}
	where we can take $C$ to depend only on $\lambda$ and $\|q\|_2$.

	We will use that $R^{-1}+A(R)$ belongs to $L^2(R_0,\infty)$ for any $R_0>0$. Indeed, changing variables $x=Ry$ and applying Minkowski's inequality, we obtain
	\begin{align*}
		\|A\|_{L^2(R_0,\infty)}&=\left(\int_{R_0}^\infty\left(\int_{|y|>1}|q(Ry)|\frac{\dd y}{|y|}\right)^2\dd R\right)^{1/2}\\
		&\leq\int_1^\infty\left(\int_{R_0}^\infty|q(Ry)|^2\dd R\right)^{1/2}\frac{\dd y}{y}+\int_1^\infty\left(\int_{R_0}^\infty|q(-Ry)|^2\dd R\right)^{1/2}\frac{\dd y}{y}\\
		&\leq\bigl(\|q\|_{2}+\|q\|_{2}\bigr)\int_1^\infty\frac{\dd y}{y^{3/2}}\leq 4\|q\|_2\,.
	\end{align*}

	\emph{Step 3.} To prove that $\psi\in L^2(\R)$, it suffices to establish that $M\in L^2(R_0,\infty)$ for some $R_0>0$, since
	\begin{align*}
		\int_\R|\psi(x)|^2\dd x\leq 2R_0\|\psi\|_{L^\infty(\R)}^2+2\int_{R_0}^\infty M(R)^2\dd R\,.
	\end{align*}

	Choose $R_0>0$ such that $CQ(R/2)\leq 1/4$ for $R\geq R_0$. Squaring \eqref{eqn:Mdecaybound} then gives
	\begin{align*}
		M(R)^2\leq \frac{1}{8}M(R/2)^2 +2C^2F(R/2)^2(R^{-1}+A(R))^2\,.
	\end{align*}
	For $L>R_0$, integration and rescaling give 
	\begin{align*}
		\int_{R_0}^L M(R/2)^2\dd R\leq 2\int_{R_0/2}^{L/2}M(R)^2\dd R\leq R_0\|\psi\|_\infty^2+2\int_{R_0}^L M(R)^2\dd R\,.
	\end{align*}
	Integrating the squared inequality and absorbing the rescaled term gives
	\begin{align*}
		\int_{R_0}^L M(R)^2\dd R\leq \frac{R_0}{4}\|\psi\|_\infty^2+4C^2\int_{R_0}^L F(R/2)^2(R^{-1}+A(R))^2\dd R\,.
	\end{align*}

	Since 
	\begin{align*}
		F(R/2)^2\leq F(R_0)^2+2\int_{R_0}^RM(T)^2\dd T\,, 
	\end{align*}
	we have 
	\begin{align*}
		\int_{R_0}^L M(R)^2\dd R&\leq \frac{R_0}{4}\|\psi\|_\infty^2+4C^2F(R_0)^2\int_{R_0}^L (R^{-1}+A(R))^2\dd R\\
		&\qquad +8C^2\int_{R_0}^L(R^{-1}+A(R))^2\left(\int_{R_0}^R M(T)^2\dd T\right)\dd R\,.
	\end{align*}
	Applying Gr\"onwall's inequality,
	\begin{align*}
		\int_{R_0}^L M(R)^2\dd R&\leq  \left(\frac{R_0}{4}\|\psi\|_\infty^2+4C^2F(R_0)^2\int_{R_0}^L (R^{-1}+A(R))^2\dd R\right)\\
		&\qquad \times\exp\left(8C^2\int_{R_0}^L(R^{-1}+A(R))^2\dd R\right).
	\end{align*}   
	Since $A\in L^2(R_0,\infty)$ by Step 2, letting $L\rightarrow\infty$ gives $M\in L^2(R_0,\infty)$ and hence $\psi\in L^2(\R)$. The eigenvalue equation then gives $\psi\in H^1_+(\R)$.

	The decay \eqref{eqn:embedeigenfunctionasympt} follows from the monotonicity of $M$:
	\begin{align*}
		RM(R)^2\leq 2\int_{R/2}^R M(s)^2\dd s\,,
	\end{align*}
	where the right-hand side goes to zero as $R\rightarrow\infty$.

	\medskip

	\emph{Step 4.} Suppose now that $\lambda<0$. Using $q\psi\in L^2(\R)$, define $v\in H^1_+(\R)$ by
	\begin{align*}
		v:=G_\lambda\ast (q\psi)\,,\qquad G_\lambda(x)\coloneqq \frac{1}{2\pi}\int_0^\infty \frac{\e^{\ii x\xi}}{\xi-\lambda}\dd\xi\,. 
	\end{align*}
	Then we have 
	\begin{align*}
		(-\ii\partial_x-\lambda)(\psi-v)=0\,,
	\end{align*}
	and, since both vanish at infinity, it follows that $\psi=v=G_\lambda\ast (q\psi)$. Thus, $\psi\in H^1_+(\R)$ and $q\psi\in L^1(\R)$.

	As in Step 2, integration by parts and Plancherel give
	\begin{align*}
		\|G_\lambda\|_2^2\leq \frac{1}{2\pi |\lambda|}\,,\qquad |G_\lambda(x)|\leq \frac{1}{\pi|\lambda||x|}\,.
	\end{align*}
	With $M$ and $Q$ as in Step 2, this gives
	\begin{align*}
		M(R)&=\sup_{|x|>R}|\psi(x)|\\
		&\leq \sup_{|x|>R}\left( \int_{|y|<R/2}|G_\lambda(x-y)q(y)\psi(y)|\dd y+\int_{|y|\geq R/2}|G_\lambda(x-y)q(y)\psi(y)|\dd y\right)\\
		&\leq \frac{2\|q\|_2\|\psi\|_2}{\pi|\lambda |R}+\|G_\lambda\|_2Q(R/2)M(R/2)\,.
	\end{align*}

	Choose $R_0>0$ large enough so that $\|G_\lambda\|_2Q(R_0)\leq 1/4$ and take $R_n= 2^nR_{0}$. For $n\geq 1$, it follows that
	\begin{align*}
		R_nM(R_n)\leq \frac{1}{2}R_{n-1}M(R_{n-1})+\frac{2\|q\|_2\|\psi\|_2}{\pi|\lambda|}
	\end{align*}
	Iterating this, we obtain
	\begin{align*}
		R_nM(R_n)\leq 2^{-n}R_0 M(R_0)+\frac{2\|q\|_2\|\psi\|_2}{\pi|\lambda|}\sum_{j=0}^{n-1}2^{-j}\leq R_0\|\psi\|_\infty+\frac{4\|q\|_2\|\psi\|_2}{\pi|\lambda|}\,.
	\end{align*}
	For $R_n<R<R_{n+1}$, we have $RM(R)\leq 2R_nM(R_n)$ by monotonicity. Hence, 
	\begin{align*}
		\sup_{|x|>R_0}|x\psi(x)|\leq \sup_{R>R_0}RM(R)\leq 2R_0\|\psi\|_\infty+\frac{8\|q\|_2\|\psi\|_2}{\pi|\lambda|}\,.
	\end{align*}

	\medskip
	\emph{Step 5.} Finally, we determine the leading term of $\psi$ at infinity for $\lambda<0$. Integration by parts in the definition of $G_\lambda$ gives
	\begin{align*}
		xG_\lambda(x)=-\frac{\ii}{2\pi\lambda}-\frac{\ii}{2\pi}\int_0^\infty\frac{\e^{\ii x\xi}}{(\xi-\lambda)^2}\dd\xi=-\frac{\ii}{2\pi\lambda}-\ii(G_\lambda\ast G_\lambda)(x).
	\end{align*}
	Using $\psi=G_\lambda\ast (q\psi)$,
	\begin{align*}
		x\psi(x)&=\int_\R(x-y)G_\lambda(x-y)q(y)\psi(y)\dd y+\int_\R G_\lambda(x-y)yq(y)\psi(y)\dd y\\
		&=-\frac{\ii}{2\pi\lambda}\int_\R q(y)\psi(y)\dd y-\ii(G_\lambda*G_\lambda*(q\psi))(x)+(G_\lambda*(xq\psi))(x).
	\end{align*}
	Substituting $G_\lambda*(q\psi)=\psi$, we obtain
	\begin{align*}
		x\psi+\frac{\ii}{2\pi\lambda}\int_\R q(y)\psi(y)\dd y=G_\lambda*(xq\psi)-\ii G_\lambda*\psi=G_\lambda*(xq\psi-\ii\psi).
	\end{align*}
	By Step 4, $\psi\in L^2$, $q\psi\in L^1$ and $xq\psi\in L^2$. Since convolution with $G_\lambda$ maps $L^2$ to $H^1_+$, this proves \eqref{eqn:eigenweightedregularity} and the asymptotics \eqref{eqn:eigenfncasymptot} follow directly. 
\end{proof} 

Finally, we recall Wu's eigenfunction identity.

\begin{lemma}[\cite{wu_jost_2017,badreddine_orbital_2025}]\label{lem:qeigenfuncinprod}
	If $\phi$ is an $L^2_+(\R)$ eigenfunction of $\BOop$ with corresponding eigenvalue $\lambda$, then 
	\begin{align*}
		|\sclp{q,\phi}|^2=-2\pi\lambda\|\phi\|_2^2\,.
	\end{align*}
\end{lemma}
Wu proved this for $q$ in weighted $L^2$ spaces \cite{wu_jost_2017}. Badreddine, Killip and Vi\c{s}an extended it to $q\in H^s(\R)$ for all $s>-1/2$ in \cite{badreddine_orbital_2025}. 

Lemma~\ref{lem:qeigenfuncinprod} excludes positive eigenvalues and implies that every negative eigenvalue is simple.

\section{The limiting absorption principle}\label{sec:lap}	
We write
\begin{align*}
	L^1_+(\R):=\{h\in L^1(\R):\widehat h(\xi)=0\text{ for }\xi<0\}\,.
\end{align*}
Our aim is to show that the resolvent of $\BOop$ extends to a bounded operator from $L^1_+$ to $L^\infty$ and that, as such, it admits boundary values on either side of the positive~real~axis.

The free and perturbed resolvents,
\begin{align*}
	R_0(k):=(\BOop[0]-k)^{-1}\,,\qquad R(k):=(\BOop-k)^{-1}\,,
\end{align*}
are initially defined on $L^2_+$ for $k\in\C\setminus[0,\infty)$ and $k\in\rho(\BOop)$, respectively. We recall the resolvent identity
\begin{align}\label{eq:freeresolventformula}
	R(k)=R_0(k)+R_0(k)C_+(1-qR_0(k)C_+)^{-1}qR_0(k)\,.
\end{align}
For $k\in\C\setminus[0,\infty)$, we have $k\in\rho(\BOop)$ if and only if $1-qR_0(k)C_+$ is invertible on $L^2$, in which case \eqref{eq:freeresolventformula} holds. See \cite[Section 0.3]{yafaev_mathematical_2010}.

To obtain boundary values on the positive axis, we use the same splitting as in the proof of Theorem~\ref{thm:fixptdecay},
\begin{align}\label{eq:gaugesplitting}
	\BOop-k=D-k-C_+q=(D-q-k)+C_-q\,,
\end{align}
where $D=-\ii\partial_x$ and $C_-=1-C_+$. For $k\notin\R$, we denote the free and background resolvents on $L^2(\R)$ by
\begin{align}\label{eq:backgroundresolvent}
	T_0(k):=(D-k)^{-1}\,,\qquad T(k):=(D-q-k)^{-1}\,.
\end{align}
The splitting \eqref{eq:gaugesplitting} gives another resolvent identity on $L^2_+$,
\begin{align}\label{eq:resolventformula}
	R(k)=T(k)-T(k)C_-(1+qT(k)C_-)^{-1}qT(k)
\end{align}
To see the advantage of this second resolvent identity, we write
\begin{align}\label{eq:backgroundcomplement}
	T(k)C_-=T_0(k)C_-+T(k)qT_0(k)C_-\,.
\end{align}
Since $C_-$ projects onto negative frequencies, $T_0(k)C_-$ extends analytically across $(0,\infty)$ from $L^2$ to $H^1$ and, consequently, $qT_0(k)C_-$ from $L^2$ to $L^1$.

On the other hand, choosing the phase
\begin{align*}
	a(x)\coloneqq \exp\left(\ii\int_0^x q(y)\dd y\right)\,,
\end{align*}
we have $D-q=aDa^{-1}$ and, since $|a|=1$,
\begin{align*}
	T(k)=aT_0(k)a^{-1}\,,\qquad \norm{T(k)}_{L^1\to L^\infty}=\norm{T_0(k)}_{L^1\to L^\infty}\leq1\,.
\end{align*}
Using these estimates and \eqref{eq:backgroundcomplement}, we will construct the boundary values at positive energies of
\begin{align*}
	T(k)C_-:L^2\to L^\infty\,,\qquad qT(k):L^1\to L^2\,.
\end{align*}
Finally, we will show that $qT(k)C_-$ is compact on $L^2$ and use the Fredholm alternative to establish the invertibility of $1+qT(k)C_-$ up to the positive real axis. The desired boundary values of $R(k):L^1_+\to L^\infty$ then follow from \eqref{eq:resolventformula}.

In what follows we write
\begin{align*}
	\C_\pm:=\{k\in\C:\pm\im k>0\}\,,\qquad \overline{\C_\pm}:=\C_\pm\cup(\R\pm0\ii)\,,
\end{align*}
with the usual topologies, and put
\begin{align*}
	\Chat:=(\C\setminus[0,\infty))\cup(\R_++0\ii)\cup(\R_+-0\ii)\,,\qquad \R_+=(0,\infty)\,.
\end{align*}
Thus $\Chat$ is obtained from the two closed half-planes by removing the origin and identifying $\lambda+0\ii$ with $\lambda-0\ii$ for each $\lambda<0$.

\subsection*{The free and background resolvents}

For $k\notin\R$, the operators $T_0(k)$ and $T(k)$ on $L^2(\R)$ have kernels
\begin{align}
	\Gs_k(x-y)&=\pm\ii\e^{\ii k(x-y)}\1_{\R_\pm}(x-y)\,,\qquad \pm\im k>0\,,\label{eq:freekernel}\\
	\Gs_{a,k}(x,y)&=\frac{a(x)}{a(y)} \, \Gs_k(x-y)\,.\label{eq:backgroundkernel}
\end{align}
The same formulas define both kernels at $k=\lambda\pm0\ii$ for every $\lambda\in\R$. We use these kernels to extend $T_0(k)$ and $T(k)$, retaining the same notation. For $R_0(k)$ we restrict convolution with $\Gs_k$ to $L^1_+$.

To extend the factor $T(k)C_-$ in \eqref{eq:resolventformula}, we use the identity \eqref{eq:backgroundcomplement}. For $\lambda>0$, the Fourier multiplier of $T_0(k)C_-$ has the same limit from both half-planes,
\begin{align*}
	\frac{\1_{(-\infty,0)}(\xi)}{\xi-\lambda}\,.
\end{align*}
We denote this limiting operator by $(D-\lambda)^{-1}C_-$ and use the right side of \eqref{eq:backgroundcomplement} to define $T(\lambda\pm0\ii)C_-$. For the compactness argument, we put
\begin{align}\label{eq:BSdefinition}
	B(k):=-qT(k)C_-:L^2\to L^2\,.
\end{align}
Consequently, by \eqref{eq:backgroundcomplement},
\begin{align}\label{eq:BSboundary}
	B(k)=-qT_0(k)C_--qT(k)qT_0(k)C_-\,.
\end{align}

\begin{lemma}\label{lem:qRqcompact}
	The extensions have the following properties.
	\begin{enumerate}[\upshape(a)]
		\item For $k\in\overline{\C_\pm}$, the kernels \eqref{eq:freekernel} and \eqref{eq:backgroundkernel} define operators
		\begin{align*}
			T_0(k),T(k):L^1\to L^\infty
		\end{align*}
		of norm at most one. For nonreal $k$, they agree with the original operators on $L^1\cap L^2$. For $h,g\in L^1$, the maps
		\begin{align*}
			k&\mapsto\sclp{T_0(k)h,g}\,,\\
			k&\mapsto\sclp{T(k)h,g}
		\end{align*}
		are continuous on each $\overline{\C_\pm}$.
		\item Convolution with $\Gs_k$, using either boundary kernel when $k<0$, defines $R_0(k):L^1_+\to L^\infty$ for $k\in\Chat$, with norm at most one. For $k\in\C\setminus[0,\infty)$, this agrees with the original operator on $L^1_+\cap L^2_+$. For $h\in L^1_+$ and $g\in L^1$, the map
		\begin{align*}
			k\mapsto\sclp{R_0(k)h,g}
		\end{align*}
		is continuous on $\Chat$.
		\item The formula \eqref{eq:backgroundcomplement} defines bounded operators
		\begin{align*}
			T(k)C_-:L^2\to L^\infty\,,\qquad k\in\Chat\setminus(-\infty,0)\,.
		\end{align*}
		Their norms are locally bounded. For $f\in L^2$ and $g\in L^1$, the map
		\begin{align*}
			k\mapsto\sclp{T(k)C_-f,g}
		\end{align*}
		is continuous on $\Chat\setminus(-\infty,0)$.
		\item For $k\in\Chat\setminus(-\infty,0)$, $B(k)$ is Hilbert--Schmidt on $L^2(\R)$ and depends continuously on $k$ in Hilbert--Schmidt norm. It is analytic in each open half-plane.
	\end{enumerate}
\end{lemma}

We remark that throughout we use $\langle\cdot\,,\cdot\rangle$ for the $L^2$ inner product and for duality pairings linear in the first argument and anti-linear in the second. 

\begin{proof}
	\emph{Step 1.} We prove (a) and (b). For nonreal $k$ and $f\in L^1\cap L^2$, Fourier inversion and conjugation by $a$ give
	\begin{align*}
		T_0(k)f(x)=\int_\R\Gs_k(x-y)f(y)\dd y\,,\qquad T(k)f(x)=\int_\R\Gs_{a,k}(x,y)f(y)\dd y\,.
	\end{align*}
	Both kernels have absolute value at most one, so these formulas extend the operators from $L^1$ to $L^\infty$, with norm at most one. Dominated convergence proves continuity of the pairings on each $\overline{\C_\pm}$. This proves (a).

	For (b), let $\lambda<0$ and $h\in L^1_+$. Then
	\begin{align*}
		\ii\int_{-\infty}^x\e^{\ii\lambda(x-y)}h(y)\dd y=-\ii\int_x^\infty\e^{\ii\lambda(x-y)}h(y)\dd y\,,
	\end{align*}
	since the difference is $\ii\sqrt{2\pi}\e^{\ii\lambda x}\widehat h(\lambda)=0$. Thus the two boundary values defining $R_0(\lambda)$ agree. Fourier inversion identifies their restriction to $L^1_+\cap L^2_+$ with the original resolvent. Together with (a), this proves (b), including continuity across the negative real axis.
	\medskip

	\emph{Step 2.} We prove (c). By \eqref{eq:backgroundcomplement},
	\begin{align*}
		T(k)C_-f=T_0(k)C_-f+T(k)\bigl(qT_0(k)C_-f\bigr)\,.
	\end{align*}
	Since $T(k):L^1\to L^\infty$ is bounded by (a), it remains to bound $T_0(k)C_-f$ in $L^\infty$ and $qT_0(k)C_-f$ in $L^1$. At $k=\lambda\pm0\ii$, $\lambda>0$, Fourier inversion and Cauchy--Schwarz give
	\begin{align*}
		\norm{T_0(\lambda\pm0\ii)C_-f}_\infty\leq\frac1{\sqrt{2\pi}}\left(\int_{-\infty}^0\frac{\dd\xi}{(\xi-\lambda)^2}\right)^{1/2}\norm{f}_2=\frac{\norm{f}_2}{\sqrt{2\pi\lambda}}\,.
	\end{align*}
	Plancherel's theorem gives $\norm{T_0(\lambda\pm0\ii)C_-f}_2\leq\lambda^{-1}\norm{f}_2$, and hence
	\begin{align*}
		\norm{qT_0(\lambda\pm0\ii)C_-f}_1\leq\norm{q}_2\norm{T_0(\lambda\pm0\ii)C_-f}_2\leq\frac{\norm{q}_2\norm{f}_2}{\lambda}\,.
	\end{align*}
	More generally, the Fourier multiplier $\1_{(-\infty,0)}(\xi)/(\xi-k)$ is continuous in $L^2_\xi$ and $L^\infty_\xi$ on $\Chat\setminus(-\infty,0)$. The same estimates therefore give operator-norm continuity of $T_0(k)C_-$ from $L^2$ to both $L^\infty$ and $L^2$, and local uniform boundedness of $T(k)C_-:L^2\to L^\infty$.
	\par

	If $k_n\to k$, put $u_n=T_0(k_n)C_-f$ and $u=T_0(k)C_-f$. Then $u_n\to u$ in $L^\infty$ and $L^2$, and $qu_n\to qu$ in $L^1$. Writing
	\begin{align*}
		T(k_n)C_-f-T(k)C_-f=u_n-u+T(k_n)\bigl(q(u_n-u)\bigr)+(T(k_n)-T(k))(qu)\,,
	\end{align*}
	the first two terms tend to zero in $L^\infty$, and the last tends weak-* to zero by (a). This proves the pairing statement.

	\medskip

	\emph{Step 3.} We prove compactness and Hilbert--Schmidt continuity in (d). By \eqref{eq:BSboundary}, to establish compactness it suffices to prove that $qT_0(k)C_-$ and $qT(k)q$ are Hilbert--Schmidt, since $T_0(k)C_-$ is bounded on $L^2$. Plancherel's theorem applied to the Fourier multiplier of $T_0(k)C_-$ gives
	\begin{align*}
		\norm{qT_0(k)C_-}_{\mathfrak S_2}^2=\frac1{2\pi}\int_{-\infty}^0\int_\R\frac{|\widehat q(\xi-\eta)|^2}{|\eta-k|^2}\dd\xi\dd\eta=\frac{\norm{q}_2^2}{2\pi}\int_{-\infty}^0\frac{\dd\eta}{|\eta-k|^2}\,.
	\end{align*}
	At $k=\lambda\pm0\ii$, $\lambda>0$, this equals $\norm{q}_2^2/(2\pi\lambda)$.

	We now estimate $qT(k)q$. Formula \eqref{eq:backgroundkernel} and $|a|=1$ give
	\begin{align*}
		\norm{qT(\lambda\pm0\ii)q}_{\mathfrak S_2}^2=\int_{\{\pm(x-y)>0\}}|q(x)|^2|q(y)|^2\dd x\dd y=\frac12\norm{q}_2^4\,.
	\end{align*}
	Together with \eqref{eq:BSboundary}, these estimates give $B(k)\in\mathfrak S_2$. The same argument applies off the real axis.

	Let $k_n\to k$ in $\Chat\setminus(-\infty,0)$. The multiplier formulas give
	\begin{align*}
		\norm{q\bigl(T_0(k_n)-T_0(k)\bigr)C_-}_{\mathfrak S_2}&\to0\,,\\
		\norm{\bigl(T_0(k_n)-T_0(k)\bigr)C_-}_{L^2\to L^2}&\to0\,.
	\end{align*}
	Dominated convergence in the kernel of $qT(k)q$, with dominating function $|q(x)q(y)|$, gives
	\begin{align*}
		\norm{q\bigl(T(k_n)-T(k)\bigr)q}_{\mathfrak S_2}\to0\,.
	\end{align*}
	Substitution in \eqref{eq:BSboundary} proves continuity of $B(k)$ in Hilbert--Schmidt norm.

	\medskip

	\emph{Step 4.} We prove analyticity in (d). For $k\in\C_+$ and $|h|<\im k/2$, Taylor's formula gives
	\begin{align*}
		\sup_{t>0}\left|\frac{\e^{\ii(k+h)t}-\e^{\ii kt}}{h}-\ii t\e^{\ii kt}\right|\leq\frac{|h|}{2}\sup_{t>0}t^2\e^{-(\im k)t/2}\to0\,.
	\end{align*}
	Since the phase factor $a(x)/a(y)$ is independent of $k$ and has modulus one, the same estimate proves analyticity of $qT(k)q$ in Hilbert--Schmidt norm. The Fourier multiplier of $T_0(k)C_-$ is analytic in $L^2_\xi$ and $L^\infty_\xi$. Formula \eqref{eq:BSboundary} therefore proves analyticity of $B(k)$ in Hilbert--Schmidt norm. The lower half-plane is treated in the same way.
\end{proof}

\subsection*{The exceptional set}

We put
\begin{align*}
	\mathcal N_\pm :=\{\lambda>0:\ker(1-B(\lambda\pm0\ii))\ne\{0\}\}\,.
\end{align*}
By the analytic Fredholm alternative, as in \cite[Section~4]{frank_read_cm_2025}, these two sets are closed in $(0,\infty)$ and have measure zero. We show that any $\lambda$ in either set would be a positive eigenvalue of $\BOop$, contrary to Wu's identity.

For $\lambda>0$, let $\mathcal S(\lambda\pm0\ii)$ denote the bounded, locally absolutely continuous solutions $\psi$ of
\begin{align*}
	-\ii\psi'-C_+(q\psi)=\lambda\psi\qquad\text{on}\ \R
\end{align*}
satisfying
\begin{align*}
	\psi(x)\to0\qquad\text{as }x\to\mp\infty\,.
\end{align*}

\begin{lemma}\label{lem:LaxeigenqRqfixpt}\label{lem:LaxeigenqRqfixpt-current}
	Let $\lambda>0$. The maps
	\begin{align}\label{eq:fixedpointreconstruction}
		f\mapsto\psi=-T(\lambda\pm0\ii)C_-f\,,\qquad \psi\mapsto f=q\psi
	\end{align}
	give a bijection between $\ker(1-B(\lambda\pm0\ii))$ and $\mathcal S(\lambda\pm0\ii)$ and are inverse to one another. Moreover, every $\psi\in\mathcal S(\lambda\pm0\ii)$ satisfies
	\begin{align*}
		\psi(x)\to0\qquad\text{as }|x|\to\infty\,.
	\end{align*}
\end{lemma}

\begin{proof}
	We prove the assertion for the upper boundary value. For the lower boundary value the same argument applies, with the roles of the two infinities interchanged.

	\medskip

	\emph{Step 1.} Let $f\in\ker(1-B(\lambda+0\ii))$ and define $\psi$ by \eqref{eq:fixedpointreconstruction}. Lemma~\ref{lem:qRqcompact}(c) gives $\psi\in L^\infty$. Also, since $B(\lambda+0\ii)=-qT(\lambda+0\ii)C_-$,
	\begin{align*}
		q\psi=-qT(\lambda+0\ii)C_-f=B(\lambda+0\ii)f=f\,.
	\end{align*}
	Put $u=(D-\lambda)^{-1}C_-f$. We have $u\in H^1$ and $qu\in L^1$, and \eqref{eq:backgroundcomplement} gives
	\begin{align*}
		\psi(x)+u(x)=-\ii a(x)\e^{\ii\lambda x}\int_{-\infty}^x\e^{-\ii\lambda y}a(y)^{-1}q(y)u(y)\dd y\,.
	\end{align*}
	Since $qu\in L^1$ and $a$ is locally absolutely continuous, so is $\psi$. Differentiating, we obtain
	\begin{align*}
		(D-q-\lambda)(\psi+u)=-qu\,.
	\end{align*}
	Using $(D-\lambda)u=C_-f$ and $q\psi=f$, we obtain
	\begin{align*}
		(D-\lambda)\psi=q\psi-C_-f=C_+f\,.
	\end{align*}
	Thus $\psi$ satisfies the stated equation. Also $u\in C_0$ and $|a|=1$, so
	\begin{align*}
		|\psi(x)|\leq |u(x)|+\int_{-\infty}^x|q(y)u(y)|\dd y\to0\qquad(x\to-\infty)\,.
	\end{align*}

	\medskip

	\emph{Step 2.} We show that $\psi$ tends to zero also at $+\infty$. Write $w=\psi+u$. By Step 1, $w(x)\to0$ as $x\to-\infty$. The equation for $w$ reads $w'=\ii(q+\lambda)w-\ii qu$. We compute
	\begin{align*}
		(|w|^2)'=2\re(w'\overline w)=2\im(qu\overline w)=2\im(qu\overline\psi)=2\im(\overline f u)\,.
	\end{align*}
	Here $q|u|^2$ is real. In particular,
	\begin{align}\label{eq:fluxidentity}
		(|w|^2)'=2\im(\overline f u)\,,\qquad \int_\R\overline f u\dd x=\sclp{(D-\lambda)^{-1}C_-f,f}\in\R\,.
	\end{align}
	The product $\overline f u$ belongs to $L^1$ by Cauchy--Schwarz, and the last assertion follows because $(D-\lambda)^{-1}C_-$ is a self-adjoint Fourier multiplier on $L^2$. Integrating from $-\infty$ to $x$, we obtain
	\begin{align*}
		|w(x)|^2=2\im\int_{-\infty}^x\overline{f(y)}u(y)\dd y\to0\qquad(x\to+\infty)\,.
	\end{align*}
	Since $u\in C_0$, we find that $\psi(x)\to0$ as $|x|\to\infty$.

	\medskip

	\emph{Step 3.} Conversely, suppose $\psi\in\mathcal S(\lambda+0\ii)$. Put $f=q\psi\in L^2$ and $u=(D-\lambda)^{-1}C_-f\in H^1$. Adding the equations for $\psi$ and $u$ gives
	\begin{align*}
		(D-q-\lambda)(\psi+u)=-qu\,,\qquad \partial_x\bigl(\e^{-\ii\lambda x}a^{-1}(\psi+u)\bigr)=-\ii\e^{-\ii\lambda x}a^{-1}qu\,.
	\end{align*}
	This derivative belongs to $L^1$. Since $\psi$ and $u$ vanish at $-\infty$ and $|a|=1$, integrating from $-\infty$ to $x$ gives
	\begin{align*}
		\psi+u=-T(\lambda+0\ii)(qu)\,.
	\end{align*}
	By \eqref{eq:backgroundcomplement}, $\psi=-T(\lambda+0\ii)C_-f$, and multiplication by $q$ gives $f=B(\lambda+0\ii)f$. Together with $q\psi=f$ from Step 1, this proves that the maps are inverses. Step 2 gives vanishing at both infinities.
\end{proof}

\begin{corollary}\label{cornpm}\label{cornpm-current}
	We have $\mathcal N_+=\mathcal N_-=\emptyset$.
\end{corollary}

\begin{proof}
	Let $\lambda\in\mathcal N_\pm$ and choose $0\ne f\in\ker(1-B(\lambda\pm0\ii))$. Lemma~\ref{lem:LaxeigenqRqfixpt} gives a bounded solution $\psi$ vanishing at both infinities, with $q\psi=f\ne0$. The eigenfunction decay theorem, Theorem~\ref{thm:fixptdecay}, makes $\psi$ a nonzero eigenfunction at $\lambda>0$, contradicting the exclusion of embedded eigenvalues by Wu's identity.
\end{proof}

\subsection*{The perturbed resolvent}

The Fredholm alternative now gives invertibility of $1-B(k)$ on $\Chat\setminus(-\infty,0)$. We extend $R(k)$ using \eqref{eq:freeresolventformula} off the positive cut and \eqref{eq:resolventformula} at positive energies.

\begin{lemma}\label{lem:pertresolvcont}\label{lem:offcutextension}
	For $k\in\rho(\BOop)$, the resolvent has a unique bounded extension $R(k):L^1_+\to L^\infty$. This family extends to $\Chat\setminus\sigma_{\mathrm p}(\BOop)$ with the following properties.
	\begin{enumerate}[\upshape(a)]
		\item Formula \eqref{eq:freeresolventformula} holds on $\rho(\BOop)$, and \eqref{eq:resolventformula} holds on $\Chat\setminus(-\infty,0)$, as identities from $L^1_+$ to $L^\infty$.
		\item For $h\in L^1_+$ and $g\in L^1$, the map
		\begin{align*}
			k\mapsto\sclp{R(k)h,g}
		\end{align*}
		is continuous on $\Chat\setminus\sigma_{\mathrm p}(\BOop)$.
		\item For every compact interval $I\Subset(0,\infty)$, there are $\varepsilon_I>0$ and $C_I<\infty$, depending only on $q$ and $I$, such that
		\begin{align}\label{eq:LAPbound}
			\sup_{\lambda\in I,\ 0\leq\varepsilon\leq\varepsilon_I}\norm{R(\lambda\pm\ii\varepsilon)h}_\infty\leq C_I\norm{h}_1\,.
		\end{align}
	\end{enumerate}
\end{lemma}

\begin{proof}
	\emph{Step 1.} For $k\in\rho(\BOop)$, Cauchy--Schwarz in the Fourier variables gives
	\begin{align*}
		\norm{R_0(k)C_+f}_\infty\leq\frac1{\sqrt{2\pi}}\left(\int_0^\infty\frac{\dd\xi}{|\xi-k|^2}\right)^{1/2}\norm{f}_2\,.
	\end{align*}
	Since $R_0(k):L^1_+\to L^\infty$ is bounded, so is $qR_0(k):L^1_+\to L^2$. All factors in \eqref{eq:freeresolventformula} are therefore bounded in the required spaces. The resulting operator agrees with the original resolvent on $L^1_+\cap L^2_+$. This proves existence of the extension on $\rho(\BOop)$. Uniqueness follows by density.

	For $k,k_0\in\C\setminus[0,\infty)$, the Fourier multiplier identity gives
	\begin{align*}
		(R_0(k)-R_0(k_0))h(x)=\frac{k-k_0}{\sqrt{2\pi}}\int_0^\infty\frac{\e^{\ii x\xi}\widehat h(\xi)}{(\xi-k)(\xi-k_0)}\dd\xi\,.
	\end{align*}
	The integral is absolutely convergent and locally bounded by a constant times $\norm{h}_1$. Thus $R_0(k):L^1_+\to L^\infty$ is continuous in operator norm.

	The Fourier multiplier $\1_{(0,\infty)}(\xi)/(\xi-k)$ is continuous in $L^2_\xi$. It follows that the operators
	\begin{align*}
		R_0(k)C_+:L^2\to L^\infty\,,\qquad qR_0(k)C_+:L^2\to L^2
	\end{align*}
	are also continuous in operator norm.

	Continuity of the inverse in \eqref{eq:freeresolventformula} now proves operator-norm continuity of $R(k)$ on $\rho(\BOop)$. In particular, both limits at a negative $\lambda\notin\sigma_{\mathrm p}(\BOop)$ equal $R(\lambda)$.

	\medskip

	\emph{Step 2.} Let $k\in\Chat\setminus(-\infty,0)$. Since the kernel of $T(k)$ has absolute value at most one,
	\begin{align*}
		\norm{qT(k)h}_2\leq\norm{q}_2\norm{h}_1\,,
	\end{align*}
	so Lemma~\ref{lem:qRqcompact}, Corollary~\ref{cornpm-current} and \eqref{eq:resolventformula} give
	\begin{align*}
		\norm{R(k)h}_\infty\leq\left(1+\norm{T(k)C_-}_{2\to\infty}\norm{(1-B(k))^{-1}}_{2\to2}\norm{q}_2\right)\norm{h}_1\,.
	\end{align*}
	This defines a bounded map $L^1_+\to L^\infty$. For nonreal $k$, it agrees with the extension in Step 1 by density of $L^1_+\cap L^2_+$ in $L^1_+$. This proves (a).

	Fix $h\in L^1_+$ and $g\in L^1$, and let $k_n\to k$ in $\Chat\setminus(-\infty,0)$. The kernel formula gives pointwise convergence of $T(k_n)h$, bounded by $\norm{h}_1$. Dominated convergence therefore implies $qT(k_n)h\to qT(k)h$ in $L^2$. Since $B(k_n)\to B(k)$ in operator norm and $1-B(k)$ is invertible,
	\begin{align*}
		f_n:=(1-B(k_n))^{-1}qT(k_n)h\to f:=(1-B(k))^{-1}qT(k)h\quad\text{in }L^2\,.
	\end{align*}
	The local uniform bound and weak-* continuity in Lemma~\ref{lem:qRqcompact}(c) imply
	\begin{align*}
		\sclp{T(k_n)C_-f_n,g}\to\sclp{T(k)C_-f,g}\,.
	\end{align*}
	Together with the weak-* continuity of $T(k)$, substitution in \eqref{eq:resolventformula} proves continuity of $\sclp{R(k)h,g}$ on the present domain.

	This proves (b). Uniqueness of the boundary values follows from this continuity.

	\medskip

	\emph{Step 3.} We prove (c). Fix $I\Subset(0,\infty)$ and choose $\varepsilon_I>0$. The two strips
	\begin{align*}
		\{\lambda\pm\ii\varepsilon:\lambda\in I,\ 0\leq\varepsilon\leq\varepsilon_I\}
	\end{align*}
	are compact subsets of $\Chat\setminus(-\infty,0)$. On these strips, $T(k)C_-:L^2\to L^\infty$ is uniformly bounded by Lemma~\ref{lem:qRqcompact}(c), and $(1-B(k))^{-1}$ is uniformly bounded by operator-norm continuity. The estimate in Step 2 therefore gives \eqref{eq:LAPbound}.
\end{proof}

The following lemma shows that the extended resolvent gives the unique solution to a certain inhomogeneous equation.

\begin{samepage}
	\begin{lemma}\label{lem:pertresolvent}
		Let $h\in L^1_+$ and $\lambda>0$. For each choice of sign there is a unique bounded, locally absolutely continuous solution $\psi$ of
		\begin{align*}
			-\ii\psi'-C_+(q\psi)=\lambda\psi+h\,,\qquad \psi(x)\to0\quad\text{as }x\to\mp\infty\,.
		\end{align*}
		It is given by $\psi=R(\lambda\pm0\ii)h$.
	\end{lemma}
\end{samepage}

\begin{proof}
	We prove the assertion for the upper boundary value; the lower boundary value is treated similarly. Set $\psi=R(\lambda+0\ii)h$ and
	\begin{align*}
		f=(1-B(\lambda+0\ii))^{-1}qT(\lambda+0\ii)h\,,\qquad u=T_0(\lambda+0\ii)C_-f\,.
	\end{align*}
	By \eqref{eq:resolventformula} and $B(\lambda+0\ii)=-qT(\lambda+0\ii)C_-$,
	\begin{align*}
		q\psi=qT(\lambda+0\ii)h+B(\lambda+0\ii)f=(1-B(\lambda+0\ii))f+B(\lambda+0\ii)f=f\,.
	\end{align*}
	Using \eqref{eq:backgroundcomplement}, we can thus write
	\begin{align*}
		\psi(x)+u(x)=\ii a(x)\e^{\ii\lambda x}\int_{-\infty}^x\e^{-\ii\lambda y}a(y)^{-1}(h(y)-q(y)u(y))\dd y\,.
	\end{align*}
	Here $u\in H^1$ and $h-qu\in L^1$. The right side is locally absolutely continuous, satisfies $(D-q-\lambda)(\psi+u)=h-qu$, and tends to zero as $x\to-\infty$. Subtracting $(D-\lambda)u=C_-f$ gives
	\begin{align*}
		(D-\lambda)\psi=h+q\psi-C_-f=h+C_+(q\psi)\,.
	\end{align*}
	Since $u\in C_0$, we also have $\psi(x)\to0$ as $x\to-\infty$. This proves existence and the required asymptotics. Uniqueness follows from Lemma~\ref{lem:LaxeigenqRqfixpt-current} and Corollary~\ref{cornpm-current}, since the difference of two solutions belongs to $\mathcal S(\lambda+0\ii)$.
\end{proof}

\subsection*{The generalised eigenfunctions}

For $\lambda>0$, we define the homogeneous Jost solutions by
\begin{align}\label{eq:meinteq}
	\boxed{\ m_{\e}(\lambda\pm0\ii):=a\e^{\ii\lambda x}-T(\lambda\pm0\ii)C_-(1-B(\lambda\pm0\ii))^{-1}(qa\e^{\ii\lambda x})\,. \,}
\end{align}
Since $qa\e^{\ii\lambda x}\in L^2$, Lemma~\ref{lem:qRqcompact}(c) and Corollary~\ref{cornpm-current} show that the expression defines a bounded function. Multiplication by $q$ gives
\begin{align}\label{eq:meFredholm}
	qm_\e(\lambda\pm0\ii)=(1-B(\lambda\pm0\ii))^{-1}(qa\e^{\ii\lambda x})\,,
\end{align}
and hence
\begin{align}\label{eqn:meTdef}
	m_\e(\lambda\pm0\ii)=a\e^{\ii\lambda x}-T(\lambda\pm0\ii)C_-(qm_\e(\lambda\pm0\ii))\,.
\end{align}

\begin{samepage}
	\begin{lemma}\label{lem:uniqueme}\label{lem:uniqueme-current}
		For each $\lambda>0$, $m_\e(\lambda\pm0\ii)$ is the unique bounded, locally absolutely continuous solution of
		\begin{align*}
			(D-\lambda)m_\e(\lambda\pm0\ii)=C_+(qm_\e(\lambda\pm0\ii))
		\end{align*}
		satisfying
		\begin{align}\label{eq:menormalisation}
			\e^{-\ii\lambda x}a(x)^{-1}m_\e(x,\lambda\pm0\ii)\to1\qquad\text{as }x\to\mp\infty\,.
		\end{align}
		The convergence is uniform for $\lambda$ in compact subintervals of $(0,\infty)$.
	\end{lemma}
\end{samepage}

\begin{proof}
	We prove the assertion for the upper boundary value; the lower boundary value is treated similarly. Fix $\lambda>0$ and put $f=qm_\e(\lambda+0\ii)$ and $u=T_0(\lambda+0\ii)C_-f$. By \eqref{eqn:meTdef} and \eqref{eq:backgroundcomplement},
	\begin{align*}
		m_\e(x,\lambda+0\ii)+u(x)=a(x)\e^{\ii\lambda x}\left(1-\ii\int_{-\infty}^x\e^{-\ii\lambda y}a(y)^{-1}q(y)u(y)\dd y\right).
	\end{align*}
	Since $u\in H^1\subset C_0$ and $qu\in L^1$, the argument in the proof of Lemma~\ref{lem:LaxeigenqRqfixpt-current} gives local absolute continuity, the differential equation and the asymptotics \eqref{eq:menormalisation}. The difference of two solutions with this normalisation belongs to $\mathcal S(\lambda+0\ii)$ and is therefore zero by Lemma~\ref{lem:LaxeigenqRqfixpt-current} and Corollary~\ref{cornpm-current}.

	To see the uniformity, fix a compact interval $K\Subset(0,\infty)$. By \eqref{eq:meFredholm}, Lemma~\ref{lem:qRqcompact}(d), Corollary~\ref{cornpm-current} and dominated convergence, $f$ depends continuously on $\lambda\in K$ in $L^2$. Since $T_0(\lambda+0\ii)C_-$ depends continuously on $\lambda$ in operator norm from $L^2$ to $H^1$, the functions $u$ form a compact subset of $H^1$ and hence of $C_0(\R)$. Thus $u(x)\to0$ uniformly for $\lambda\in K$ as $x\to-\infty$. The integral in the preceding display is bounded in absolute value by $\|q\|_{L^2(-\infty,x)}\|u\|_2$, which also tends to zero uniformly on $K$. The lower boundary value is treated in the same way.
\end{proof}

\subsection*{The scattering matrix}

The representation in the preceding proof also gives the outgoing limit. For $\lambda>0$, we define the scattering matrix by
\begin{align}\label{eq:Gamma}
	\boxed{\ \Gamma(\lambda)\coloneqq \lim_{x\to+\infty}\e^{-\ii\lambda x}a(x)^{-1}m_\e(x,\lambda+0\ii)\,. \,}
\end{align}

The representation in the proof of Lemma~\ref{lem:uniqueme-current} gives
\begin{align}\label{eq:Gammaintegral}
	\Gamma(\lambda)=1-\ii\int_\R\e^{-\ii\lambda x}a(x)^{-1}q(x)\bigl[T_0(\lambda+0\ii)C_-(qm_\e(\lambda+0\ii))\bigr](x)\dd x\,.
\end{align}

\begin{lemma}\label{lem:scatobjsGamma}\label{lem:scatobjsGamma-current}
	The function $\Gamma$ is continuous on $(0,\infty)$ and satisfies, for all $\lambda>0$,
	\begin{align*}
		|\Gamma(\lambda)|=1
	\end{align*}
	and
	\begin{align}\label{eq:megammarel}
		m_\e(\lambda+0\ii)=\Gamma(\lambda) \, m_\e(\lambda-0\ii)\,.
	\end{align}
\end{lemma}

\begin{proof}
	Let $\lambda_n\to\lambda>0$, and write
	\begin{align*}
		u_n=T_0(\lambda_n+0\ii)C_-(qm_\e(\lambda_n+0\ii))\,,\qquad u=T_0(\lambda+0\ii)C_-(qm_\e(\lambda+0\ii))\,.
	\end{align*}
	By dominated convergence, $qa\e^{\ii\lambda_n x}\to qa\e^{\ii\lambda x}$ in $L^2$. Continuity of the inverse in \eqref{eq:meFredholm} therefore gives $qm_\e(\lambda_n+0\ii)\to qm_\e(\lambda+0\ii)$ in $L^2$. Continuity of $T_0(\lambda+0\ii)C_-$ in operator norm on $L^2$ then gives $u_n\to u$ in $L^2$ and hence $qu_n\to qu$ in $L^1$. Thus \eqref{eq:Gammaintegral} implies
	\begin{align*}
		|\Gamma(\lambda_n)-\Gamma(\lambda)|\leq\norm{q(u_n-u)}_1+\int_\R|\e^{-\ii\lambda_n x}-\e^{-\ii\lambda x}|\,|q(x)u(x)|\dd x\to0\,.
	\end{align*}
	The second term goes to zero by dominated convergence. This proves continuity.

	We next prove that $|\Gamma(\lambda)|=1$. Put $f=qm_\e(\lambda+0\ii)$ and $w=m_\e(\lambda+0\ii)+u$, with $u=T_0(\lambda+0\ii)C_-f$. The calculation leading to \eqref{eq:fluxidentity} gives
	\begin{align*}
		|w(b)|^2-|w(c)|^2=2\im\int_c^b\overline f(x)u(x)\dd x\,.
	\end{align*}
	As $c\to-\infty$ and $b\to+\infty$, the right side tends to zero by self-adjointness of $T_0(\lambda+0\ii)C_-$. On the left-hand side, $|w(c)|\to1$ and $|w(b)|\to|\Gamma(\lambda)|$, respectively. Hence $|\Gamma(\lambda)|^2-1=0$.

	Finally, both $m_\e(\lambda+0\ii)$ and $\Gamma(\lambda)m_\e(\lambda-0\ii)$ satisfy the homogeneous equation. By the definition of $\Gamma(\lambda)$ and the normalisation of $m_\e(\lambda-0\ii)$,
	\begin{align*}
		m_\e(x,\lambda+0\ii)-\Gamma(\lambda)a(x)\e^{\ii\lambda x}\to0
	\end{align*}
	and
	\begin{align*}
		\Gamma(\lambda)m_\e(x,\lambda-0\ii)-\Gamma(\lambda)a(x)\e^{\ii\lambda x}\to0
	\end{align*}
	as $x\to+\infty$. Subtracting, we see that their difference tends to zero at $+\infty$. Lemma~\ref{lem:pertresolvent} with $h=0$ therefore shows that they coincide. This proves \eqref{eq:megammarel}.
\end{proof}

\begin{remark}\label{rem:wucomparison}
	Suppose additionally that $(1+|x|)^s q\in L^2(\R)$ for some $s>1/2$, as in \cite[Theorem 3.5]{wu_jost_2017}. Then $q\in L^1$, and
	\begin{align*}
		\alpha_\pm:=\lim_{x\to\pm\infty}a(x)=\exp\left(\ii\int_0^{\pm\infty}q(y)\dd y\right)\,.
	\end{align*}
	Our homogeneous Jost functions satisfy
	\begin{align*}
		\alpha_\mp^{-1}m_\e(x,\lambda\pm0\ii)-\e^{\ii\lambda x}\to0\qquad(x\to\mp\infty)\,.
	\end{align*}
	Thus $\alpha_-^{-1}m_\e(\lambda+0\ii)$ and $\alpha_+^{-1}m_\e(\lambda-0\ii)$ coincide with Wu's upper and lower homogeneous Jost functions: they solve the same differential equation with the same normalisation, and uniqueness follows from \cite[Lemma 3.1 and Theorem 3.5]{wu_jost_2017}. Consequently, the coefficient relating Wu's upper and lower homogeneous Jost functions is $(\alpha_+/\alpha_-)\Gamma(\lambda)$, where $\alpha_+/\alpha_-=\exp(\ii\int_\R q(y) \dd y)$.
\end{remark}

\section{The distorted Fourier transform}\label{sec:distortedFT-current}

We now construct the distorted Fourier transform associated with $\BOop$, still under the sole assumption that $q\in L^2(\R;\R)$. We first establish the following spectral property.		

\begin{theorem}\label{thm:nosc-current}
	The spectrum of $\BOop$ is purely absolutely continuous on $(0,\infty)$.
\end{theorem}

Since the negative spectrum is discrete, we obtain the following consequence.

\begin{corollary}\label{cor:nosc-current}
	The singular continuous spectrum of $\BOop$ is empty.
\end{corollary}

We now define the distorted Fourier transform. For $h\in L^1_+(\R)$ and $\lambda>0$, put
\begin{align}\label{eqn:Phif-current}
	(\Phi h)(\lambda):=\frac1{\sqrt{2\pi}}\int_\R h(y)\overline{m_\e(y,\lambda-0\ii)}\dd y\,.
\end{align}
This is well defined since $m_\e(\lambda-0\ii)\in L^\infty$. We let $P_{\mathrm{ac}}(\BOop)$ denote the projection onto the absolutely continuous subspace of $\BOop$.

\begin{theorem}\label{thm:meFT-current}
	The map $\Phi$ extends to a bounded linear operator $\Phi:L^2_+(\R)\to L^2(0,\infty)$, with
	\begin{align}\label{eq:unitarity-current}
		\Phi^*\Phi=P_{\mathrm{ac}}(\BOop)\,,\qquad \Phi\Phi^*=1\,.
	\end{align}
	Moreover,
	\begin{align}\label{eq:diag1-current}
		\dom \BOop=\left\{h\in L^2_+(\R):\int_0^\infty\lambda^2|(\Phi h)(\lambda)|^2\dd\lambda<\infty\right\}\,,
	\end{align}
	and, for $h$ from this space,
	\begin{align}\label{eq:diag2-current}
		(\Phi \BOop h)(\lambda)=\lambda(\Phi h)(\lambda)\qquad\text{for a.e. }\lambda>0\,.
	\end{align}
\end{theorem}

As a consequence, for any $h\in L^2_+(\R)$, we have the decomposition
\begin{align}\label{eqn:fspectraldecomp-current}
	h(x)=(P_0h)(x)+\sum_{j\geq1}\frac{\sclp{h,\phi_j}}{\norm{\phi_j}_2^2}\phi_j(x)+\frac1{\sqrt{2\pi}}\int_0^\infty(\Phi h)(\lambda)m_\e(x,\lambda-0\ii)\dd\lambda
\end{align}
with $P_0\coloneqq \1_{\{0\}}(\BOop)$. As in Section~\ref{sec:mainres}, we sum only over the negative eigenvalues. All terms in \eqref{eqn:fspectraldecomp-current} are understood in the $L^2_+$ sense. 

The following result is the main tool in the proof of Theorems~\ref{thm:nosc-current} and~\ref{thm:meFT-current}. We let $\1_\Lambda$ denote the characteristic function of a Borel set $\Lambda$, so that, by the functional calculus, $\1_\Lambda(\BOop)$ is the spectral projection corresponding to $\Lambda$.

\begin{lemma}\label{lem:projection-current}
	Let $\Lambda\Subset(0,\infty)$ be a bounded interval. Then, for all $h,g\in L^1_+\cap L^2_+$,
	\begin{align*}
		\sclp{\1_\Lambda(\BOop)h,g}=\int_\Lambda(\Phi h)(\lambda)\overline{(\Phi g)(\lambda)}\dd\lambda\,.
	\end{align*}
\end{lemma}

\begin{proof}
	\emph{Step 1.} Fix $\lambda>0$ and $h\in L^1_+\cap L^2_+$. We first show that
	\begin{align}\label{eq:resolventjump}
		R(\lambda+0\ii)h-R(\lambda-0\ii)h=\ii\sqrt{2\pi}(\Phi h)(\lambda)m_\e(\lambda-0\ii)\,.
	\end{align}
	By Lemma~\ref{lem:pertresolvent}, the difference on the left is a bounded, locally absolutely continuous solution of
	\begin{align}\label{eq:jump-homogeneous}
		(D-\lambda)f=C_+(qf)\,.
	\end{align}
	We determine its behaviour as $x\to+\infty$. Since $R(\lambda-0\ii)h$ converges to zero there, it suffices to consider $r:=R(\lambda+0\ii)h$.

	Set
	\begin{align*}
		u=T_0(\lambda+0\ii)C_-(qr)\,,\qquad v=T_0(\lambda+0\ii)C_-(qm_\e(\lambda-0\ii))\,.
	\end{align*}
	Both $u$ and $v$ belong to $H^1$ and have negative Fourier support. In particular, they are bounded and tend to zero at infinity. Set $w=r+u$. Adding $(D-\lambda)u=C_-(qr)$ to the equation for $r$ in Lemma~\ref{lem:pertresolvent} gives
	\begin{align*}
		w'=\ii(q+\lambda)w+\ii h-\ii qu\,.
	\end{align*}
	Similarly, set $z=m_\e(\lambda-0\ii)+v$. Adding $(D-\lambda)v=C_-(qm_\e(\lambda-0\ii))$ to the equation in Lemma~\ref{lem:uniqueme-current} gives
	\begin{align*}
		z'=\ii(q+\lambda)z-\ii qv\,.
	\end{align*}
	The terms containing $q+\lambda$ cancel when we differentiate the product $w\overline z$, and hence
	\begin{align*}
		(w\overline z)'&=\ii h\overline z-\ii qu\overline z+\ii qw\overline v\\
		&=\ii h\overline{m_\e(\lambda-0\ii)}+\ii h\overline v+\ii qr\overline v-\ii qu\overline{m_\e(\lambda-0\ii)}\,.
	\end{align*}
	Every term in the last line belongs to $L^1$: for the first two we use $h\in L^1$ and boundedness of $m_\e(\lambda-0\ii),v$, and for the last two we use $qr,qm_\e(\lambda-0\ii),u,v\in L^2$.

	By Lemma~\ref{lem:pertresolvent}, $r(x)\to0$ as $x\to-\infty$, and hence $w(x)\to0$. The function $z$ is bounded, so $w(x)\overline{z(x)}\to0$ as $x\to-\infty$. Integrating over $\R$, we obtain
	\begin{align*}
		\lim_{x\to+\infty}w(x)\overline{z(x)}&=\ii\int_\R h\overline{m_\e(\lambda-0\ii)}\dd x+\ii\int_\R h\overline v\dd x\\
		&\quad+\ii\int_\R qr\overline v\dd x-\ii\int_\R qu\overline{m_\e(\lambda-0\ii)}\dd x\,.
	\end{align*}
	The last two integrals cancel. Indeed, self-adjointness of $T_0(\lambda+0\ii)C_-$ gives
	\begin{align*}
		\int_\R qr\overline v\dd x&=\sclp{qr,T_0(\lambda+0\ii)C_-(qm_\e(\lambda-0\ii))}\\
		&=\sclp{T_0(\lambda+0\ii)C_-(qr),qm_\e(\lambda-0\ii)}=\int_\R u\overline{qm_\e(\lambda-0\ii)}\dd x\,.
	\end{align*}
	By Plancherel and the disjoint supports of the Fourier transforms of $h$ and $v$, we also have $\int_\R h\overline v\dd x=0$. We conclude that
	\begin{align*}
		\lim_{x\to+\infty}w(x)\overline{z(x)}=\ii\int_\R h(x)\overline{m_\e(x,\lambda-0\ii)}\dd x\,.
	\end{align*}

	To determine this limit, we use the formula
	\begin{align*}
		\e^{-\ii\lambda x}a(x)^{-1}w(x)=\ii\int_{-\infty}^x\e^{-\ii\lambda y}a(y)^{-1}(h(y)-q(y)u(y))\dd y\,.
	\end{align*}
	Since $h-qu\in L^1$, the right side tends to zero at $-\infty$ and has a limit at $+\infty$. Since $z$ is bounded and $\e^{-\ii\lambda x}a(x)^{-1}z(x)\to1$ as $x\to+\infty$, and $u(x)\to0$ at both infinities, we obtain
	\begin{align*}
		\lim_{x\to+\infty}\e^{-\ii\lambda x}a(x)^{-1}r(x)=\ii\int_\R h(x)\overline{m_\e(x,\lambda-0\ii)}\dd x=\ii\sqrt{2\pi}(\Phi h)(\lambda)\,.
	\end{align*}
	Together with the normalisation of $m_\e(\lambda-0\ii)$ and the vanishing of $R(\lambda-0\ii)h$ at $+\infty$, this shows that the difference between the two sides of \eqref{eq:resolventjump} tends to zero as $x\to+\infty$.

	Both sides are bounded, locally absolutely continuous solutions of the homogeneous equation \eqref{eq:jump-homogeneous}, so their difference solves the same equation. By the uniqueness assertion in Lemma~\ref{lem:pertresolvent} with $h=0$, this difference is identically zero.

	\medskip

	\emph{Step 2.} Let $h,g\in L^1_+\cap L^2_+$ and write $\Lambda=(\alpha,\beta)$, with $0<\alpha<\beta<\infty$. By Lemma~\ref{lem:offcutextension} and Step 1, we obtain
	\begin{align*}
		\frac1{2\pi\ii}\left(\sclp{R(\lambda+\ii\varepsilon)h,g}-\sclp{R(\lambda-\ii\varepsilon)h,g}\right)\to(\Phi h)(\lambda)\overline{(\Phi g)(\lambda)}
	\end{align*}
	for every $\lambda\in[\alpha,\beta]$.

	By Stone's formula,
	\begin{align*}
		\lim_{\varepsilon\downarrow0}\frac1{2\pi\ii}\int_\alpha^\beta\sclp{(R(\lambda+\ii\varepsilon)-R(\lambda-\ii\varepsilon))h,g}\dd\lambda=\frac12\sclp{(\1_{[\alpha,\beta]}(\BOop)+\1_{(\alpha,\beta)}(\BOop))h,g}\,.
	\end{align*}
	Neither endpoint is an eigenvalue, by Lemma~\ref{lem:qeigenfuncinprod}. Thus the two projections on the right agree. By the uniform bound in Lemma~\ref{lem:offcutextension}(c), dominated convergence gives the claimed formula.
\end{proof}

\begin{proof}[Proof of Theorem~\ref{thm:nosc-current}]
	Let $K\Subset(0,\infty)$ be a compact interval. By Lemma~\ref{lem:projection-current}, the spectral measure of every $h\in L^1_+\cap L^2_+$ is absolutely continuous on $K$. Since $L^1_+\cap L^2_+$ is dense in $L^2_+$, we deduce that the range of $\1_K(\BOop)$ is contained in the absolutely continuous subspace. Since $K$ is arbitrary, the spectrum of $\BOop$ is purely absolutely continuous on $(0,\infty)$.
\end{proof}

\begin{proof}[Proof of Theorem~\ref{thm:meFT-current}]
	\emph{Step 1.} We first construct the extension of $\Phi$. Let $h\in L^1_+\cap L^2_+$. Applying Lemma~\ref{lem:projection-current} on the interval $[1/n,n]$ and using monotone convergence gives
	\begin{align*}
		\int_0^\infty|(\Phi h)(\lambda)|^2\dd\lambda=\sclp{\1_{(0,\infty)}(\BOop)h,h}=\sclp{P_{\mathrm{ac}}(\BOop)h,h}\leq\norm{h}_2^2\,.
	\end{align*}
	Here we used Theorem~\ref{thm:nosc-current} and the fact that the negative spectrum is discrete. By density, we infer that $\Phi$ extends to a bounded linear operator from $L^2_+(\R)$ to $L^2(0,\infty)$ satisfying the first equality in \eqref{eq:unitarity-current}.

	\medskip

	\emph{Step 2.} We first prove an identity needed in Steps 3 and 4. For every interval $\Lambda\Subset(0,\infty)$, we have
	\begin{align}\label{eq:Phi-projections}
		\Phi\1_\Lambda(\BOop)=\1_\Lambda\Phi\,.
	\end{align}
	Set $E_\Lambda:=\1_\Lambda(\BOop)$. The projection formula gives $E_\Lambda=\Phi^*\1_\Lambda\Phi$, while Step 1 gives $\|\Phi E_\Lambda h\|_2=\|E_\Lambda h\|_2$. Expanding the square, we obtain
	\begin{align*}
		\|\Phi E_\Lambda h-\1_\Lambda\Phi h\|_2^2=\|E_\Lambda h\|_2^2+\sclp{E_\Lambda h,h}-2\|E_\Lambda h\|_2^2=0\,.
	\end{align*}
	Thus $\Phi\1_\Lambda(\BOop)=\1_\Lambda\Phi$, as claimed. Approximating by step functions, we obtain
	\begin{align*}
		\Phi b(\BOop)=b\Phi\,,
	\end{align*}
	for every bounded, piecewise continuous function $b$ on $\R$ with compact support in $(0,\infty)$.

	\medskip

	\emph{Step 3.} We prove the second equality in \eqref{eq:unitarity-current} by showing that the range of $\Phi$ is dense in $L^2(0,\infty)$. For this, we first establish an integral formula for $\Phi^*g$ when $g$ is supported in an interval $\Lambda\Subset(0,\infty)$. 

	Taking adjoints in \eqref{eq:Phi-projections} shows that $u=\Phi^*g$ satisfies $\1_\Lambda(\BOop)u=u$. Since $\|\Phi^*\|\le1$, the spectral theorem gives
	\begin{align*}
		\|u\|_2\leq\|g\|_2\,,\qquad \|\BOop u\|_2\leq(\sup_{\lambda\in\Lambda}\lambda)\|g\|_2\,.
	\end{align*}
	The equivalence of the $H^1$ and $\BOop$ graph norm then gives
	\begin{align*}
		\|u\|_{H^1}\lesssim_q(1+\sup_{\lambda\in\Lambda}\lambda)\|g\|_2\,.
	\end{align*}

	Let
	\begin{align*}
		G(x):=\frac1{\sqrt{2\pi}}\int_\Lambda g(\lambda)m_\e(x,\lambda-0\ii)\dd\lambda\,.
	\end{align*}
	We show that $G=u$. The function $G$ is bounded and continuous, since $g\in L^1(\Lambda)$ and $m_\e$ is uniformly bounded on $\Lambda$. It has Fourier support in $[0,\infty)$. For a Schwartz function $h$ with Fourier transform compactly supported in $(0,\infty)$, Fubini's theorem and the definition of $\Phi$ give
	\begin{align*}
		\sclp{h,G}=\sclp{\Phi h,g}=\sclp{h,u}\,.
	\end{align*}
	Hence the Fourier transform of $G-u$ is supported at zero. It follows that $G-u$ is a polynomial, and boundedness makes it constant. The asymptotics of $m_\e(x,\lambda-0\ii)$, uniformly for $\lambda\in\Lambda$, give
	\begin{align*}
		G(x)=\frac{a(x)}{\sqrt{2\pi}}\int_\Lambda g(\lambda)\e^{\ii\lambda x}\dd\lambda+o(1)\to0\qquad(x\to+\infty)\,,
	\end{align*}
	by the Riemann--Lebesgue lemma. Also $u\in H^1\subset C_0$, so the constant vanishes. Thus $u=G$ at every $x$.

	We now prove density of the range. Suppose that $H\in L^2(0,\infty)$ is orthogonal to $\ran\Phi$. Then $\Phi^*H=0$, and Step 2 gives $\Phi^*\1_\Lambda H=0$ for every $\Lambda\Subset(0,\infty)$. The formula just proved yields
	\begin{align*}
		\int_\Lambda H(\lambda)m_\e(x,\lambda-0\ii)\dd\lambda=0\qquad(x\in\R)\,.
	\end{align*}
	Fix a compact interval $K\Subset(0,\infty)$ and choose $x_K$ so large that $|m_\e(x_K,\lambda-0\ii)|\ge1/2$ on $K$, using Lemma~\ref{lem:uniqueme-current}. Applying the last identity to every subinterval of $K$ and using Lebesgue differentiation gives $H(\lambda)m_\e(x_K,\lambda-0\ii)=0$ almost everywhere on $K$. Hence $H=0$ on $K$, and then on $(0,\infty)$ by exhaustion.

	Thus $\ran\Phi$ is dense. It is also closed, since Step 1 makes $\Phi$ an isometry on $P_{\mathrm{ac}}(\BOop)L^2_+$ and zero on its orthogonal complement. This proves $\Phi\Phi^*=1$.

	\medskip

	\emph{Step 4.} We prove the domain characterisation \eqref{eq:diag1-current} and the diagonalisation formula \eqref{eq:diag2-current}. By the projection formula and Step 2, the spectral measure of $P_{\mathrm{ac}}(\BOop)h$ is $|\Phi h|^2\dd\lambda$. The spectral theorem therefore gives
	\begin{align*}
		P_{\mathrm{ac}}(\BOop)h\in\dom \BOop\quad\Leftrightarrow\quad\int_0^\infty\lambda^2|(\Phi h)(\lambda)|^2\dd\lambda<\infty\,.
	\end{align*}
	The orthogonal complement of the absolutely continuous subspace is the sum of the negative pure point subspace and $\ker\BOop$, since there is no singular continuous spectrum by Corollary \ref{cor:nosc-current}. Since $\BOop$ is bounded below, its restriction to this subspace is bounded. In particular,
	\begin{align*}
		\norm{\BOop(1-P_{\mathrm{ac}}(\BOop))h}_2\leq\bigl|\inf\nolimits_{\lambda\in\sigma(\BOop)}\lambda\bigr|\,\norm{(1-P_{\mathrm{ac}}(\BOop))h}_2\,,
	\end{align*}
	and every vector in this subspace belongs to $\dom \BOop$. This proves both directions of \eqref{eq:diag1-current}.

	For $h\in\dom \BOop$, apply Step 2 to the bounded functions $b_n(\lambda):=\lambda\1_{[1/n,n]}(\lambda)$. We have
	\begin{align*}
		\Phi \BOop\1_{[1/n,n]}(\BOop)h=\lambda\1_{[1/n,n]}(\lambda)(\Phi h)(\lambda)\,.
	\end{align*}
	The left side converges in $L^2$ to $\Phi \BOop P_{\mathrm{ac}}(\BOop)h$, and the right side to $\lambda\Phi h$. Since $\Phi$ vanishes on the pure point subspace, this is \eqref{eq:diag2-current}. Finally, $\Phi^*\Phi=P_{\mathrm{ac}}(\BOop)$ together with the orthogonal eigenfunction expansion gives \eqref{eqn:fspectraldecomp-current}.
\end{proof}

\section{Trace formulas}

Trace formulas for the BO equation are due to Kaup and Matsuno~\cite{kaup_inverse_1998}. They derived them by formally expanding a Jost function at high energy. Here we show how they can be derived rather directly from the results in the previous section by taking moments of the spectral measure of $C_+q$.

Before stating and proving the trace formulas, we need to introduce the scattering coefficient, which not only appears in these formulas, but will also play an important role in the rest of this paper. For this the standing assumption on $q$ suffices. The higher order trace formulas require additional regularity.

\subsection*{The scattering coefficient}

The distorted Fourier transform $\Phi$ defines the scattering coefficient by
\begin{align}\label{eqn:betadef-current}
	\boxed{\ \beta(\lambda):=\sqrt{2\pi}\ii\,(\Phi(C_+q))(\lambda)\,. \,}
\end{align}
Since $\Phi$ is bounded on $L^2_+$, we have $\beta\in L^2(0,\infty)$. We claim that
\begin{align}\label{eq:qhardyreconstruction}
	C_+q=\sum_{j\geq1}\frac{\sclp{q,\phi_j}}{\norm{\phi_j}_2^2}\phi_j+\frac{1}{2\pi\ii}\int_0^\infty\beta(\lambda)m_\e(\cdot,\lambda-0\ii)\dd\lambda\,,
\end{align}
where the series and integral are understood in $L^2_+$. Indeed, this follows from \eqref{eqn:fspectraldecomp-current} with $h=C_+q$, in view of the following lemma, which shows that the term involving $P_0=\1_{\{0\}}(\BOop)$ vanishes for this choice.

\begin{lemma}\label{lem:zero-source}
	We have $P_0C_+q=0$.
\end{lemma}

\begin{proof}
	For every $\phi\in \ker \BOop$, Wu's identity (Lemma \ref{lem:qeigenfuncinprod}) gives $\sclp{C_+q,\phi}=\sclp{q,\phi}=0$.
\end{proof}

\subsection*{Trace formulas}

Let $\nu$ denote the spectral measure of $\BOop$ associated with $C_+q$, that is,
\[
	\nu(\Lambda) \coloneqq \langle \1_\Lambda(\BOop) C_+q,C_+q \rangle \,.
\]
The spectral decomposition \eqref{eq:qhardyreconstruction} and Wu's identity (Lemma \ref{lem:qeigenfuncinprod}) give 
\begin{align}\label{eqn:Cqspectralmeasure}
	\dd\nu(\lambda)=2\pi \sum_{j\geq 1}|\lambda_j|\delta_{\lambda_j}(\mathrm{d}\lambda)+\frac{1}{2\pi}\1_{(0,\infty)}(\lambda)|\beta(\lambda)|^2\dd\lambda\,.
\end{align}
We emphasise that there is no delta at zero by Lemma \ref{lem:zero-source}. 

The trace formulas follow from the moments of $\nu$. In particular, $\nu(\R)=\|C_+q\|_2^2=\|q\|_2^2/2$ gives 
\begin{align}\label{eq:massidentity}
	\norm{q}_2^2=4\pi\sum_{j\geq1}|\lambda_j|+\frac1\pi\norm{\beta}_2^2\,.
\end{align}        

To take higher moments of $\nu$, we first identify the domains of powers of $\BOop$. For every integer $k\geq1$ and $q\in H^{k-1}(\R;\R)$,
\begin{align}\label{eq:sr-graph}
	\dom\BOop^k=H^k_+\,,\qquad \|v\|_{H^k}\asymp\|v\|_2+\|\BOop^kv\|_2\,,\qquad v\in H^k_+\,,
\end{align}
with constants depending only on $k$ and an upper bound on $\|q\|_{H^{k-1}}$.

For $k=1$ this follows from
\begin{align*}
	\|Dv-\BOop v\|_2\leq\|q\|_2\|v\|_\infty\leq\tfrac12\bigl(\|Dv\|_2+\|q\|_2^2\|v\|_2\bigr)\,.
\end{align*}
For $k\geq2$,
\begin{align*}
	\dom\BOop^k=\{v\in H^{k-1}_+:\BOop v\in H^{k-1}_+\}=H^k_+
\end{align*}
with equivalent norms, first by induction and the spectral theorem and then since $Dv=\BOop v+C_+(qv)$ and $H^{k-1}$ is an algebra.

\begin{lemma}\label{lem:higher-trace-identities}
	Let $n\geq1$ be an integer and $q\in H^n(\R;\R)$. Then
	\begin{align}\label{eq:momentidentity}
		\langle\BOop^nC_+q,q\rangle=-2\pi\sum_{j\geq1}\lambda_j^{n+1}+\frac1{2\pi}\int_0^\infty\lambda^n|\beta(\lambda)|^2\dd\lambda\,.
	\end{align}
	The sum and integral converge absolutely.
\end{lemma}
\begin{proof}
	By~\eqref{eq:sr-graph}, $C_+q\in H^n_+=\dom\BOop^n$. Cauchy--Schwarz gives
	\begin{align*}
		\int_\R|\lambda|^n\dd\nu(\lambda)\leq\left(\int_\R|\lambda|^{2n}\dd\nu(\lambda)\right)^{1/2}\norm{C_+q}_2=\norm{\BOop^nC_+q}_2\norm{C_+q}_2<\infty\,.
	\end{align*}
	Since $\BOop^nC_+q\in L^2_+$, we have $\sclp{\BOop^nC_+q,q}=\sclp{\BOop^nC_+q,C_+q}$. The spectral theorem and $|\lambda_j|\lambda_j^n=-\lambda_j^{n+1}$ give \eqref{eq:momentidentity}.
\end{proof}

\begin{remark}
	The same argument simplifies the proof of the higher order trace formulas for the continuum Calogero--Moser equation in \cite[Theorem~10.1]{frank_read_cm_2025}. Taking moments of the spectral measure replaces the high-energy expansion of the inhomogeneous Jost functions used there. 
\end{remark}

The analogue of \eqref{eq:momentidentity} for $n=-1$ involves the integral of $q$ itself.

\begin{lemma}\label{lem:trace-minus-one}
	Let $q\in L^2(\R;\R)$ and suppose that the number $N(\BOop)$ of negative eigenvalues of $\BOop$ is finite. If the limit
	\[
		I_q:=\lim_{R\to\infty}\int_{-R}^R q(x)\dd x
	\]
	exists and is finite, then
	\begin{align}\label{eq:trace-minus-one}
		I_q=2\pi N(\BOop)-\frac1{2\pi}\int_0^\infty\frac{|\beta(\lambda)|^2}{\lambda}\dd\lambda\,.
	\end{align}
	In particular, the integral on the right is finite.
\end{lemma}

\begin{proof}
	The idea of the proof is to approximate the constant function one by functions in $H^1_+(\R)$. For $R\geq2$, put
	\[
		h_R(x):=\frac1{\log R}\int_R^{R^2}\frac{\dd s}{s-\ii x}\,.
	\]
	We have $h_R(0)=1$, $|h_R|\leq1$ and $h_R(-x)=\overline{h_R(x)}$. Differentiation under the integral sign gives $\norm[1]{h_R'}\leq\pi$ and $\norm[\infty]{h_R'}\leq(R\log R)^{-1}$. In particular, $h_R\to1$ locally uniformly and $\norm[2]{Dh_R}\to0$. The Fourier transform of $(s-\ii x)^{-1}$ is $\sqrt{2\pi}\,\1_{(0,\infty)}(\xi)\e^{-s\xi}$. Thus $h_R\in H^1_+(\R)$ and
	\[
		\norm[2]{D^{1/2}h_R}^2=\frac{2\pi}{(\log R)^2}\int_R^{R^2}\int_R^{R^2}\frac{\dd s\dd t}{(s+t)^2}\leq\frac{2\pi}{\log R}\,.
	\]
	Since $qh_R\to q$ in $L^2$, we also have $\BOop h_R\to-C_+q$ in $L^2_+$.

	We claim that, as $R,S\to\infty$,
	\begin{align}\label{eq:trace-cutoff-forms}
		\sclp{\BOop h_R,h_R}\to-I_q\,,\qquad \sclp{\BOop(h_R-h_S),h_R-h_S}\to0 \,.
	\end{align}
	In view of the bound on $\norm[2]{D^{1/2}h_R}$ it suffices to consider the potential term. For either $w=|h_R|^2$ or $w=|h_R-h_S|^2$, evenness and integration by parts give
	\[
		\int_\R q(x)w(x)\dd x=I_q w(0)-\int_0^\infty\left(\int_{-x}^x q(y)\dd y-I_q\right)w'(x)\dd x\,.
	\]
	In both cases $\norm[1]{w'}$ is uniformly bounded and $w'\to0$ uniformly on bounded intervals. Since the expression in parentheses tends to zero at infinity, the last integral tends to zero. The two choices have $w(0)=1$ and $w(0)=0$, respectively. This proves \eqref{eq:trace-cutoff-forms}.

	We next show that $|\BOop|^{1/2}h_R$ is Cauchy in $L^2_+$. For each negative eigenvalue, $\lambda_j\sclp{h_R-h_S,\phi_j}=\sclp{\BOop (h_R-h_S),\phi_j}\to 0$, since $\BOop (h_R-h_S)\to- C_+q + C_+q =0$. Thus, by \eqref{eq:trace-cutoff-forms} and the finiteness of $N(\BOop)$,
	\[
		\norm[2]{|\BOop|^{1/2}(h_R-h_S)}^2=\sclp{\BOop (h_R-h_S),h_R-h_S}+2\sum_{j=1}^N|\lambda_j|\frac{|\sclp{h_R-h_S,\phi_j}|^2}{\norm[2]{\phi_j}^2}\to0\,.
	\]
	This shows the claimed Cauchy property, so $g:= \lim_{R\to\infty}|\BOop|^{1/2}h_R$ exists.

	Since $|\BOop|h_R=\sgn(\BOop)\BOop h_R\to-\sgn(\BOop)C_+q$, closedness of $|\BOop|^{1/2}$ gives $|\BOop|^{1/2}g=-\sgn(\BOop)C_+q$. By the spectral theorem, the fact that $g\perp\ker\BOop$ and Lemma~\ref{lem:zero-source},
	\begin{align*}
		\int_{\R\setminus\{0\}}\frac{\dd\nu(\lambda)}{|\lambda|}&=\|g\|_2^2<\infty\,,\\
		\int_{\R\setminus\{0\}}\frac{\dd\nu(\lambda)}{\lambda}&=\sclp{\sgn(\BOop)g,g}=\lim_{R\to\infty}\sclp{\BOop h_R,h_R}=-I_q\,.
	\end{align*}
	Inserting the expression \eqref{eqn:Cqspectralmeasure} for $\nu$ gives \eqref{eq:trace-minus-one}.
\end{proof}

\begin{corollary}\label{cor:nbound}
	If $q\in L^1\cap L^2(\R;\R)$, then the number $N(\BOop)$ of negative eigenvalues of $\BOop$ satisfies
	\[
		N(\BOop) \geq \frac1{2\pi} \int_\R q(x) \dd x \,.
	\]
\end{corollary}

Indeed, for $N(\BOop)=\infty$ the bound is trivial, and for $N(\BOop)<\infty$ it follows from Lemma \ref{lem:trace-minus-one}.

Importantly, the constant $1/(2\pi)$ in this inequality is optimal. Equality occurs for the one-soliton potential (see \eqref{eq:inversesoliton} below), for which $N(\BOop)=1$ and $\int_\R q(x)\dd x=2\pi$.

This corollary is the crucial ingredient in one of the proofs of the main result in \cite{fournais_pauli_2025}.

\newpage
\part{Direct scattering theory}

In this part we will construct the inhomogeneous Jost function $m_1$ and express its jump across the positive real half-line in terms of the scattering coefficient. We will also obtain the norming constants from the Laurent expansion of $m_1$ at eigenvalues.

Unless otherwise specified, we continue to assume throughout this part that
\begin{align*}
	q\in L^2(\R;\R)\,.
\end{align*}

\section{The inhomogeneous Jost solution}\label{sec:jostinhom-current}

For $k\in\rho(\BOop)$, we define the inhomogeneous Jost function
\begin{align}\label{eq:inhomdefinition}
	\boxed{\ m_1(k):=1+R(k)C_+q\,. \,}
\end{align}
The map $k\mapsto m_1(k)$ is analytic with values in $L^\infty$ on $\rho(\BOop)$, since $m_1-1$ is analytic with values in $H^1_+$. It satisfies
\begin{align}\label{eq:inhomequation}
	(D-k)m_1(k)-C_+(qm_1(k))=-k\,.
\end{align}

We next construct the boundary values $m_1(\lambda\pm0\ii)$ for almost every $\lambda>0$ and compute their jump. Since $C_+q$ need not be integrable, the limiting absorption principle of Section~\ref{sec:lap} does not apply directly.

\subsection{Boundary values for \texorpdfstring{$L^2$}{L²} data}

We recall the resolvent formula~\eqref{eq:resolventformula},
\begin{align*}
	R(k)=T(k)-T(k)C_-(1-B(k))^{-1}qT(k)\,,\qquad B(k)=-qT(k)C_-\,.
\end{align*}
The boundary values of $T(k)C_-$ and $(1-B(k))^{-1}$ were constructed in Section~\ref{sec:lap}. Thus, to obtain the boundary values of $R(k)h$ for $h\in L^2_+$, it suffices to study the limits of $T(k)h$ and $qT(k)h$. For this we use Carleson's maximal inequality.

\begin{lemma}\label{lem:carlesontransport}
	Let $g\in L^2(\R)$. For almost every $\lambda>0$, the formula
	\begin{align*}
		T(\lambda\pm0\ii)g(x):=\ii a(x)\int_{\mp\infty}^x\e^{\ii\lambda(x-y)}a(y)^{-1}g(y)\dd y
	\end{align*}
	is well defined as an improper integral for every $x\in\R$ and defines a bounded, locally absolutely continuous function. As $\varepsilon\downarrow0$,
	\begin{align*}
		T(\lambda\pm\ii\varepsilon)g & \to T(\lambda\pm0\ii)g & & \text{locally uniformly and weak-* in }L^\infty\,,\\
		qT(\lambda\pm\ii\varepsilon)g & \to qT(\lambda\pm0\ii)g & & \text{in }L^2(\R)\,.
	\end{align*}
	Moreover,
	\begin{align}\label{eq:transportmaximal}
		\int_\R\sup_{\varepsilon>0}\norm{T(\lambda\pm\ii\varepsilon)g}_\infty^2\dd\lambda\leq C\norm{g}_2^2\,.
	\end{align}
\end{lemma}

\begin{proof}
	Put $b=a^{-1}g$. Since $|a|=1$, we have $\|b\|_2=\|g\|_2$. By Carleson's maximal inequality for Fourier integrals \cite[Chapter 6]{grafakos_modern},
	\begin{equation}\label{eq:carleson}
		M_b(\lambda):=\sup_{A<B}\left|\int_A^B \e^{-\ii \lambda y}b(y)\,\mathrm{d}y\right|,\qquad \|M_b\|_{L^2(\mathbb{R})}\leq C\|b\|_2 .
	\end{equation}
	The almost everywhere convergence part of the same theorem, applied to $b\1_{(-\infty,0)}$ and $b\1_{(0,\infty)}$, gives convergence of both integrals
	\[
		\int_{-R}^0 \e^{-\ii\lambda y}b(y)\,\mathrm{d}y,\qquad \int_0^R \e^{-\ii \lambda y}b(y)\,\mathrm{d}y
	\]
	as $R\to\infty$, for almost every $\lambda\in\R$. Fix such a $\lambda$ with $M_b(\lambda)<\infty$. By adding or subtracting the integral from $0$ to $x$, we see that
	\[
		F_+(x,\lambda):=\int_{-\infty}^x \e^{-\ii\lambda y}b(y)\,\mathrm{d}y,\qquad F_-(x,\lambda):=\int_x^\infty \e^{-\ii\lambda y}b(y)\,\mathrm{d}y
	\]
	exist for every $x\in\mathbb{R}$. Both functions are locally absolutely continuous in $x$ and bounded by $M_b(\lambda)$. Moreover, $F_+(x,\lambda)\to0$ as $x\to-\infty$ and $F_-(x,\lambda)\to0$ as $x\to+\infty$. Thus
	\begin{equation*}
		T(\lambda\pm0\ii)g(x):=\pm\ii a(x)\e^{\ii\lambda x}F_\pm(x,\lambda)
	\end{equation*}
	are bounded and locally absolutely continuous.

	We prove convergence from the upper half-plane. For $\varepsilon>0$, Fubini's theorem gives
	\begin{equation*}
		\int_{-\infty}^x \e^{-\varepsilon(x-y)}\e^{-\ii\lambda y}b(y)\,\mathrm{d}y=\int_0^\infty \e^{-s}\bigl(F_+(x,\lambda)-F_+(x-s/\varepsilon,\lambda)\bigr)\,\mathrm{d}s .
	\end{equation*}
	Indeed, the difference on the right is the integral over $(x-s/\varepsilon,x)$, and the integral on the left is absolutely convergent by Cauchy--Schwarz. This difference is bounded by $M_b(\lambda)$, so
	\[
		\sup_{\varepsilon>0}\|T(\lambda+\ii\varepsilon)g\|_\infty\leq M_b(\lambda).
	\]
	For each $s>0$, $F_+(x-s/\varepsilon,\lambda)\to0$ as $\varepsilon\downarrow0$, uniformly for $x$ in compact intervals. Dominated convergence therefore gives $T(\lambda+\ii\varepsilon)g\to T(\lambda+0\ii)g$ locally uniformly. The uniform bound gives weak-$*$ convergence in $L^\infty$ and, since $q\in L^2$, strong convergence in $L^2$ after multiplication by $q$, again by dominated convergence. Finally, squaring the uniform bound and integrating in $\lambda$ gives the claimed maximal estimate in view of \eqref{eq:carleson}. The proof for the lower half-plane is the same, with $F_-(x+s/\varepsilon,\lambda)$ in place of $F_+(x-s/\varepsilon,\lambda)$.
\end{proof}

We now establish the boundary values of the perturbed resolvent.

\begin{theorem}\label{thm:L2sourceboundary}
	Let $h\in L^2_+(\R)$. For almost every $\lambda>0$, the resolvent formula \eqref{eq:resolventformula}, with $T(\lambda\pm0\ii)h$ as in Lemma~\ref{lem:carlesontransport}, defines $R(\lambda\pm0\ii)h\in L^\infty(\R)$. These boundary values have the following properties.
	\begin{enumerate}[\upshape(a)]
		\item As $\varepsilon\downarrow0$,
		\begin{align}\label{eq:L2sourceconvergence}
			R(\lambda\pm\ii\varepsilon)h\to R(\lambda\pm0\ii)h
		\end{align}
		weak-* in $L^\infty(\R)$ and locally uniformly in $x$. Moreover,
		\begin{align*}
			qR(\lambda\pm\ii\varepsilon)h\to qR(\lambda\pm0\ii)h\qquad\text{in }L^2(\R)\,.
		\end{align*}
		\item For these energies, $r=R(\lambda\pm0\ii)h$ is the unique bounded, locally absolutely continuous solution of
		\begin{align*}
			-\ii\partial_xr-C_+(qr)-\lambda r=h
		\end{align*}
		satisfying
		\begin{align*}
			r(x)\to0\qquad\text{as }x\to\mp\infty\,.
		\end{align*}
		\item For every $\delta>0$, there is $C_{\delta}<\infty$ such that
		\begin{align}\label{eq:L2sourcemaximal}
			\int_\delta^\infty\norm{R(\lambda\pm0\ii)h}_\infty^2\dd\lambda\leq C_{\delta}\norm{h}_2^2\,.
		\end{align}
		Moreover, for compact intervals $I\Subset(0,\infty)$ and $J\subset\R$, the convergence in \eqref{eq:L2sourceconvergence} also holds in $L^2(I;C(J))$.
		\item For almost every $\lambda>0$,
		\begin{align*}
			R(\lambda+0\ii)h-R(\lambda-0\ii)h=\ii\sqrt{2\pi}\,(\Phi h)(\lambda) \, m_\e(\lambda-0\ii)\,.
		\end{align*}
	\end{enumerate}
\end{theorem}

\begin{proof}[Proof of Theorem~\ref{thm:L2sourceboundary}]
	\emph{Step 1.} We define the boundary values and prove (a). For almost every $\lambda>0$, the resolvent formula \eqref{eq:resolventformula} and Lemma~\ref{lem:carlesontransport} define $R(\lambda\pm0\ii)h\in L^\infty$; the remaining factors are bounded by Lemma~\ref{lem:qRqcompact}(c) and Corollary~\ref{cornpm-current}.

	For these energies, Lemma~\ref{lem:carlesontransport} gives
	\begin{align*}
		T(\lambda\pm\ii\varepsilon)h\to T(\lambda\pm0\ii)h\quad\text{weak-* in }L^\infty\,,\qquad\varepsilon\downarrow0\,,
	\end{align*}
	and
	\begin{align*}
		qT(\lambda\pm\ii\varepsilon)h\to qT(\lambda\pm0\ii)h\quad\text{in }L^2\,.
	\end{align*}
	Since $(1-B(k))^{-1}$ is continuous in operator norm by Lemma~\ref{lem:qRqcompact}(d) and Corollary~\ref{cornpm-current}, and $T(k)C_-:L^2\to L^\infty$ is locally uniformly bounded and weak-* continuous by Lemma~\ref{lem:qRqcompact}(c), the resolvent formula gives the weak-* convergence in (a).

	Multiplying the resolvent formula by $q$ gives
	\begin{align*}
		qR(k)h=(1-B(k))^{-1}qT(k)h\,,
	\end{align*}
	so the products converge in $L^2$. Local uniform convergence follows from Lemma~\ref{lem:carlesontransport} and the kernel argument in the proof of Lemma~\ref{lem:qRqcompact}(c). This proves (a).

	\medskip

	\emph{Step 2.} We prove (b). The proof of Lemma~\ref{lem:pertresolvent} applies, since Lemma~\ref{lem:carlesontransport} gives the required local absolute continuity and decay of $T(\lambda\pm0\ii)h$.

	\medskip

	\emph{Step 3.} We prove (c). The estimates in the proof of Lemma~\ref{lem:qRqcompact}(d), applied to \eqref{eq:BSboundary}, give
	\begin{align}\label{eq:Bbound}
		\norm{B(\lambda\pm\ii\varepsilon)}_{2\to2}\leq\frac{\norm{q}_2}{\sqrt{2\pi\lambda}}+\frac{\norm{q}_2^2}{\sqrt2\lambda}\,,\qquad \lambda>0\,,\quad\varepsilon\ge0\,.
	\end{align}
	Thus $B(\lambda\pm0\ii)$ is small for large $\lambda$. The Neumann series there, and continuity and Corollary~\ref{cornpm-current} on compact positive-energy intervals, give
	\begin{align*}
		\sup_{\lambda\geq\delta}\norm{(1-B(\lambda\pm0\ii))^{-1}}_{2\to2}\leq C_{\delta}\,.
	\end{align*}
	The bounds used in Lemma~\ref{lem:qRqcompact}(c) and \eqref{eq:backgroundcomplement} also give
	\begin{align}\label{eq:reconstructionoperatorbound}
		\norm{T(k)C_-f}_\infty\leq\left((2\pi\lambda)^{-1/2}+\lambda^{-1}\norm{q}_2\right)\norm{f}_2\,,\qquad k=\lambda\pm\ii\varepsilon\,.
	\end{align}
	These bounds and the resolvent formula give
	\begin{align*}
		\norm{R(\lambda\pm0\ii)h}_\infty\leq C_{\delta}\norm{T(\lambda\pm0\ii)h}_\infty\,,\qquad\lambda\geq\delta\,.
	\end{align*}
	Squaring and integrating in $\lambda$, Lemma~\ref{lem:carlesontransport} and Fatou's lemma give \eqref{eq:L2sourcemaximal}. 

	It remains to prove the convergence in $L^2(I;C(J))$ for $I$ and $J$ as in (c). Since $(1-B(k))^{-1}$ is continuous in operator norm up to either side of $I$, the same argument gives
	\begin{align*}
		\sup_{0<\varepsilon\leq1}\norm{R(\lambda\pm\ii\varepsilon)h}_\infty\leq C_{I}\sup_{\varepsilon>0}\norm{T(\lambda\pm\ii\varepsilon)h}_\infty\,,\qquad \lambda\in I\,.
	\end{align*}
	Thus (a), \eqref{eq:transportmaximal} and dominated convergence give the convergence in $L^2(I;C(J))$. This proves (c).

	\medskip

	\emph{Step 4.} We prove (d). For $h\in L^1_+\cap L^2_+$, (d) is \eqref{eq:resolventjump}. For $I$ and $J$ as in (c), both sides depend continuously on $h\in L^2_+$ as elements of $L^2(I;C(J))$, by (c), \eqref{eq:unitarity-current} and the boundedness of $m_\e(x,\lambda-0\ii)$ on $J\times I$. Thus (d) follows by density.
\end{proof}

We now apply Theorem~\ref{thm:L2sourceboundary} with $h=C_+q$. By \eqref{eq:inhomdefinition}, the convergence assertions in (a) and (c) apply to $m_1$ and the estimate \eqref{eq:L2sourcemaximal} to $m_1-1$. Moreover, by (b), for almost every positive energy $\lambda$, $m_1(\lambda\pm0\ii)$ is the unique bounded, locally absolutely continuous solution of \eqref{eq:inhomequation} with $k=\lambda$ satisfying
\begin{align*}
	m_1(x,\lambda\pm0\ii)\to1\qquad\text{as }x\to\mp\infty\,.
\end{align*}
Finally, by (d) and \eqref{eqn:betadef-current},
\begin{align}\label{eq:m0mebetarel}
	m_1(\lambda+0\ii)-m_1(\lambda-0\ii)=\beta(\lambda) \, m_\e(\lambda-0\ii)\,.
\end{align}

Under Wu's weighted hypotheses, uniqueness identifies $m_1$ with the inhomogeneous Jost function in \cite[Theorem 3.5]{wu_jost_2017}.

\subsection*{A product identity for $m_1$}

As in Section~\ref{sec:eigenfunctions}, we put
\begin{align*}
	G_k(x):=\frac1{2\pi}\int_0^\infty\frac{\e^{\ii x\xi}}{\xi-k}\dd\xi\,,\qquad k\in\C\setminus[0,\infty)\,,\quad x\ne0\,.
\end{align*}
Integration by parts gives
\begin{align*}
	\ii xG_k(x)=\frac1{2\pi k}+\frac1{2\pi}\int_0^\infty\frac{\e^{\ii x\xi}}{(\xi-k)^2}\dd\xi=\frac1{2\pi k}+(G_k\ast G_k)(x)\,.
\end{align*}
In this subsection we write $R(k)f$ for $R(k)C_+f$ and similarly for $R_0(k)$. Since $R_0(k)f=G_k\ast f$, for $f\in C_c^\infty(\R)$ we obtain
\begin{align*}
	\ii\bigl(xR_0(k)f-R_0(k)(xf)\bigr)-R_0(k)^2f=\frac1{2\pi k}\int_\R f(y)\dd y\,.
\end{align*}
Since $m_1(k)=1$ when $q=0$, this is a special case of the following identity, related to the commutator formulas in \cite{gerard_explicit_2023,sun_complete_2021}.

\begin{proposition}\label{prop:resolventproduct}
	Let $k\in\rho(\BOop)$ and $f\in C_c^\infty(\R)$. Then the following identity holds in $L^2_\loc(\R)$.
	\begin{align}\label{eq:m1resolventproduct}
		\ii\bigl(xR(k)f-R(k)(xf)\bigr)-(\partial_k R(k))f=\frac1{2\pi k}\langle f,m_1(\bar k)\rangle m_1(k)\,.
	\end{align}
\end{proposition}

\begin{proof}
	Let $g\in C_c^\infty(\R)$ and put $u=R(k)f$ and $v=R(\bar k)g$. Then
	\begin{align*}
		u=G_k\ast(f+qu)\,,\qquad v=G_{\bar k}\ast(g+qv)\,.
	\end{align*}
	Since $q$ is real,
	\begin{align*}
		u\bar g-f\bar v=u\overline{(g+qv)}-(f+qu)\bar v\,.
	\end{align*}
	To obtain the factor $x-y$ in the convolution, we multiply by $\e^{\ii\mu x}$ and integrate. Since $\overline{G_{\bar k}(y-x)}=G_k(x-y)$,
	\begin{align*}
		&\int_\R\e^{\ii\mu x}(u\bar g-f\bar v)\dd x=\iint_{\R^2}(\e^{\ii\mu x}-\e^{\ii\mu y})G_k(x-y)(f+qu)(y)\overline{(g+qv)(x)}\dd y\dd x\,.
	\end{align*}
	Since $xG_k$ is bounded and $f+qu,g+qv\in L^1\cap L^2$, we may differentiate at $\mu=0$ under the integral sign. Using the identity for $xG_k$ and
	\begin{align*}
		\langle (G_k\ast G_k)\ast(f+qu),g+qv\rangle=\langle u,v\rangle=\langle R(k)^2f,g\rangle\,,
	\end{align*}
	we find
	\begin{align*}
		\ii\langle xR(k)f-R(k)(xf),g\rangle=\langle R(k)^2f,g\rangle+\frac1{2\pi k}\int_\R(f+qu)\dd x\,\overline{\int_\R(g+qv)\dd x}\,.
	\end{align*}
	Finally,
	\begin{align*}
		\int_\R(f+qu)\dd x=\int_\R f\dd x+\langle R(k)f,q\rangle=\int_\R f\dd x+\langle f,R(\bar k)C_+q\rangle=\langle f,m_1(\bar k)\rangle\,,
	\end{align*}
	and similarly for $g$ with $k$ replaced by $\bar k$. Since $R(k)^2=\partial_k R(k)$ and $g$ is arbitrary, this proves \eqref{eq:m1resolventproduct}.
\end{proof}

We shall use the jump of \eqref{eq:m1resolventproduct} to obtain a differential formula for $m_\e$.

\begin{corollary}\label{cor:jostproductjump}
	Let $x,y\in\R$ and put
	\begin{align*}
		F(k):=m_1(x,k)\overline{m_1(y,\bar k)}\,.
	\end{align*}
	Then the following identity holds in the sense of distributions in $\lambda$ on $(0,\infty)$.
	\begin{align}\label{eq:jostproductjump}
		F(\lambda+0\ii)-F(\lambda-0\ii)=2\pi\ii\lambda\bigl(\ii(x-y)-\partial_\lambda\bigr)\bigl(m_\e(x,\lambda-0\ii)\overline{m_\e(y,\lambda-0\ii)}\bigr)\,.
	\end{align}
\end{corollary}

\begin{proof}
	For $f\in C_c^\infty(\R)$, it follows from Theorem~\ref{thm:L2sourceboundary}(d) and the formula for $\Phi^\ast$ that
	\begin{align*}
		\bigl(R(\lambda+0\ii)f-R(\lambda-0\ii)f\bigr)(x)=\ii\int_\R m_\e(x,\lambda-0\ii)\overline{m_\e(y,\lambda-0\ii)}f(y)\dd y\,.
	\end{align*}
	For $xR(k)f-R(k)(xf)$ we thus obtain the additional factor $x-y$. Since $(\partial_k R)(\lambda\pm\ii\eps)=\partial_\lambda R(\lambda\pm\ii\eps)$, Theorem~\ref{thm:L2sourceboundary}(c) yields the jump of $(\partial_k R(k))f$ by differentiation in the sense of distributions.

	By \eqref{eq:inhomdefinition} and the same theorem, the two factors in $F$ converge to their boundary values locally in $L^2$ in $\lambda$, and hence their product converges locally in $L^1$. Taking the jump of \eqref{eq:m1resolventproduct} therefore gives \eqref{eq:jostproductjump}, since after testing in $\lambda$ both sides are continuous in $x,y$ and $f$ is arbitrary.
\end{proof}

\subsection*{A differential formula for $m_\e$ and $\Gamma$}

We write $\e(\lambda)(x):=\e^{\ii\lambda x}$. We relate the energy derivatives of $\overline{\e(\lambda)}m_\e(\lambda\pm0\ii)$ and $\Gamma$ to $m_1$ and $\beta$.

\begin{proposition}\label{prop:jostdifferentialL2}
	The maps $\lambda\mapsto\overline{\e(\lambda)}m_\e(\lambda\pm0\ii)$ and $\lambda\mapsto\Gamma(\lambda)$ are locally absolutely continuous on $(0,\infty)$, with values in $L^\infty(\R)$ and $\C$, respectively. For almost every $\lambda>0$,
	\begin{align}\label{eq:jostdifferentialL2-1}
		\partial_\lambda(\overline{\e(\lambda)}m_\e(\lambda+0\ii))&=\frac{\overline{\beta(\lambda)}\Gamma(\lambda)}{2\pi\ii\lambda} \, \overline{\e(\lambda)} \, m_1(\lambda+0\ii)\,,\\
		\partial_\lambda(\overline{\e(\lambda)}m_\e(\lambda-0\ii))&=\frac{\overline{\beta(\lambda)}}{2\pi\ii\lambda} \, \overline{\e(\lambda)} \, m_1(\lambda-0\ii)\label{eq:jostdifferentialL2-2}
	\end{align}
	and
	\begin{align}\label{eq:GammadifferentialL2}
		\Gamma'(\lambda)=\frac{|\beta(\lambda)|^2}{2\pi\ii\lambda} \, \Gamma(\lambda)\,.
	\end{align}
	The derivatives in \eqref{eq:jostdifferentialL2-1} and \eqref{eq:jostdifferentialL2-2} are taken locally uniformly in \(x\).
\end{proposition}

\begin{proof}
	Using the jump formula~\eqref{eq:m0mebetarel} to eliminate the upper boundary values of $m_1$ in Corollary~\ref{cor:jostproductjump} gives
	\begin{equation}\label{eq:jostproductjump-lower}
		\begin{split}&\beta(\lambda)m_\e(x,\lambda-0\ii)\overline{m_1(y,\lambda-0\ii)}-\overline{\beta(\lambda)}m_1(x,\lambda-0\ii)\overline{m_\e(y,\lambda-0\ii)}\\
		&\qquad=2\pi\ii\lambda\bigl(\ii(x-y)-\partial_\lambda\bigr)\bigl(m_\e(x,\lambda-0\ii)\overline{m_\e(y,\lambda-0\ii)}\bigr)\,.
        \end{split}
	\end{equation}
	We multiply by $a(y)\e^{\ii\lambda y}$ and let $y\to+\infty$, using
	\begin{align*}
		\e^{\ii\lambda y}\bigl(\ii(x-y)-\partial_\lambda\bigr)=(\ii x-\partial_\lambda)\e^{\ii\lambda y}\,.
	\end{align*}
	By Lemma~\ref{lem:uniqueme} and Theorem~\ref{thm:L2sourceboundary}(b),
	\begin{align*}
		a(y)\e^{\ii\lambda y}\overline{m_\e(y,\lambda-0\ii)}\to1\,,\qquad m_1(y,\lambda-0\ii)\to1
	\end{align*}
	for almost every $\lambda>0$. Since $\|m_\e(\lambda\pm0\ii)\|_\infty$ is locally bounded by its defining formula and
	\begin{align*}
		|\beta(\lambda)|\|m_1(\lambda\pm0\ii)\|_\infty\in L^1_\loc(0,\infty)
	\end{align*}
	by Theorem~\ref{thm:L2sourceboundary}(c) and Cauchy--Schwarz, both limits are justified by dominated convergence after testing in $\lambda$. The first term then vanishes by the Riemann--Lebesgue lemma. Thus
	\begin{align*}
		-\overline{\beta(\lambda)}m_1(x,\lambda-0\ii)=2\pi\ii\lambda(\ii x-\partial_\lambda)m_\e(x,\lambda-0\ii)\,,
	\end{align*}
	which gives \eqref{eq:jostdifferentialL2-2} in the sense of distributions.

    By~\eqref{eq:m0mebetarel}, we may replace the two occurrences of $m_1(\lambda-0\ii)$ on the left of~\eqref{eq:jostproductjump-lower} by $m_1(\lambda+0\ii)$, since the two additional terms $\pm|\beta(\lambda)|^2m_\e(x,\lambda-0\ii) \overline{m_\e(y,\lambda-0\ii)}$ cancel. By \eqref{eq:megammarel} and $|\Gamma|=1$, we may then replace $m_\e(\lambda-0\ii)$ by $m_\e(\lambda+0\ii)$ throughout and $\beta$ by $\beta\overline{\Gamma}$. Since $m_1(y,\lambda+0\ii)\to1$ as $y\to-\infty$ for almost every $\lambda>0$, the same argument gives \eqref{eq:jostdifferentialL2-1}.

	The above integrability gives local absolute continuity in $L^\infty$ upon integrating in $\lambda$ and taking the supremum in $x$. Lebesgue differentiation in $C(J)$, for any compact interval $J\subset\R$, gives the derivatives locally uniformly in $x$.

	Finally, by Lemmas~\ref{lem:uniqueme} and~\ref{lem:scatobjsGamma-current}, locally about each $\lambda>0$ we may write
	\begin{align*}
		\Gamma(\lambda)=\frac{m_\e(x_0,\lambda+0\ii)}{m_\e(x_0,\lambda-0\ii)}
	\end{align*}
	for some $x_0\in\R$. Thus $\Gamma$ is locally absolutely continuous and, differentiating and using \eqref{eq:m0mebetarel},
	\begin{align*}
		2\pi\ii\lambda\Gamma'(\lambda)&=\overline{\beta(\lambda)}\Gamma(\lambda)\frac{m_1(x_0,\lambda+0\ii)-m_1(x_0,\lambda-0\ii)}{m_\e(x_0,\lambda-0\ii)}\\
		&=|\beta(\lambda)|^2\Gamma(\lambda)\,.\qedhere
	\end{align*}
\end{proof}

\subsection*{Example: Jost solutions for one-solitons}

Let $b>0$ and take
\begin{align*}
	q(x):=\frac{2b}{x^2+b^2}\,,\qquad C_+q(x)=\frac{\ii}{x+\ii b}\,,\qquad a(x)=-\frac{x-\ii b}{x+\ii b}\,.
\end{align*}
A direct computation gives $\BOop(C_+q)=-(2b)^{-1}C_+q$. Consequently,
\begin{align*}
	m_1(x,k)=1-\frac{\ii}{(k+(2b)^{-1})(x+\ii b)}\,.
\end{align*}
Moreover $qa=-2b/(x+\ii b)^2$ has positive Fourier support, so for $\lambda>0$,
\begin{align*}
	(D-\lambda)(a\e^{\ii\lambda x})=qa\e^{\ii\lambda x}=C_+(qa\e^{\ii\lambda x})\,.
\end{align*}
Hence,
\begin{align*}
	m_\e(x,\lambda\pm0\ii)=a(x)\e^{\ii\lambda x}\,,\qquad \Gamma(\lambda)=1\,,\qquad \beta(\lambda)=0\,.
\end{align*}
The vanishing of $\beta$ also follows from $C_+q$ belonging to the pure point subspace.

\section{Expansion about eigenvalues}\label{sec:expansionevs}

In this section we determine the first two terms in the Laurent expansion of $m_1(k)$ about each negative eigenvalue of $\BOop$ and introduce the \emph{norming constants}.

For each such eigenvalue $\lambda_j$ we henceforth choose the corresponding eigenfunction $\phi_j\in H^1_+$ with the normalisation
\begin{align}\label{eq:eigennormalisationL2}
	\sclp{q,\phi_j}=\norm{\phi_j}_2^2=-2\pi\lambda_j\,.
\end{align}
This is possible by Wu's identity (Lemma~\ref{lem:qeigenfuncinprod}).

\begin{proposition}\label{prop:eigenexpansionL2}
	For each $j$, there is an $H^1_+$-valued holomorphic function $h_j$ on a neighbourhood of $\lambda_j$ such that
	\begin{align*}
		m_1(k)-1=-\frac{\phi_j}{k-\lambda_j}+h_j(k)\,.
	\end{align*}
	More generally,
	\begin{align}\label{eq:discretespectralm0}
		m_1(k)-1=\sum_{j\geq1}\frac{\phi_j}{\lambda_j-k}+R(k)P_{\mathrm{ac}}(\BOop)C_+q\,,
	\end{align}
	with convergence of the series in $H^1_+$, locally uniformly for $k\in\rho(\BOop)$.
\end{proposition}

\begin{proof}
	The normalisation gives $(C_+q-\phi_j)\perp\phi_j$. Since $\lambda_j$ is simple and isolated, the spectral decomposition gives
	\begin{align*}
		m_1(k)-1=-\frac{\phi_j}{k-\lambda_j}+h_j(k)\,,\qquad h_j(k)=R(k)(C_+q-\phi_j)\,.
	\end{align*}
	The second expression extends holomorphically through $\lambda_j$ in $L^2_+$. Since
	\begin{align*}
		\BOop h_j(k)=C_+q-\phi_j+kh_j(k)\,,
	\end{align*}
	it is holomorphic in the graph norm and hence in $H^1_+$. In particular,
	\begin{align*}
		\|h_j(k)-h_j(\lambda_j)\|_{H^1}\leq C_j|k-\lambda_j|
	\end{align*}
	on a sufficiently small disc, with $C_j$ depending on $q$ and the spectral gap.

	For the full expansion, orthogonality and Lemma~\ref{lem:zero-source} give
	\begin{align*}
		\sum_{j\geq1}\phi_j=P_{\mathrm{pp}}(\BOop)C_+q\quad\text{in }L^2_+\,,\qquad \sum_{j\geq1}\|\phi_j\|_2^2\leq\|C_+q\|_2^2\,.
	\end{align*}
	The identity $\BOop R(k)=1+kR(k)$ and the graph-norm equivalence bound $R(k):L^2_+\to H^1_+$ uniformly on every $K\Subset\rho(\BOop)$. Consequently, for $M>N$,
	\begin{align*}
		\sup_{k\in K}\bigg\|\sum_{j=N+1}^M\frac{\phi_j}{\lambda_j-k}\bigg\|_{H^1}\leq C_{K}\bigg\|\sum_{j=N+1}^M\phi_j\bigg\|_2=C_{K}\left(\sum_{j=N+1}^M\|\phi_j\|_2^2\right)^{1/2}\,.
	\end{align*}
	This proves local uniform convergence in $H^1_+$. Applying $R(k)$ to the decomposition $C_+q=P_{\mathrm{pp}}(\BOop)C_+q+P_{\mathrm{ac}}(\BOop)C_+q$ gives \eqref{eq:discretespectralm0}.
\end{proof}

\subsection*{The norming constants}\label{sec:scalarnorming}

We next determine the constant term in the Laurent expansion of $m_1(k)$ about $\lambda_j$.

With the normalisation \eqref{eq:eigennormalisationL2}, Theorem~\ref{thm:fixptdecay}(b) gives $x\phi_j-\ii\in H^1_+$ and $x\phi_j(x)\to\ii$ as $x\to\pm\infty$. We can therefore define the norming constant
\begin{align}\label{eq:normingconstantdefinition}
	\boxed{\ \gamma_j\coloneqq-\frac{\sclp{x\phi_j-\ii,\phi_j}}{\norm{\phi_j}_2^2}\,. \,}
\end{align}

\begin{proposition}\label{prop:scalarnorming}
	For each $j$, the norming constant $\gamma_j$ satisfies $\im\gamma_j=-1/(2\lambda_j)$, and
	\begin{align}\label{eq:Laurentnorming}
		m_1(x,k)=-\frac{\phi_j(x)}{k-\lambda_j}-\ii(x+\gamma_j)\phi_j(x)+O_{H^1}(|k-\lambda_j|)\,.
	\end{align}
\end{proposition}

\begin{proof}
	By Proposition~\ref{prop:eigenexpansionL2},
	\begin{align*}
		(\BOop-\lambda_j)h_j(\lambda_j)=C_+q-\phi_j\,,\qquad h_j(\lambda_j)\perp\phi_j\,.
	\end{align*}
	Also $x\phi_j-\ii\in H^1_+$ by Theorem~\ref{thm:fixptdecay}(b), and $xq\phi_j\in L^2$ since $x\phi_j$ is bounded. Differentiating $(\eta-\lambda_j)\widehat{\phi_j}(\eta)=\widehat{q\phi_j}(\eta)$ on $(0,\infty)$ and taking the inverse Fourier transform gives
	\begin{align*}
		(D-\lambda_j)(x\phi_j-\ii)=C_+(xq\phi_j)-\ii\phi_j\,.
	\end{align*}
	Subtracting $C_+(q(x\phi_j-\ii))$ yields
	\begin{align}\label{eq:eigenpositionidentity}
		(\BOop-\lambda_j)(x\phi_j-\ii)=\ii(C_+q-\phi_j)\,.
	\end{align}
	Thus $x\phi_j-\ii-\ii h_j(\lambda_j)$ belongs to the eigenspace at $\lambda_j$. Simplicity, orthogonality of $h_j(\lambda_j)$ to $\phi_j$, and the definition of $\gamma_j$ give
	\begin{align*}
		x\phi_j-\ii=\ii h_j(\lambda_j)-\gamma_j\phi_j\,.
	\end{align*}
	Hence $1+h_j(\lambda_j)=-\ii(x+\gamma_j)\phi_j$, which proves \eqref{eq:Laurentnorming}. The remainder estimate follows from holomorphy of $h_j$ in $H^1_+$.

	Finally, the eigenvalue equation and the normalisation give
	\begin{align*}
		\widehat{\phi_j}(0+)=\frac{\widehat{q\phi_j}(0)}{|\lambda_j|}=\frac{\norm{\phi_j}_2^2}{\sqrt{2\pi}|\lambda_j|}=\sqrt{2\pi}\,.
	\end{align*}
	On $(0,\infty)$, $\mathcal F(x\phi_j-\ii)=\ii\partial_\eta\widehat{\phi_j}$, so $\widehat{\phi_j}\in H^1(0,\infty)$. Plancherel and integration by parts therefore give
	\begin{equation*}
		\im\gamma_j=-\frac{\re\int_0^\infty\partial_\eta\widehat{\phi_j}(\eta)\overline{\widehat{\phi_j}(\eta)}\dd\eta}{\norm{\phi_j}_2^2}=\frac{|\widehat{\phi_j}(0+)|^2}{2\norm{\phi_j}_2^2}=-\frac1{2\lambda_j}\,.\qedhere
	\end{equation*}
\end{proof}

The discrete data are the pairs $(\lambda_j,\gamma_j)$, with $\im\gamma_j=-1/(2\lambda_j)$. In the inverse problem the functions $\phi_j$ are recovered as the negatives of the residues of $m_1$.

\section{Asymptotics and identities}\label{sec:highenergyL2}

In this section we study the high energy behaviour of the Jost functions and the scattering matrix. We also derive a two-point identity for $m_1$ and obtain uniform estimates for the Jost functions.

\subsection{High energy asymptotics}
The following result gives, in particular, a reconstruction formula for $q$ in terms of $m_1$. For the inhomogeneous function, the $L^2$ assumption gives a strong limit on the negative axis and an integrated estimate on the positive axis.

\begin{theorem}\label{thm:highenergyL2}
	There are numerical constants $C_0$ and $C$ such that, for $\lambda\geq C_0\norm{q}_2^2$ and $\lambda>0$,
	\begin{align}\label{eq:mehighenergyL2}
		\norm{\e^{-\ii\lambda x}m_\e(\lambda\pm0\ii)-a}_\infty\leq C\lambda^{-1/2}\norm{q}_2\,,\qquad |\Gamma(\lambda)-1|\leq C\lambda^{-1}\norm{q}_2^2\,.
	\end{align}
	As $|k|\to\infty$ with $\dist(k,[0,\infty))\geq c|k|$ for a fixed $c>0$,
	\begin{align} \label{eq:m0reconstructionL2}
		-k\bigl(m_1(k)-1\bigr)\to C_+q\quad\text{in }L^2(\R)\,,\qquad \norm{m_1(k)-1}_\infty=O(|k|^{-1/2})\,.
	\end{align}
	At positive energies,
	\begin{align}\label{eq:averagedhighenergyL2}
		\lim_{\Lambda\to\infty}\int_\Lambda^\infty\norm{m_1(\lambda\pm0\ii)-1}_\infty^2\dd\lambda=0\,.
	\end{align}
\end{theorem}

The homogeneous estimates use the smallness of the Birman--Schwinger operator $B(k)$. For $m_1-1$, we use the spectral theorem off the positive axis and Theorem~\ref{thm:L2sourceboundary} on that axis.

\begin{proof}
	\emph{Step 1.} We begin with the homogeneous Jost functions. Choose a numerical constant $C_0$ so that
	\begin{align*}
		(2\pi C_0)^{-1/2}+(\sqrt2 C_0)^{-1}\le1/2\,.
	\end{align*}
	Then \eqref{eq:Bbound} gives $\norm{B(\lambda\pm0\ii)}_{2\to2}\le1/2$ whenever $\lambda\geq C_0\norm{q}_2^2$ and $\lambda>0$. The Neumann series therefore yields
	\begin{align*}
		\norm{(1-B(\lambda\pm0\ii))^{-1}}_{2\to2}\leq\sum_{n=0}^\infty\norm{B(\lambda\pm0\ii)}_{2\to2}^n\le2\,.
	\end{align*}
	By \eqref{eq:meFredholm}, $f=qm_\e(\lambda\pm0\ii)$ satisfies $\norm{f}_2\le2\norm{q}_2$. Using \eqref{eqn:meTdef} and  \eqref{eq:reconstructionoperatorbound}, we deduce
	\begin{align*}
		\norm{\e^{-\ii\lambda x}m_\e(\lambda\pm0\ii)-a}_\infty&=\norm{T(\lambda\pm0\ii)C_-f}_\infty\\
		&\leq\left((2\pi\lambda)^{-1/2}+\lambda^{-1}\norm{q}_2\right)\norm{f}_2\\
		&\le2(2\pi\lambda)^{-1/2}\norm{q}_2+2\lambda^{-1}\norm{q}_2^2\,.
	\end{align*}
	Since $\lambda\geq C_0\norm{q}_2^2$, the second term is absorbed into the first, proving the first assertion of \eqref{eq:mehighenergyL2}. For the scattering matrix, \eqref{eq:Gammaintegral} and the $L^2$ multiplier bound give
	\begin{align*}
		|\Gamma(\lambda)-1|\leq\norm{q(D-\lambda)^{-1}C_-f}_1\leq\lambda^{-1}\norm{q}_2\norm{f}_2\le2\lambda^{-1}\norm{q}_2^2\,.
	\end{align*}
	In particular, $\Gamma(\lambda)\to1$ as $\lambda\to\infty$.

	\medskip

	\emph{Step 2.} Let $\nu$ denote the spectral measure of $C_+q$. Since the negative spectrum is bounded, $\dist(k,[0,\infty))\geq c|k|$ implies $\dist(k,\sigma(\BOop))\geq c'|k|$ for sufficiently large $|k|$, with $c'>0$ depending on $c$. Thus $-k/(\lambda-k)$ is uniformly bounded on the spectrum and tends pointwise to one. By the spectral theorem and dominated convergence,
	\begin{align*}
		\norm{-k\bigl(m_1(k)-1\bigr)-C_+q}_2^2=\int_\R\left|\frac{-k}{\lambda-k}-1\right|^2\dd\nu(\lambda)\to0\,.
	\end{align*}
	This gives the first part of \eqref{eq:m0reconstructionL2}.

	For the $L^\infty$ estimate, the resolvent bound and $\BOop\bigl(m_1(k)-1\bigr)=C_+q+k\bigl(m_1(k)-1\bigr)$ give
	\begin{align*}
		\norm{m_1(k)-1}_2\leq C_c|k|^{-1}\norm{q}_2\,,\qquad \norm{\BOop \bigl(m_1(k)-1\bigr)}_2\leq C_c\norm{q}_2\,.
	\end{align*}
	The graph-norm equivalence gives $\norm{m_1(k)-1}_{H^1}\leq C_{q,c}\norm{q}_2$. Hence the Sobolev inequality yields
	\begin{align*}
		\norm{m_1(k)-1}_\infty\leq C\norm{m_1(k)-1}_2^{1/2}\norm{D\bigl(m_1(k)-1\bigr)}_2^{1/2}\leq C_{q,c}|k|^{-1/2}\norm{q}_2\,.
	\end{align*}
	In particular we have $\norm{m_1(-\kappa)-1}_\infty\to0$.

	\medskip

	\emph{Step 3.} At positive energies we use the following estimate. Theorem~\ref{thm:L2sourceboundary}(c), with $h=C_+q$, gives
	\begin{align*}
		\int_\delta^\infty\norm{m_1(\lambda\pm0\ii)-1}_\infty^2\dd\lambda<\infty
	\end{align*}
	for all $\delta>0$. 
\end{proof}

Under $q\in L^2$ alone, \eqref{eq:averagedhighenergyL2} does not assert a uniform positive-axis limit of $m_1-1$.

Combining \eqref{eq:GammadifferentialL2} with $\Gamma(\lambda)\to1$ gives the following formula
\begin{align}\label{eq:GammaphaseL2}
	\Gamma(\lambda)=\exp\left(\frac{\ii}{2\pi}\int_\lambda^\infty\frac{|\beta(\mu)|^2}{\mu}\dd \mu\right)\,,\qquad \lambda>0\,.
\end{align}
Indeed, for $\Lambda>\lambda$, the differential equation gives
\begin{align*}
	\Gamma(\Lambda)=\Gamma(\lambda)\exp\left(\frac1{2\pi\ii}\int_\lambda^\Lambda\frac{|\beta(\mu)|^2}{\mu}\dd \mu\right)\,.
\end{align*}
The integral is finite as $\Lambda\to\infty$, since it is at most $\lambda^{-1}\norm{\beta}_2^2$. Sending $\Lambda\to\infty$ and using $\Gamma(\Lambda)\to1$ gives \eqref{eq:GammaphaseL2}.

\begin{remark}
	Under the assumptions of Lemma~\ref{lem:trace-minus-one}, let $\arg\Gamma$ denote the continuous argument on $(0,\infty)$ which tends to zero at infinity. Then \eqref{eq:GammaphaseL2} and \eqref{eq:trace-minus-one} give
	\[
		\lim_{\lambda\downarrow0}\arg\Gamma(\lambda)=2\pi N(\BOop)-I_q\,.
	\]
	In particular, $\Gamma(\lambda)\to\e^{-\ii I_q}$ as $\lambda\downarrow0$.
\end{remark}

\begin{lemma}\label{lem:jost-energy-class}
	There is a constant $C$ such that, for all $x\in\R$,
	\begin{align*}
		\int_0^\infty |\e^{-\ii x\lambda}m_\e(x,\lambda-0\ii)-a(x)|^2\dd\lambda \leq C\,,\qquad \sum_{j\geq1}\frac{|\phi_j(x)|^2}{|\lambda_j|}\leq C\,.
	\end{align*}
\end{lemma}

\begin{proof}
	Integrating \eqref{eq:jostdifferentialL2-2} from infinity and using Theorem~\ref{thm:highenergyL2} and Cauchy--Schwarz, we obtain for $\lambda\geq1$
	\begin{align*}
		|m_\e(x,\lambda-0\ii)-a(x)\e^{\ii x\lambda}|\leq\frac1{2\pi}\int_\lambda^\infty\frac{|\beta(\mu)|}{\mu}\dd\mu+\frac{\|\beta\|_2}{2\pi\lambda}\|m_1(x,\cdot-0\ii)-1\|_{L^2(1,\infty)}\,.
	\end{align*}
	The first term belongs to $L^2(1,\infty)$ by Hardy's inequality. The last norm is uniformly bounded in $x$ by Theorem~\ref{thm:L2sourceboundary}(c).

	For $g\in C_c^\infty(0,1)$ and a finitely supported sequence $\{c_j\}$, put
	\begin{align*}
		u(x):=\int_0^1g(\lambda)m_\e(x,\lambda-0\ii)\dd\lambda+\sum_{j\geq 1}\frac{c_j\phi_j(x)}{\sqrt{|\lambda_j|}}\,.
	\end{align*}
	By Sobolev's inequality and~\eqref{eq:sr-graph},
	\begin{align*}
		\|u\|_\infty^2\lesssim\|u\|_{H^1}^2\lesssim\|u\|_2^2+\|\BOop u\|_2^2\lesssim\|g\|_2^2+\sum_{j\geq 1}|c_j|^2\,,
	\end{align*}
	where the last inequality follows from Theorem~\ref{thm:meFT-current} and~\eqref{eq:eigennormalisationL2} since $\BOop$ is bounded from below. The assertion follows by duality and $|a(x)|=1$.
\end{proof}

\subsection{A two-point identity and its consequences}\label{sec:lowenergyL2}

In Corollary~\ref{cor:jostproductjump} we took the jump of the identity in Proposition~\ref{prop:resolventproduct}. We now insert the spectral decomposition~\eqref{eqn:fspectraldecomp-current} into the same identity. To obtain an absolutely convergent integral at infinity, we subtract the leading term in Theorem~\ref{thm:highenergyL2}. We denote by $P_0(x,y)$ the integral kernel of the orthogonal projection $P_0$ onto $\ker \BOop $.

\begin{proposition}\label{prop:josttwopoint}
	For $x,y\in\R$ and $k\in\rho(\BOop)$,
	\begin{align}\label{eq:josttwopoint}
		\begin{aligned}
			&\frac{m_1(x,k)\overline{m_1(y,\bar k)}-a(x)\overline{a(y)}}{k}\\
			&\quad=\bigl(\ii(x-y)-\partial_k\bigr)\biggl[-\frac{2\pi P_0(x,y)}{k}+\sum_{j\geq1}\frac{\phi_j(x)\overline{\phi_j(y)}}{|\lambda_j|(\lambda_j-k)}\\
			&\qquad\qquad+\int_0^\infty\frac{m_\e(x,\lambda-0\ii)\overline{m_\e(y,\lambda-0\ii)}-a(x)\overline{a(y)}\e^{\ii(x-y)\lambda}}{\lambda-k}\dd\lambda\biggr]\,.
		\end{aligned}
	\end{align}
	In particular, for $-\kappa<\inf\sigma(\BOop)$,
	\begin{align}\label{eq:jostdiagonal}
		\kappa|m_1(x,-\kappa)|^2=2\pi P_0(x,x)+\sum_{j\geq1}\frac{\kappa^2|\phi_j(x)|^2}{|\lambda_j|(\lambda_j+\kappa)^2}+\int_0^\infty\frac{\kappa^2|m_\e(x,\lambda-0\ii)|^2}{(\lambda+\kappa)^2}\dd\lambda\,.
	\end{align}
\end{proposition}

\begin{proof}
	Fix $x\in\R$. We first prove~\eqref{eq:josttwopoint} after integration in $y$ against an arbitrary $f\in C_c^\infty(\R)$.

	Applying~\eqref{eq:m1resolventproduct} to $f$ and subtracting $a(x)$ times the free identity for $\bar a f$ gives
	\begin{align}\label{eq:josttwopointtested}
		\begin{aligned}
			&\int_\R\frac{m_1(x,k)\overline{m_1(y,\bar k)}-a(x)\overline{a(y)}}{2\pi k} f(y)\dd y=\ii\bigl[R(k)C_+((x-y)f)\bigr](x)\\
			&\qquad-\ii a(x)\bigl[R_0(k)C_+((x-y)\bar a f)\bigr](x)-\partial_k\bigl[R(k)C_+f-aR_0(k)C_+(\bar a f)\bigr](x)\,.
		\end{aligned}
	\end{align}
	The free identity applies to $\bar a f$ by approximation in $L^2$ with fixed compact support.

	We apply $R(k):L^2_+\to H^1_+$ to the spectral decomposition~\eqref{eqn:fspectraldecomp-current} of $C_+f$ and use~\eqref{eq:diag2-current} and~\eqref{eq:eigennormalisationL2}. For $R_0(k)$ we use Fourier inversion. Thus
	\begin{align*}
		2\pi[R(k)C_+f](x)&=-\frac{2\pi}k(P_0C_+f)(x)+\sum_{j\geq1}\frac{\phi_j(x)\sclp{f,\phi_j}}{|\lambda_j|(\lambda_j-k)}\\
		&\quad+\sqrt{2\pi}\int_0^\infty\frac{m_\e(x,\lambda-0\ii)}{\lambda-k}(\Phi C_+f)(\lambda)\dd\lambda\\
		\intertext{and}
		2\pi a(x)[R_0(k)C_+(\bar a f)](x)&=\sqrt{2\pi}\int_0^\infty\frac{a(x)\e^{\ii x\lambda}}{\lambda-k}\widehat{\overline{a}f}(\lambda)\dd\lambda\,.
	\end{align*}
	Before inserting these expansions in~\eqref{eq:josttwopointtested}, we use the formula for $\Phi^*$ and the definition of the Fourier transform to write, for a.e.~$\lambda>0$,
	\begin{align*}
		\sqrt{2\pi}m_\e(x,\lambda-0\ii)(\Phi C_+f)(\lambda)&=\int_\R m_\e(x,\lambda-0\ii)\overline{m_\e(y,\lambda-0\ii)}f(y)\dd y\\
		\intertext{and}
		\sqrt{2\pi}a(x)\e^{\ii x\lambda}\widehat{\overline{a}f}(\lambda)&=\int_\R a(x)\overline{a(y)}\e^{\ii(x-y)\lambda}f(y)\dd y\,.
	\end{align*}
	By~\eqref{eq:mehighenergyL2},
	\begin{align*}
		\frac{m_\e(x,\lambda-0\ii)\overline{m_\e(y,\lambda-0\ii)}-a(x)\overline{a(y)}\e^{\ii(x-y)\lambda}}{\lambda-k}=O(\lambda^{-3/2})\qquad(\lambda\to\infty)
	\end{align*}
	uniformly in $y$. For the integral over bounded $\lambda$-intervals and for the sum we may apply Fubini's theorem by Lemma~\ref{lem:jost-energy-class} and Cauchy--Schwarz. Hence~\eqref{eq:josttwopointtested} gives~\eqref{eq:josttwopoint} for a.e.~$y$, since $f$ was arbitrary.

	It remains to prove that the right-hand side of~\eqref{eq:josttwopoint} is continuous in $y$. As in the proof of Lemma~\ref{lem:jost-energy-class}, the bound $|u(x)-u(y)|\leq|x-y|^{1/2}\|Du\|_2$ gives
	\begin{align*}
		\sum_{j\geq1}\frac{|\phi_j(x)-\phi_j(y)|^2}{|\lambda_j|}+\int_0^\infty\frac{|m_\e(x,\lambda-0\ii)-m_\e(y,\lambda-0\ii)|^2}{(1+\lambda)^2}\dd\lambda\lesssim_q|x-y|\,.
	\end{align*}
	The same argument on $\ker\BOop$ gives continuity of $P_0(x,y)$. By Cauchy--Schwarz and the uniform estimate at infinity, both sides of~\eqref{eq:josttwopoint} are continuous in $y$. Thus~\eqref{eq:josttwopoint} holds for every $y$.

	Taking $y=x$ and $k=-\kappa$ gives~\eqref{eq:jostdiagonal}, since $\int_0^\infty\kappa^2(\lambda+\kappa)^{-2}\dd\lambda=\kappa$.
\end{proof}

By Proposition~\ref{prop:eigenexpansionL2}, at any negative eigenvalue $\lambda_j$ we have
\begin{align*}
	\lim_{k\to\lambda_j}-\frac{(k-\lambda_j)^2}{k}m_1(x,k)\overline{m_1(y,\bar k)}=\frac{\phi_j(x)\overline{\phi_j(y)}}{|\lambda_j|}\,.
\end{align*}
By Lemma~\ref{lem:zero-source}, $P_0C_+q=0$, so a possible eigenvalue at zero makes no contribution to the spectral expansion of $m_1(k)-1=R(k)C_+q$. However, the product determines $P_0$ even if infinitely many negative eigenvalues accumulate at zero.

\begin{corollary}\label{thm:lowenergyL2}
	As $k\to0$ with $|\im k|\geq\delta|k|$ for fixed $\delta>0$,
	\begin{align}\label{eq:m1zeroproduct}
		-km_1(x,k)\overline{m_1(y,\bar k)}\to2\pi P_0(x,y)
	\end{align}
	locally uniformly in $x,y$. In particular, $\dim\ker\BOop\leq1$.
\end{corollary}

\begin{proof}
	Multiplying~\eqref{eq:josttwopoint} by $-k^2$, we obtain $2\pi(1+\ii k(x-y))P_0(x,y)$ from the first term. Since
	\begin{align*}
		|\lambda-k|\gtrsim_\delta|\lambda|+|k|
	\end{align*}
	for $\lambda\in\R$, the sum and integral converge to zero by Lemma~\ref{lem:jost-energy-class} and dominated convergence. The convergence is locally uniform by the continuity estimate in the proof of Proposition~\ref{prop:josttwopoint} and~\eqref{eq:mehighenergyL2} at infinity. This gives~\eqref{eq:m1zeroproduct}.

	If $P_0\ne0$, choose $z$ with $P_0(z,z)>0$. By~\eqref{eq:m1zeroproduct},
	\begin{align*}
		\frac{m_1(x,k)}{m_1(z,k)}\rightarrow\frac{P_0(x,z)}{P_0(z,z)}\\
		\intertext{and hence}
		P_0(x,y)=\frac{P_0(x,z)}{P_0(z,z)}P_0(z,y)\,.
	\end{align*}
	Thus $P_0$ has rank one.
\end{proof}

We next consider the opposite limit $k\to-\infty$. In view of~\eqref{eq:m0reconstructionL2}, this immediately gives a regularised local trace formula. We show that the integral in fact converges in the usual improper sense.

\begin{corollary}\label{cor:localtrace}
	For almost every $x\in\R$,
	\begin{align}\label{eq:localtrace}
		q(x)=2\pi P_0(x,x)+\sum_{j\geq1}\frac{|\phi_j(x)|^2}{|\lambda_j|}+\int_0^\infty\bigl(|m_\e(x,\lambda-0\ii)|^2-1\bigr)\dd\lambda\,,
	\end{align}
	where the integral is understood as an improper integral at infinity.
\end{corollary}

\begin{proof}
	We again multiply~\eqref{eq:josttwopoint} by $-k^2$, this time taking $x=y$ and $k=-\kappa$. Since $|a(x)|=1$, we obtain
	\begin{align*}
		&\int_0^\infty\frac{\kappa^2}{(\lambda+\kappa)^2}\bigl(|m_\e(x,\lambda-0\ii)|^2-1\bigr)\dd\lambda\\
		&\qquad=\kappa\bigl(|m_1(x,-\kappa)|^2-1\bigr)-2\pi P_0(x,x)-\sum_{j\geq1}\frac{\kappa^2|\phi_j(x)|^2}{|\lambda_j|(\lambda_j+\kappa)^2}\,.
	\end{align*}
	By~\eqref{eq:m0reconstructionL2}, as $\kappa\to\infty$,
	\begin{align*}
		\kappa\bigl(|m_1(-\kappa)|^2-1\bigr)\to2\re C_+q=q
	\end{align*}
	in $L^2(\R)$ and hence almost everywhere along a subsequence. In the sum we may pass to the limit by Lemma~\ref{lem:jost-energy-class} and dominated convergence.

	It therefore remains to show that, for almost every $x$,
	\begin{align*}
		\int_0^\infty\biggl(\1_{(0,R)}(\lambda)-\frac{\kappa^2}{(\lambda+\kappa)^2}\biggr)\bigl(|m_\e(x,\lambda-0\ii)|^2-1\bigr)\dd\lambda\to0
	\end{align*}
	as $R,\kappa\to\infty$ independently.

	For fixed $x$, we put
	\begin{align*}
		u(\lambda):=\e^{-\ii\lambda x}m_\e(x,\lambda-0\ii)-a(x)\,.
	\end{align*}
	By Lemma~\ref{lem:jost-energy-class}, $u\in L^2(0,\infty)$. Since $|a(x)|=1$,
	\begin{align*}
		|m_\e(x,\lambda-0\ii)|^2-1=2\re\bigl(\overline{a(x)}u(\lambda)\bigr)+|u(\lambda)|^2\,.
	\end{align*}
	Since $u\in L^1(0,1)$ and $|u|^2\in L^1(0,\infty)$, by dominated convergence it suffices to prove the same limit with $u(\lambda)$ in place of $|m_\e(x,\lambda-0\ii)|^2-1$ and lower limit of integration~$1$. 

	By~\eqref{eq:jostdifferentialL2-2},
	\begin{align*}
		\left|2\pi\ii\lambda u'(\lambda)-\overline{\beta(\lambda)}\e^{-\ii\lambda x}\right|&=|\beta(\lambda)|\,|m_1(x,\lambda-0\ii)-1|\\
		&\leq\tfrac12\bigl(|\beta(\lambda)|^2+\|m_1(\lambda-0\ii)-1\|_\infty^2\bigr)\,.
	\end{align*}
	The right-hand side is integrable at infinity by~\eqref{eq:averagedhighenergyL2}. Thus, by Carleson's theorem applied to $\overline\beta\in L^2(0,\infty)$, as in the proof of Lemma~\ref{lem:carlesontransport},
	\begin{align*}
		\int_1^\infty\lambda u'(\lambda)\dd\lambda
	\end{align*}
	converges for almost every $x$.

	Fix such an $x$. Since $u(\lambda)\to0$ by~\eqref{eq:mehighenergyL2}, integration by parts gives
	\begin{align*}
		&\int_1^\infty\biggl(\1_{(0,R)}(\lambda)-\frac{\kappa^2}{(\lambda+\kappa)^2}\biggr)u(\lambda)\dd\lambda\\
		&\quad=-\frac{u(1)}{1+\kappa}+\int_1^\infty\biggl(\frac{\kappa}{\lambda+\kappa}-\min\biggl\{1,\frac R\lambda\biggr\}\biggr)\lambda u'(\lambda)\dd\lambda\rightarrow 0
	\end{align*}
	as $R,\kappa\to\infty$ independently. Indeed, both weights decrease in $\lambda$, are bounded by one and tend to one locally uniformly as $\kappa\to\infty$ and $R\to\infty$, respectively. Hence both weighted integrals tend to $\int_1^\infty\lambda u'(\lambda)\dd\lambda$. Taking $\kappa$ along the above subsequence and letting $R\to\infty$ arbitrarily proves~\eqref{eq:localtrace}.
\end{proof}

\subsection{Uniform estimates for the Jost functions}

The diagonal identity in Proposition~\ref{prop:josttwopoint} with $\kappa=1+\|q\|_2^2$ gives
\begin{align}\label{inv:eq:physicalselection}
	\sup_{x\in\R}\left(\int_0^\infty\frac{|m_\e(x,\lambda-0\ii)|^2}{(1+\lambda)^2}\dd\lambda+\sum_{j\geq1}\frac{|\phi_j(x)|^2}{|\lambda_j|}\right)\leq C\bigl(1+\|q\|_2^2\bigr)\,,
\end{align}
where $C$ is independent of $q$. Indeed, since $\inf\sigma(\BOop)\geq-\kappa/2$ by the trace formula, the resolvent bound, Sobolev's inequality and \eqref{eq:sr-graph} give
\begin{align*}
	\|m_1(-\kappa)-1\|_\infty=\|R(-\kappa)C_+q\|_\infty\lesssim\kappa^{-1/2}\|q\|_2\lesssim1\,.
\end{align*}

We now derive further uniform bounds on $m_\e$ and $m_1$, which we shall use later.

\begin{lemma}\label{lem:jost-pointwise-bound}
	For every $\lambda>0$,
	\begin{align*}
		\|m_\e(\lambda\pm0\ii)\|_\infty\leq C\exp\bigl(C\|q\|_2^2/\lambda\bigr)\,,
	\end{align*}
	where $C$ is independent of $q$ and $\lambda$.
\end{lemma}

\begin{proof}
	Fix $x\in\R$ and put $k=\lambda+\ii r$ with $r>0$. By Theorem~\ref{thm:meFT-current} and duality,
	\begin{align}\label{eq:jost-evaluation}
		A(r)&:=2\pi r\sup_{0\ne f\in H^1_+}\frac{|f(x)|^2}{\|(\BOop-k)f\|_2^2}\notag\\
		&=\frac{2\pi rP_0(x,x)}{|k|^2}+\sum_{j\geq1}\frac{r|\phi_j(x)|^2}{|\lambda_j||\lambda_j-k|^2}+\int_0^\infty\frac{r|m_\e(x,\mu-0\ii)|^2}{|\mu-k|^2}\dd\mu\,.
	\end{align}
	By Poisson approximation and Lemma~\ref{lem:scatobjsGamma-current},
	\begin{align*}
		A(0+)=\pi|m_\e(x,\lambda-0\ii)|^2=\pi|m_\e(x,\lambda+0\ii)|^2\,.
	\end{align*}

	For $r\geq\lambda+\|q\|_2^2$ we have $\|\BOop f\|_2+r\|f\|_2\lesssim\|(\BOop-\lambda\mp\ii r)f\|_2$. Thus Sobolev's inequality and \eqref{eq:sr-graph} give $A(r)\lesssim1$.

	We put
	\begin{align*}
		u:=\tfrac12\bigl[R(k)+R(\bar k)\bigr]C_+q=\tfrac12\bigl[m_1(k)+m_1(\bar k)\bigr]-1\,.
	\end{align*}
	For $r\geq\lambda+\|q\|_2^2$ we apply the same estimates to $f=R(\lambda\pm\ii r)C_+q$ and obtain
	\begin{align*}
		\|u\|_\infty\leq\max_\pm\|R(\lambda\pm\ii r)C_+q\|_\infty\lesssim r^{-1/2}\|q\|_2\leq1\,.
	\end{align*}

	We now differentiate the formula~\eqref{eq:jost-evaluation} for $A$. Since $\partial_r(r/|\mu-k|^2)=\re[(\mu-k)^{-2}]$ and $\int_0^\infty(\mu-k)^{-2}\dd\mu=-1/k$, Proposition~\ref{prop:josttwopoint} with $y=x$ gives
	\begin{align*}
		-\lambda\partial_r A=\lambda\re\frac{m_1(x,k)\overline{m_1(x,\bar k)}}k=|1+u(x)|^2-\frac14\left|\frac{\bar k}k m_1(x,k)-m_1(x,\bar k)\right|^2\,.
	\end{align*}
	By the resolvent identity,
	\begin{align*}
		\partial_r u=\tfrac{\ii}{2}\bigl[R(k)^2-R(\bar k)^2\bigr]C_+q=-2rR(k)R(\bar k)u\,.
	\end{align*}
	Thus $\|(\BOop-k)\partial_r u\|_2=2r\|R(\bar k)u\|_2\leq2\|u\|_2$. Completing the square and taking $f=\partial_r u$ in the definition of $A$, we obtain
	\begin{align*}
		-\partial_r\bigl(\lambda A+2r|1+u(x)|^2\bigr)&\leq4r^2|\partial_r u(x)|^2-|1+u(x)+2r\partial_r u(x)|^2\\
		&\lesssim rA\|(\BOop-k)\partial_r u\|_2^2\lesssim rA\|u\|_2^2\,.
	\end{align*}

	The imaginary parts of the two resolvent multipliers cancel. Thus, for $\mu\ne\lambda$,
	\begin{align*}
		\int_0^\infty r\left|\frac12\left(\frac1{\mu-k}+\frac1{\mu-\bar k}\right)\right|^2\dd r=\int_0^\infty\frac{r(\mu-\lambda)^2}{((\mu-\lambda)^2+r^2)^2}\dd r=\frac12\,.
	\end{align*}
	By Theorem~\ref{thm:nosc-current}, $\lambda$ is not an eigenvalue of $\BOop$. Hence the spectral theorem gives
	\begin{align*}
		\int_0^\infty r\|u\|_2^2\dd r=\frac12\|C_+q\|_2^2\,.
	\end{align*}
	Applying Gr\"onwall's inequality backwards from $r=\lambda+\|q\|_2^2$, we obtain
	\begin{align*}
		&\lambda A(0+)\lesssim\bigl(\lambda+\|q\|_2^2\bigr)\e^{C\|q\|_2^2/\lambda}\,.\qedhere
	\end{align*}
\end{proof}

\begin{samepage}
	For $m_1-1$ we obtain a uniform variant of Theorem~\ref{thm:L2sourceboundary}(c).

	\begin{lemma}\label{cor:uniform-m1}
		For $\delta>0$,
		\begin{align*}
			\sup_{x\in\R,\,\varepsilon\geq 0}\int_\delta^\infty|m_1(x,\lambda\pm\varepsilon\ii)-1|^2\dd\lambda\leq C\|q\|_2^2\exp\bigl(C\|q\|_2^2/\delta\bigr)\,,
		\end{align*}
		where $C$ is independent of $q$ and $\delta$.
	\end{lemma}
\end{samepage}

\begin{proof}
	Fix $x\in\R$ and put $h=\1_{(-\infty,\delta/2)}(\BOop)C_+q$. For $k=\lambda\pm\ii\varepsilon$ with $\varepsilon>0$, Theorem~\ref{thm:meFT-current} and the definition of $\beta$ give
	\begin{align*}
		m_1(x,k)-1=(R(k)h)(x)+\frac1{2\pi\ii}\int_{\delta/2}^\infty\frac{\beta(\mu)m_\e(x,\mu-0\ii)}{\mu-k}\dd\mu\,.
	\end{align*}
	The trace formula gives $\inf\sigma(\BOop)\geq-\|q\|_2^2$ and $\|\beta\|_2\lesssim\|q\|_2$. For $\lambda\geq\delta$ and $\mu<\delta/2$ we have $|\mu-k|\geq\lambda/2$. Thus Sobolev's inequality and \eqref{eq:sr-graph} give
	\begin{align*}
		\|R(k)h\|_\infty\lesssim(\sqrt\delta+\|q\|_2)\|R(k)h\|_2\lesssim\frac{\sqrt\delta+\|q\|_2}{\lambda}\|q\|_2\,.
	\end{align*}

	By Lemma~\ref{lem:jost-pointwise-bound}, $\beta(\mu)m_\e(x,\mu-0\ii)$ belongs to $L^2(\delta/2,\infty)$. We extend it by zero to $\R$. Since
	\begin{align*}
		\frac1{2\pi\ii(\mu-k)}=\pm\frac1{2\pi}\int_{\{\pm \eta>0\}}\e^{\ii(\lambda-\mu)\eta-\varepsilon|\eta|}\dd \eta\,,
	\end{align*}
	convolution with this kernel has Fourier multiplier $\pm\1_{\{\pm \eta>0\}}\e^{-\varepsilon|\eta|}$, of modulus at most one. Thus by Plancherel,
	\begin{align*}
		&\int_\R\left|\frac1{2\pi\ii}\int_{\delta/2}^\infty\frac{\beta(\mu)m_\e(x,\mu-0\ii)}{\mu-k}\dd\mu\right|^2\dd\lambda\leq\int_{\delta/2}^\infty|\beta(\mu)|^2|m_\e(x,\mu-0\ii)|^2\dd\mu\\
		\intertext{and}
		&\int_\delta^\infty|m_1(x,k)-1|^2\dd\lambda\lesssim\left(1+\frac{\|q\|_2^2}{\delta}+\e^{C\|q\|_2^2/\delta}\right)\|q\|_2^2\,,
	\end{align*}
	where we used the bound on $R(k)h$ and Lemma~\ref{lem:jost-pointwise-bound}. The bound is uniform in $\varepsilon>0$. The case $\varepsilon=0$ follows by Theorem~\ref{thm:L2sourceboundary}(a) and Fatou's lemma.
\end{proof}

\newpage
\part{Inverse scattering theory}

In the previous part, starting from $q$, we have defined scattering data $(\beta,\{\lambda_j,\gamma_j\}_{j\geq1})$. Our objective in this part is to go the opposite way: we want to reconstruct $q$ from its scattering data.

\section{The scattering map}\label{inv:sec:inputs}\label{inv:sec:global-reconstruction}

Let $\mathrm S_{\mathrm{data}}$ be the set of scattering data
\begin{align*}
	\bigl(\beta,\{\lambda_j,\gamma_j\}_{j\geq1}\bigr)\,,\qquad \beta\in L^2(0,\infty)\,,\quad \lambda_j\in\R\,,\quad\gamma_j\in\C\,,
\end{align*}
defined as follows. The sequence $\{\lambda_j\}_{j\geq1}$ is nonpositive and nondecreasing, and its negative entries are strictly increasing. We require
\begin{align}\label{inv:eq:data-conditions}
	\sum_{j\geq1}|\lambda_j|<\infty\,,\qquad \im\gamma_j=-\frac1{2\lambda_j}\quad\text{for }\lambda_j<0\,.
\end{align}
We also require $\gamma_j=0$ whenever $\lambda_j=0$. 

We equip $\mathrm S_{\mathrm{data}}$ with the topology induced by the embedding
\[
	\bigl(\beta,\{\lambda_j,\gamma_j\}_{j\geq1}\bigr)\mapsto \bigl(\beta,\{\lambda_j\}_{j\geq1},\{z(\gamma_j)\}_{j\geq1}\bigr)\in L^2(0,\infty)\times\ell^1\times\C^\N\,,
\]
where $z(\gamma)\coloneqq 1/\gamma$ for $\gamma\ne0$ and $z(0)\coloneqq 0$. This topology is metrisable. Since $|z(\gamma_j)|\leq 2|\lambda_j|$ by \eqref{inv:eq:data-conditions}, a sequence converges precisely when
\begin{align*}
	\beta^{(n)}\to\beta\quad\text{in }L^2(0,\infty)\,,\qquad \{\lambda_j^{(n)}\}_{j\geq1}\to\{\lambda_j\}_{j\geq1}\quad\text{in }\ell^1\,,
\end{align*}
and $\gamma_j^{(n)}\to\gamma_j$ for each $j$ with $\lambda_j<0$. We emphasise that for a convergent sequence the number of negative $\lambda_j$'s may vary with $n$.

By Parts I and II we have a scattering map 
\begin{align}
	\mathscr{S}_0:L^2(\R;\R)\rightarrow \mathrm{S}_{\mathrm{data}}\,,\qquad q\mapsto (\beta,\{\lambda_j,\gamma_j\}_{j\geq 1})\,,
\end{align}
where $\beta$ is the scattering coefficient defined in \eqref{eqn:betadef-current}, the negative entries $\lambda_j$ are the negative eigenvalues and the corresponding $\gamma_j$ are the norming constants defined in \eqref{eq:normingconstantdefinition}. We complete a finite list by setting $\lambda_j=\gamma_j=0$ after its last entry. 

The main result of this part is the following theorem.

\begin{theorem}\label{inv:thm:main}
	The scattering map $\mathscr{S}_0$ is a homeomorphism. 
\end{theorem}

The proof of Theorem~\ref{inv:thm:main} occupies this and the following section. We begin by deriving a system of linear equations, which we call the \emph{inverse equations}. These equations will play a central role both in proving injectivity of the scattering map and in constructing its inverse.

In the remainder of this section we prove continuity and injectivity of $\mathscr S_0$. We then establish a compactness result, which implies that the range of $\mathscr S_0$ is closed and that its inverse is continuous on its range. Therefore, it suffices to prove surjectivity for a dense class of scattering data. In the following section we solve the inverse equations for such data, reconstruct the potential and verify that it has the prescribed scattering data.

\subsection{The inverse equations}\label{inv:sec:linear}

Suppose first that the scattering data $(\beta,\{\lambda_j,\gamma_j\}_{j\geq1})$ arise from a function $q\in L^2(\R;\R)$. Let $K$ be the number of negative eigenvalues, which may be zero or infinite. Our starting point is the reconstruction formula
\begin{align}\label{inv:eq:source}
	C_+q=\sum_{j=1}^K\phi_j+\frac{1}{2\pi\ii}\int_0^\infty\beta(\lambda)m_\e(\lambda-0\ii)\dd\lambda\,,\qquad q=2\re C_+q\,,
\end{align}
where the series and the integral converge in $L^2_+$. Thus, to recover $q$ from the scattering data, it suffices to determine, for each fixed $x\in\R$, the function $N$ and the numbers $\Psi_j$ given by
\[
	N(\lambda):=m_\e(x,\lambda-0\ii)\quad(\lambda>0)\,,\qquad \Psi_j:=\phi_j(x)\quad(1\leq j\leq K)\,.
\]
We derive a linear system for $N$ and the $\Psi_j$ in which $x$ enters only as a parameter.

The key observation is that the same unknowns occur in the spectral representation of $m_1$. Indeed, applying the resolvent $R(k)$ to the formula for $C_+q$ and using $m_1(k)=1+R(k)C_+q$, we obtain
\begin{align}\label{inv:eq:linear}
	m_1(x,k)=1+\sum_{j=1}^K\frac{\Psi_j}{\lambda_j-k}+\frac{1}{2\pi\ii}\int_0^\infty\frac{\beta(\mu)N(\mu)}{\mu-k}\dd\mu\,,\qquad k\in\rho(\BOop)\,.
\end{align}
Here the series and the integral converge in $H^1_+$, since $R(k)$ maps $L^2_+$ boundedly into $H^1_+$. For each $x$ they also converge absolutely by \eqref{inv:eq:physicalselection}, \eqref{eq:massidentity} and Cauchy--Schwarz.

We adopt the following notation
\[
	(\mathcal C v)(k):=\frac{1}{2\pi\ii}\int_0^\infty\frac{v(\mu)}{\mu-k}\dd\mu\,,\qquad (\mathcal C^-v)(\lambda):=(\mathcal C v)(\lambda-0\ii)\,.
\]

We use the above representation of $m_1$ in two ways. First, the differential formula \eqref{eq:jostdifferentialL2-2} implies
\[
	(\ii\lambda\partial_\lambda+\lambda x)N(\lambda)=\frac{\overline{\beta(\lambda)}}{2\pi}m_1(x,\lambda-0\ii)\,.
\]
Taking the lower boundary value in the representation of $m_1$, we have, for almost every $\lambda>0$,
\begin{align}\label{inv:eq:differential}
	(\ii\lambda\partial_\lambda+\lambda x)N(\lambda)=\frac{\overline{\beta(\lambda)}}{2\pi}\left(1+\sum_{j=1}^K\frac{\Psi_j}{\lambda_j-\lambda}+\mathcal C^-(\beta N)(\lambda)\right)\,.
\end{align}
Second, by the Laurent expansion \eqref{eq:Laurentnorming}, we have
\[
	-\ii(x+\gamma_j)\Psi_j=\lim_{k\to\lambda_j}\left(m_1(x,k)-\frac{\Psi_j}{\lambda_j-k}\right).
\]
Omitting the $j$-th summand in the representation of $m_1$ and setting $k=\lambda_j$ in the remaining terms, we obtain
\begin{align}\label{inv:eq:rows}
	-\ii(x+\gamma_j)\Psi_j=1+\sum_{\substack{1\leq\ell\leq K\\ \ell\ne j}}\frac{\Psi_\ell}{\lambda_\ell-\lambda_j}+\mathcal C(\beta N)(\lambda_j)\,,\qquad 1\leq j\leq K\,.
\end{align}

It remains to specify the condition at infinity for the differential equation. With $x$ fixed we write $\e_x(\lambda):=\e(\lambda)(x)=\e^{\ii x\lambda}$. From Theorem~\ref{thm:highenergyL2} we have that
\[
	\lim_{\lambda\to\infty}\overline{\e_x(\lambda)}N(\lambda)=a(x)\,,\qquad a(x)=\exp\left(\ii\int_0^xq(y)\dd y\right)\,.
\]
Since $q$ is precisely the function we want to recover, the value of $a(x)$ is itself unknown. We therefore first treat it as a parameter. For regular data we shall then use the reconstruction formula above to express $q$ in terms of $x$ and $a$. Substitution into $a'=\ii q a$ will give a scalar differential equation for $a$ with initial condition $a(0)=1$.

Motivated by this discussion, given any data in $\mathrm S_{\mathrm{data}}$, we set $K:=\#\{j\,\colon\,\lambda_j<0\} \in \N_0 \cup\{+\infty\}$. For each $x\in\R$ and $a\in\C$, we seek a solution $(N,(\Psi_j)_{j=1}^K)$ of the \emph{inverse equations} \eqref{inv:eq:differential} and \eqref{inv:eq:rows} satisfying
\begin{align}\label{inv:eq:class}
	N-a\e_x\in L^2(0,\infty)\,,\quad N\in AC_{\mathrm{loc}}(0,\infty)\,,\quad (\overline{\e_x}N)(\infty)=a\,,\quad \sum_{j=1}^K\frac{|\Psi_j|^2}{|\lambda_j|}<\infty\,.
\end{align}
For data arising from $q$, the pair defined at the beginning of this subsection satisfies these conditions with $a=a(x)$ by Proposition~\ref{prop:jostdifferentialL2}, Theorem~\ref{thm:highenergyL2} and Lemma~\ref{lem:jost-energy-class}. In general, \eqref{inv:eq:class} and Cauchy--Schwarz give $\beta N\in L^1+L^2$ and $(\Psi_j)_{j=1}^K\in\ell^1$.

\subsection{Continuity of the scattering map}\label{sec:scatteringcontinuity}

We now deduce continuity of the scattering data. For a sequence $(q_n)$ of $L^2$-functions we denote the corresponding objects with a superscript $(n)$; unmarked quantities correspond to $q$.
\begin{proposition}\label{thm:directcontinuity}\label{prop:normingcontinuity}
	The scattering map $\mathscr{S}_0$ is continuous. 
\end{proposition}

\begin{proof}
	Let $q_n,q\in L^2(\R;\R)$ with $q_n\to q$ in $L^2$ and let $(\beta^{(n)},\{\lambda_j^{(n)},\gamma_j^{(n)}\}_{j\geq 1})$ and $(\beta,\{\lambda_j,\gamma_j\}_{j\geq 1})$ be the corresponding scattering data.

	\medskip
	\noindent\emph{Step 1.} We show that $\beta^{(n)}\to\beta$ in $L^2(0,\infty)$. Fix compact intervals $I\Subset(0,\infty)$ and $J\subset\R$. The phases satisfy $a^{(n)}\to a$ locally uniformly and $q_na^{(n)}\to qa$ in $L^2$. Recall the definitions of $T(k)$ and $B(k)$ in~\eqref{eq:backgroundresolvent} and~\eqref{eq:BSdefinition}. The kernel formulas \eqref{eq:BSboundary} and \eqref{eq:backgroundcomplement} give, uniformly for $\lambda\in I$,
	\begin{align*}
		B^{(n)}(\lambda\pm0\ii)&\to B(\lambda\pm0\ii)\,,\\
		(1-B^{(n)}(\lambda\pm0\ii))^{-1}&\to(1-B(\lambda\pm0\ii))^{-1}\,,\\
		T^{(n)}(\lambda\pm0\ii)C_-&\to T(\lambda\pm0\ii)C_-\,,
	\end{align*}
	in operator norm on $L^2$ for the first two limits and from $L^2$ to $C(J)$ with the supremum norm for the third. Here we use Corollary~\ref{cornpm-current} for invertibility.

	Equation~\eqref{eq:meinteq} gives
	\begin{align*}
		m_\e^{(n)}(x,\lambda\pm0\ii)\to m_\e(x,\lambda\pm0\ii)\quad\text{uniformly for } (x,\lambda)\in J\times I\,.
	\end{align*}

	The resolvent identity and
	\begin{align*}
		\|C_+((q_n-q)f)\|_2\leq C\|q_n-q\|_2\|f\|_{H^1}
	\end{align*}
	give, for sufficiently large $n$,
	\begin{align*}
		\|R^{(n)}(k)-R(k)\|_{L^2_+\to H^1_+}\leq C_{q,E}\|q_n-q\|_2,\qquad k\in E\Subset\rho(\BOop).
	\end{align*}
	By Lemma~\ref{lem:zero-source}, the spectral measure $\nu$ in~\eqref{eqn:Cqspectralmeasure} has no atom at zero. Since $C_+q_n\to C_+q$ in $L^2$, norm-resolvent convergence therefore gives
	\begin{align*}
		\frac{\|\beta^{(n)}\|_2^2}{2\pi}=\nu^{(n)}((0,\infty))\to\nu((0,\infty))=\frac{\|\beta\|_2^2}{2\pi}\,.
	\end{align*}

	For $g\in L^2(0,\infty)$ with compact support, Theorem~\ref{thm:meFT-current}, Lemma~\ref{lem:jost-pointwise-bound} and the convergence of $m_\e$ give
	\begin{align*}
		(\Phi^{(n)})^*g\rightharpoonup\Phi^*g\qquad\text{in }L^2_+\,.
	\end{align*}
	Since $C_+q_n\to C_+q$ in $L^2$, we obtain by duality and density
	\begin{align*}
		\beta^{(n)}\rightharpoonup\beta\qquad\text{in }L^2(0,\infty)\,.
	\end{align*}
	This proves the assertion since the norms converge.

	\medskip
	\noindent\emph{Step 2.} Norm-resolvent convergence and a common lower spectral bound give $\lambda_j^{(n)}\to\lambda_j$ for each $j$. The trace formula \eqref{eq:massidentity} gives
	\begin{align*}
		\sum_{j\geq1}|\lambda_j^{(n)}|=\frac{\|q_n\|_2^2}{4\pi}-\frac{\|\beta^{(n)}\|_2^2}{4\pi^2}\to\sum_{j\geq1}|\lambda_j|\,.
	\end{align*}
	Thus, by Scheff\'e's lemma, the eigenvalue sequences converge in $\ell^1$.

	\medskip
	\noindent\emph{Step 3.} Fix $\lambda_j<0$ and choose $x_0$ with $\phi_j(x_0)\ne0$. By Steps~1 and~2,
	\begin{align*}
		m_1^{(n)}(x_0,\lambda_j^{(n)}+z)\rightarrow m_1(x_0,\lambda_j+z)
	\end{align*}
	locally uniformly for $0<|z|<r$, for some $r>0$. Hence the Laurent coefficients at $z=0$ converge. Comparing the first two coefficients in Proposition~\ref{prop:scalarnorming} gives
	\begin{align*}
		&\phi_j^{(n)}(x_0)\to\phi_j(x_0),\qquad \gamma_j^{(n)}\to\gamma_j\,.\qedhere
	\end{align*}
\end{proof}

\subsection{Injectivity of the scattering map}
Let $q_1,q_2\in L^2(\R;\R)$ have the same scattering coefficient $\beta$, negative eigenvalues $\lambda_j$ and norming constants $\gamma_j$. We want to show that $q_1=q_2$. Set 
\begin{align*}
	Q_n:=C_+q_n\,,\qquad a_n:=\exp\left(\ii\int_0^xq_n(y)\dd y\right)\,,\quad \alpha:=a_1/a_2\,.
\end{align*}

Fix $x\in \R$, and take 
\begin{align*}
	\Delta_\e(\lambda)&:=m_\e^{(1)}(\lambda-0\ii)-\alpha m_\e^{(2)}(\lambda-0\ii)\,,\qquad \Delta_j:=\phi_j^{(1)}-\alpha\phi_j^{(2)}\,.
\end{align*}
Since $a_1-\alpha a_2=0$, Lemma~\ref{lem:jost-energy-class} gives $\Delta_\e\in L^2(0,\infty)$ and $\sum_{j\geq 1}|\Delta_j|^2/|\lambda_j|<\infty$. Subtracting $\alpha$ times \eqref{inv:eq:differential} and \eqref{inv:eq:rows} for $q_2$ from the corresponding equations for $q_1$, we obtain
\begin{align*}
	(\ii\lambda\partial_\lambda+\lambda x)\Delta_\e&=\frac{\overline{\beta}}{2\pi} \left(1-\alpha+\sum_{j\geq1}\frac{\Delta_j}{\lambda_j-\lambda} +\mathcal C^-(\beta \Delta_\e)\right),\\
	-\ii(x+\gamma_j)\Delta_j&=1-\alpha+\sum_{\ell\ne j}\frac{\Delta_\ell}{\lambda_\ell-\lambda_j} +\mathcal C(\beta \Delta_\e)(\lambda_j)\,.
\end{align*}

We begin with a formal calculation. Multiplying by $\ii \overline{\Delta_\e}$ and $\overline{\Delta_j}$, respectively, we integrate and sum. Taking the real part gives
\begin{align*}
	-\frac{1}{2}\int_0^\infty\lambda \partial_\lambda |\Delta_\e|^2\dd \lambda+\sum_{j\geq 1}\im \gamma_j|\Delta_j|^2=\re[(1-\overline{\alpha})(Q_1-\alpha Q_2)]\,.
\end{align*}
Integrating by parts in $\lambda$ and using $\im\gamma_j=1/(2|\lambda_j|)$, we would obtain equality in
\begin{align}\label{inv:eq:uniqueness-bound}
	\int_0^\infty |\Delta_\e|^2\dd\lambda +\sum_{j\geq 1}\frac{|\Delta_j|^2}{|\lambda_j|}\leq 2\re [(1-\overline{\alpha})(Q_1-\alpha Q_2)].
\end{align}
In fact, we only know that $\beta \Delta_\e\in L^1$, whereas the symmetry of $\mathcal C^-$ used in the calculation holds on $L^2$.

We prove \eqref{inv:eq:uniqueness-bound} below. To see why it suffices, subtract the expansions \eqref{inv:eq:source}, multiplying the second by $\alpha$ and using the same truncations in both. The truncated differences converge in $L^2$ to $Q_1-\alpha Q_2$. They also converge pointwise as $\beta \Delta_\e\in L^1$ and $(\Delta_j)\in\ell^1$ by Cauchy--Schwarz and \eqref{eq:massidentity}. Thus, for almost every $x$,
\begin{align*}
	|Q_1-\alpha Q_2|^2&=\left|\sum_{j\geq 1}\Delta_j+\frac{1}{2\pi\ii}\int_0^\infty\beta(\lambda)\Delta_\e(\lambda)\dd\lambda\right|^2\\
	&\leq\left(\frac{\|\beta\|_2^2}{4\pi^2}+\sum_{j\geq 1}|\lambda_j|\right) \left(\int_0^\infty|\Delta_\e|^2\dd\lambda +\sum_{j\geq 1}\frac{|\Delta_j|^2}{|\lambda_j|}\right)\\
	&\leq\frac{\|q_1\|_2^2}{2\pi}|1-\alpha||Q_1-\alpha Q_2|\,.
\end{align*}
Since $\alpha'=\ii(q_1-q_2)\alpha$ and $q_n=2\re Q_n$, we obtain 
\begin{align*}
	|\alpha'|=|q_1-q_2|\leq 2|Q_1-\alpha Q_2|+2|Q_2||1-\alpha|\lesssim (1+|Q_2|)|1-\alpha|\,.
\end{align*} 
As $\alpha(0)=1$, Gr\"onwall's inequality gives $\alpha=1$ and thus $q_1=q_2$.

\begin{theorem}\label{inv:new:prop:injectivity}
	The scattering map $\mathscr{S}_0$ is injective on $L^2(\R;\R)$.
\end{theorem}

\begin{proof}
	We justify the formal calculation above by including a smooth weight $g$ in both the integral and the sum. The only possible additional term comes from zero energy. To determine its sign we keep the two solutions separate until the last step.

	Fix $x\in\R$. We introduce the column vectors
	\begin{align*}
		\vec m_\e(\lambda-0\ii)\coloneqq \begin{pmatrix}m_\e^{(1)}(x,\lambda-0\ii)\\m_\e^{(2)}(x,\lambda-0\ii)\end{pmatrix}\,,\quad \vec\phi_j\coloneqq \begin{pmatrix}\phi_j^{(1)}(x)\\\phi_j^{(2)}(x)\end{pmatrix}\,,\quad \vec m_1(k)\coloneqq \begin{pmatrix}m_1^{(1)}(x,k)\\m_1^{(2)}(x,k)\end{pmatrix}\,.
	\end{align*}
	With $\vec{1}\coloneqq (1,1)^*$, \eqref{inv:eq:linear} reads
	\begin{align*}
		\vec m_1(k)=\vec{1}+\int_\R\frac{\dd\vec\nu(\lambda)}{\lambda-k}\,,\qquad \dd\vec\nu(\lambda)\coloneqq \1_{\{\lambda>0\}}\frac{\beta(\lambda)\vec m_\e(\lambda-0\ii)}{2\pi\ii}\dd \lambda +\sum_{j\geq1}\vec\phi_j\delta_{\lambda_j}(\mathrm{d} \lambda)\,.
	\end{align*}
	We also set
	\begin{align*}
		\dd\rho(\lambda)\coloneqq \1_{\{\lambda>0\}}\vec m_\e(\lambda-0\ii)\vec m_\e(\lambda-0\ii)^*\dd \lambda +\sum_{j\geq1}\frac{\vec\phi_j(\vec\phi_j)^*}{|\lambda_j|} \delta_{\lambda_j}(\mathrm{d} \lambda)\,.
	\end{align*}
	Both measures are locally finite and neither charges zero. By Lemma~\ref{lem:jost-energy-class}, \eqref{eq:massidentity} and Cauchy--Schwarz we have $\int_\R(1+|\lambda|)^{-1}\dd|\vec\nu|(\lambda)<\infty$.

	\medskip
	\emph{Step 1.} For $g\in C_c^1(\R;\C)$ write $g[\lambda,\mu]\coloneqq (g(\lambda)-g(\mu))/(\lambda-\mu)$, with $g[\lambda,\lambda]=g'(\lambda)$. We claim that for some Hermitian matrix $C\in\C^{2\times2}$ independent of $g$,
	\begin{equation}\label{inv:eq:weighted-uniqueness}
		\begin{split}
			&\int_\R\! (\lambda g(\lambda))'\dd\rho(\lambda)+g(0)C \\
			&\qquad\qquad =\int_\R\! g(\lambda)\bigl(\dd\vec\nu(\lambda)(\vec{1})^*+\vec{1}\,\dd\vec\nu(\lambda)^*\bigr) -\iint_{\R^2}\! g[\lambda,\mu]\dd\vec\nu(\lambda)\dd\vec\nu(\mu)^*\,.
		\end{split}
	\end{equation}

	The double integral collects the interaction terms in the inverse equations. Its kernel vanishes for a constant weight, as in the formal calculation.

	Suppose first that $g$ vanishes near zero. We evaluate
	\begin{align*}
		\int_\R g(\lambda)\bigl(\vec m_1(\lambda-\ii\eps)\dd\vec\nu(\lambda)^* +\dd\vec\nu(\lambda)\vec m_1(\lambda-\ii\eps)^*\bigr)
	\end{align*}
	in two ways as $\eps\downarrow0$. On $(0,\infty)$, Theorem~\ref{thm:L2sourceboundary}(c) gives local $L^2$ convergence of $\vec m_1(\cdot-\ii\eps)$ and $\beta\vec m_\e(\cdot-0\ii)$ is locally in $L^2$. Since, by \eqref{eq:jostdifferentialL2-2}, we have
	\begin{align*}
		\frac{\ii\overline{\beta(\lambda)}}{2\pi}\vec m_1(\lambda-0\ii) =-\lambda\bigl(\vec m_\e'(\lambda-0\ii)-\ii x\vec m_\e(\lambda-0\ii)\bigr),
	\end{align*}
	the terms involving $x$ cancel and we obtain
	\begin{align*}
		&\lim_{\eps\downarrow0} \int_{(0,\infty)}g(\lambda)\bigl( \vec m_1(\lambda-\ii\eps)\dd\vec\nu(\lambda)^* +\dd\vec\nu(\lambda)\vec m_1(\lambda-\ii\eps)^* \bigr)\\
		&\qquad=-\int_0^\infty g(\lambda)\lambda\bigl(\vec m_\e(\lambda-0\ii)\vec m_\e(\lambda-0\ii)^*\bigr)'\dd\lambda\\
		&\qquad=\int_0^\infty(\lambda g(\lambda))'\vec m_\e(\lambda-0\ii)\vec m_\e(\lambda-0\ii)^*\dd\lambda\,.
	\end{align*}
	At each of the finitely many eigenvalues in the support of $g$, \eqref{eq:Laurentnorming} gives
	\begin{align*}
		\vec m_1(\lambda_j-\ii\eps) =\frac{\vec\phi_j}{\ii\eps}-\ii(x+\gamma_j)\vec\phi_j+o(1)\,.
	\end{align*}
	On adding the adjoint, the pole cancels and the contribution at this eigenvalue tends to $\tfrac{g(\lambda_j)\vec\phi_j(\vec\phi_j)^*}{|\lambda_j|}$, since $2\im\gamma_j=1/|\lambda_j|$.

	On the other hand, inserting the representation of $\vec m_1$ gives the single integral on the right of \eqref{inv:eq:weighted-uniqueness}. After we interchange $\lambda$ and $\mu$ in the first double integral, the two kernels combine to give
	\begin{align*}
		\frac{g(\mu)}{\lambda-\mu+\ii\eps}+\frac{g(\lambda)}{\mu-\lambda-\ii\eps} =-\frac{g(\lambda)-g(\mu)}{\lambda-\mu+\ii\eps}\,.
	\end{align*}
	This kernel tends to $-g[\lambda,\mu]$ off the diagonal and vanishes on it. Its absolute value is bounded by $|g[\lambda,\mu]|$, which is at most $C_g/((1+|\lambda|)(1+|\mu|))$ by compact support and the mean value estimate. Thus dominated convergence applies. Including the diagonal in the double integral on the right of \eqref{inv:eq:weighted-uniqueness} changes the coefficient of $\vec\phi_j(\vec\phi_j)^*$ on the left to
	\begin{align*}
		\frac{g(\lambda_j)}{|\lambda_j|}-g'(\lambda_j) =\frac{g(\lambda_j)+\lambda_j g'(\lambda_j)}{|\lambda_j|}\,.
	\end{align*}

	Fix a real $\chi\in C_c^\infty(\R)$ equal to one near zero. If $g(0)=0$, we may replace $g(\lambda)$ by $g(\lambda)(1-\chi(\lambda/\eta))$ and let $\eta\downarrow0$. The derivatives are uniformly bounded since $g(\lambda)=O(|\lambda|)$ near zero. Thus the same domination applies, and neither measure charges zero. For general $g$, apply this result to $g-g(0)\chi$. This gives \eqref{inv:eq:weighted-uniqueness} with a fixed matrix $C$, Hermitian since $\chi$ is real.

	\medskip
	\emph{Step 2.} To extract $C$, take $g(\lambda)=\chi(\lambda)h_k(\lambda)$ with $h_k(\lambda)\coloneqq -k/(\lambda-k)$ and $k=\ii\eps$, $\eps>0$. Then $g(0)=1$ and
	\begin{align*}
		(\lambda g(\lambda))'=\chi(\lambda)h_k(\lambda)^2+\lambda\chi'(\lambda)h_k(\lambda)\,,\qquad g[\lambda,\mu]=h_k(\mu)\chi[\lambda,\mu]+\frac{k\chi(\lambda)}{(\lambda-k)(\mu-k)}\,.
	\end{align*}
	Since $|h_k|\leq1$ and $h_k\to0$ away from zero as $\eps\downarrow0$, dominated convergence leaves only the last term in $g[\lambda,\mu]$. Thus \eqref{inv:eq:weighted-uniqueness} gives
	\begin{align*}
		C=-k\left(\int_\R\frac{\chi(\lambda)\dd\vec\nu(\lambda)}{\lambda-k}\right) \left(\int_\R\frac{\dd\vec\nu(\mu)^*}{\mu-k}\right)+o(1) =-k\vec m_1(k)\vec m_1(\bar k)^*+o(1)\,.
	\end{align*}
	The first factor differs from $\vec m_1(k)$ by $O(1)$ since $\chi=1$ near zero, the second factor is $\vec m_1(\bar k)^*-(\vec{1})^*$, and $k\vec m_1(\pm\ii\eps)\to0$ by dominated convergence. It follows that $C$ has rank at most one. By Corollary~\ref{thm:lowenergyL2},
	\begin{align*}
		C_{nn}=2\pi P_0^{(n)}(x,x)\geq0\,,\qquad n=1,2\,.
	\end{align*}
	As a Hermitian matrix of rank at most one with nonnegative trace, $C$ is positive semidefinite.

	\medskip
	\emph{Step 3.} Multiply \eqref{inv:eq:weighted-uniqueness} on the left by $w=(1,-\alpha)$ and on the right by $w^*$. Since $w\vec m_\e(\lambda-0\ii)=\Delta_\e(\lambda)$ and $w\vec\phi_j=\Delta_j$, the measures $w\vec\nu$ and $w\rho w^*$ are finite by the discussion preceding the theorem. Taking $g(\lambda)=\chi(\lambda/R)$ and letting $R\to\infty$, the double integral tends to zero since $\sup_{\lambda,\mu}|g[\lambda,\mu]|\leq\|\chi'\|_\infty/R$. Dominated convergence in the remaining terms gives, for almost every $x$,
	\begin{align*}
		\int_0^\infty |\Delta_\e|^2\dd\lambda+ \sum_{j\geq1}\frac{|\Delta_j|^2}{|\lambda_j|}+wCw^* =2\re\bigl[(1-\overline\alpha)(Q_1-\alpha Q_2)\bigr]\,,
	\end{align*}
	since $(w\vec\nu)(\R)=Q_1-\alpha Q_2$. This proves \eqref{inv:eq:uniqueness-bound}.
\end{proof}

\subsection{Closedness of the range of the scattering map}

We conclude this section with a compactness argument which will allow us to restrict the construction of the inverse to a dense class of scattering data.

\begin{proposition}\label{inv:new:thm:closure}
	The range of $\mathscr S_0$ is closed in $\mathrm S_{\mathrm{data}}$ and $\mathscr S_0^{-1}$ is continuous on its range.
\end{proposition}

\begin{proof}
	Let $q_n\in L^2(\R;\R)$ and suppose that
	\begin{align}\label{inv:new:eq:data-convergence}
		\mathscr S_0(q_n)=\bigl(\beta^{(n)},\{\lambda_j^{(n)},\gamma_j^{(n)}\}_{j\geq1}\bigr)\to\bigl(\beta,\{\lambda_j,\gamma_j\}_{j\geq1}\bigr)\quad\text{in }\mathrm S_{\mathrm{data}}\,.
	\end{align}
	By continuity and injectivity of $\mathscr S_0$, it suffices to show that $(q_n)$ is precompact in $L^2(\R)$.

	\medskip

	\emph{Step 1.} We first approximate $C_+q_n$ by functions $u_n$ for which we can estimate both $\|Du_n\|_2$ and $\|xu_n\|_\infty$. In \eqref{inv:eq:source} we replace $\beta^{(n)}$ by a fixed $g\in C_c^\infty(0,\infty)$ and retain the first $J$ eigenfunctions, where $J=0$ or $\lambda_J<0$. For all sufficiently large $n$ we set
	\begin{align*}
		u_n(x)\coloneqq \sum_{j=1}^J\phi^{(n)}_j(x)+\frac{1}{2\pi\ii}\int_0^\infty g(\lambda)m^{(n)}_\e(x,\lambda-0\ii)\dd\lambda\,.
	\end{align*}
	By Theorem~\ref{thm:meFT-current}, the normalisation \eqref{eq:eigennormalisationL2} and \eqref{inv:new:eq:data-convergence},
	\begin{align*}
		\|C_+q_n-u_n\|_2^2&=\frac{1}{2\pi}\|\beta^{(n)}-g\|_2^2+2\pi\sum_{j\geq J+1}|\lambda_j^{(n)}|\\
		&\to\frac{1}{2\pi}\|\beta-g\|_2^2+2\pi\sum_{j\geq J+1}|\lambda_j|\,.
	\end{align*}
	Choosing $g$ and $J$ appropriately, we can make this limit arbitrarily small. Since $q_n=2\re C_+q_n$, it suffices to prove precompactness of $(u_n)$ for fixed $g$ and $J$.

	\medskip

	\emph{Step 2.} We show that $(u_n)$ is bounded in $H^1(\R)$. By the trace formula \eqref{eq:massidentity} we have $\sup_n\|q_n\|_2<\infty$. Since $g$ has compact support and the eigenvalues are uniformly bounded, Theorem~\ref{thm:meFT-current} gives
	\begin{align*}
		\|u_n\|_2^2+\|L_{q_n}u_n\|_2^2=\frac{1}{2\pi}\int_0^\infty(1+\lambda^2)|g(\lambda)|^2\dd\lambda+2\pi\sum_{j=1}^J(1+|\lambda_j^{(n)}|^2)|\lambda_j^{(n)}|\leq C\,.
	\end{align*}
	Moreover, by \eqref{inv:eq:physicalselection} and Cauchy--Schwarz, uniformly in $n$ and $x$,
	\begin{align}\label{inv:eq:compact-weighted}
		\int_0^\infty \frac{|m_\e^{(n)}(x,\lambda-0\ii)|^2}{(1+\lambda)^2}\dd\lambda+\sum_{j\geq1}|\phi_j^{(n)}(x)|\leq C\,.
	\end{align}
	Here we have used the $\ell^1$ bound in \eqref{inv:new:eq:data-convergence}. Since $(1+\lambda)g\in L^2(0,\infty)$, Cauchy--Schwarz gives
	\begin{align*}
		|u_n(x)|\leq\sum_{j=1}^J|\phi_j^{(n)}(x)|+\frac{1}{2\pi}\int_0^\infty |g(\lambda)m^{(n)}_\e(x,\lambda-0\ii)|\dd\lambda\leq C\,.
	\end{align*}
	Consequently,
	\begin{align*}
		\|Du_n\|_2\leq\|L_{q_n}u_n\|_2+\|q_n\|_2\|u_n\|_\infty\leq C\,.
	\end{align*}
	Thus, by Rellich's theorem, $(u_n)$ is precompact in $L^2(-R,R)$ for every $R>0$.

	\medskip

	\emph{Step 3.} To prove precompactness in $L^2(\R)$, we shall show that $|xu_n(x)|\leq C$ uniformly in $x$ and all sufficiently large $n$.

	For $1\leq j\leq J$, $\lambda_j^{(n)}$ stays a positive distance from zero and from the other eigenvalues by \eqref{inv:new:eq:data-convergence}. Since $\sup_n\|\beta^{(n)}\|_2<\infty$ by~\eqref{inv:new:eq:data-convergence}, \eqref{inv:eq:compact-weighted} and Cauchy--Schwarz give
	\begin{align*}
		\int_0^\infty\frac{|\beta^{(n)}(\lambda)m_\e^{(n)}(x,\lambda-0\ii)|}{1+\lambda}\dd\lambda\leq C\,.
	\end{align*}
	Thus, by~\eqref{inv:eq:rows},
	\begin{align*}
		|(x+\gamma_j^{(n)})\phi_j^{(n)}(x)|\leq C_j\biggl(1+\sum_{\ell\geq1}|\phi_\ell^{(n)}(x)|\biggr)\,.
	\end{align*}
	Since $\gamma_j^{(n)}\to\gamma_j$, this and \eqref{inv:eq:compact-weighted} give $|x\phi_j^{(n)}(x)|\leq C_j$.

	We now estimate the integral in $u_n$. Fix $x\in\R$. By Proposition~\ref{prop:jostdifferentialL2}, $g\overline{\e_x}m_\e^{(n)}(\lambda-0\ii)$ is absolutely continuous with compact support in $(0,\infty)$. Since $x\e_x=-\ii\partial_\lambda\e_x$, integration by parts gives
	\begin{align*}
		x\int_0^\infty g(\lambda)m_\e^{(n)}(\lambda-0\ii)\dd\lambda=\ii\int_0^\infty\e_x\,\partial_\lambda\bigl(g\overline{\e_x}m_\e^{(n)}(\lambda-0\ii)\bigr)\dd\lambda\,.
	\end{align*}
	By \eqref{eq:jostdifferentialL2-2}, \eqref{inv:eq:compact-weighted}, Lemma~\ref{cor:uniform-m1} and Cauchy--Schwarz,
	\begin{align*}
		\|\partial_\lambda(g\overline{\e_x}m_\e^{(n)}(\lambda-0\ii))\|_1\leq C
	\end{align*}
	uniformly in $n$ and $x$, since $g\in C_c^\infty(0,\infty)$.

	Together with the bounds on the eigenfunctions from above, this gives $|xu_n(x)|\leq C$ and hence
	\begin{align*}
		\int_{|x|>R}|u_n(x)|^2\dd x\leq\frac{2C^2}{R}\,.
	\end{align*}
	Together with Step~2 this proves precompactness of $(u_n)$ in $L^2(\R)$ and hence, by Step~1, of $(q_n)$. By Proposition~\ref{thm:directcontinuity}, every subsequential limit of $(q_n)$ has the prescribed scattering data.
\end{proof}

\section{Construction of the inverse}

To complete the proof of Theorem~\ref{inv:thm:main}, it remains to show that $\mathscr S_0$ is surjective. By Proposition~\ref{inv:new:thm:closure}, it suffices to show that its range contains a dense subset of $\mathrm S_{\mathrm{data}}$.

We call scattering data \emph{regular} if
\begin{align*}
	\beta\in C_c^\infty(0,\infty)\qquad\text{and}\qquad K=\#\{j\,\colon\,\lambda_j<0\}<\infty\,.
\end{align*}
These data are dense in $\mathrm S_{\mathrm{data}}$. Indeed, we can approximate $\beta$ in $L^2(0,\infty)$ by functions in $C_c^\infty(0,\infty)$ and truncate the sequence of discrete data.

For regular data we shall solve the inverse equations, reconstruct the potential and verify that it has the given scattering data.

\subsection{Solution of the inverse equations}
For fixed $x\in\R$ and $a\in\C$, we seek a solution of~\eqref{inv:eq:differential} and~\eqref{inv:eq:rows} satisfying~\eqref{inv:eq:class}. We put 
\begin{align*}
	\Psi_0\coloneqq N-a\e_x\,,\qquad\Psi\coloneqq (\Psi_0,(\Psi_j)_{j=1}^K)\,.
\end{align*}
We work in the Hilbert space
\begin{align*}
	\HH:=L^2((0,\infty),\dd\lambda)\oplus\C^K\,,\qquad \norm{v}_{\HH}^2:=\norm{v_0}_2^2+\sum_{j=1}^K\frac{|v_j|^2}{|\lambda_j|}\,,
\end{align*}
where we write $v=(v_0,(v_j)_{j=1}^K)$ for an element of $\mathcal{H}$. 

We substitute for $N$ in both equations and multiply~\eqref{inv:eq:rows} by $-\ii|\lambda_j|$. Since $\im\gamma_j=1/(2|\lambda_j|)$, we can write
\begin{align*}
	\ii\lambda\partial_\lambda=\ii\left(\lambda\partial_\lambda+\tfrac12\right)-\tfrac\ii2\,,\qquad -|\lambda_j|(x+\gamma_j)=\lambda_j(x+\re\gamma_j)-\tfrac\ii2\,.
\end{align*}
Thus the same term $-\ii/2$ occurs in both equations. Using $(\ii\partial_\lambda+x)\e_x=0$, we obtain
\begin{align}
	(H_x\Psi)_0-\tfrac\ii2\Psi_0&=\frac{\overline{\beta}}{2\pi}\bigl(1+a\mathcal C^-(\e_x\beta)\bigr)\,,\label{inv:eq:continuous-rearranged}\\
	(H_x\Psi)_j-\tfrac\ii2\Psi_j&=-\ii|\lambda_j|\bigl(1+a\mathcal C(\e_x\beta)(\lambda_j)\bigr)\,,\label{inv:eq:discrete-rearranged}
\end{align}
where
\begin{align}
	\begin{aligned}
		(H_x v)_0(\lambda)& :=\ii(\lambda\partial_\lambda+1/2)v_0+x\lambda v_0-\frac{\overline{\beta}}{2\pi}\mathcal C^-(\beta v_0)+\frac{\overline{\beta}}{2\pi}\sum_{j=1}^K\frac{v_j}{\lambda-\lambda_j}\,,\\
		(H_x v)_j& :=\lambda_j(x+\re\gamma_j)v_j+\ii|\lambda_j|\sum_{\ell\ne j}\frac{v_\ell}{\lambda_\ell-\lambda_j}+\ii|\lambda_j|\mathcal C(\beta v_0)(\lambda_j)\,.
	\end{aligned}\label{inv:eq:Hformal}
\end{align}
We define $H_x$ on the domain 
\begin{align*}
	\dom (H_x)=\{v\in \mathcal{H}\,\colon\, \lambda(\ii \partial_\lambda+x)v_0\in L^2(0,\infty)\}\,.
\end{align*}
To see that $H_x$ is self-adjoint, note that the unitary map from $L^2(0,\infty)$ to $L^2(\R)$
\[
	v_0\mapsto \e^{s/2}\e^{-\ii x\e^s}v_0(\e^s)
\]
takes $\ii(\lambda\partial_\lambda+1/2)+x\lambda$ to $\ii\partial_s$ with domain $H^1(\R)$. The remaining terms define a bounded symmetric operator on $\HH$, since $\mathcal C^-$ is self-adjoint and the two off-diagonal terms are adjoints with respect to the weights $|\lambda_j|^{-1}$. Thus $H_x$ is self-adjoint.

Let $G(x;a)\in\HH$ denote the right-hand sides of \eqref{inv:eq:continuous-rearranged} and \eqref{inv:eq:discrete-rearranged}. By self-adjointness, $(H_x-\ii/2)\Psi=G(x;a)$ has a unique solution in $\dom H_x$, given by
\begin{align}\label{inv:eq:regular-inverse}
	\Psi(x;a)=(H_x-\ii/2)^{-1}G(x;a)\,,\qquad \norm{(H_x-\ii/2)^{-1}}_{\HH\to\HH}\leq2\,.
\end{align}

Since $\beta$ has compact support, \eqref{inv:eq:continuous-rearranged} gives
\begin{align*}
	\partial_\lambda(\overline{\e_x}\Psi_0)=0\qquad\text{for all sufficiently large }\lambda\,.
\end{align*}
Since $\Psi_0\in L^2$, it vanishes there. Thus, for each fixed $x\in\R$ and $a\in\C$, $N=a\e_x+\Psi_0$ and the $\Psi_j$ solve~\eqref{inv:eq:differential} and~\eqref{inv:eq:rows} and satisfy~\eqref{inv:eq:class}. Conversely, for any such solution, \eqref{inv:eq:differential} gives $\Psi\in\dom H_x$, so uniqueness follows from~\eqref{inv:eq:regular-inverse}.

Since $\beta$ has compact support, $G(x;a)$ is affine in $a$ and continuously differentiable in $x$. By~\eqref{inv:eq:regular-inverse}, $\Psi(x;a)$ is therefore affine in $a$ and locally bounded.

To differentiate with respect to $x$, we note that the coefficient of $x$ in~\eqref{inv:eq:Hformal} is the multiplication operator $\Lambda$, given by
\begin{align*}
	\Lambda v:=(\lambda v_0,(\lambda_jv_j)_{j=1}^K)\,,\qquad \dom\Lambda:=\{v\in\HH\,\colon\,\lambda v_0\in L^2(0,\infty)\}\,.
\end{align*}
On $\dom H_x\cap\dom\Lambda$, which is independent of $x$, we have
\begin{align*}
	H_xv=H_0v+x\Lambda v\,.
\end{align*}

As $\Psi_0(x,\cdot;a)$ vanishes for all sufficiently large $\lambda$, independently of $x$ and $a$, we have $\Psi(x;a)\in\dom\Lambda$ and
\begin{align*}
	\|\Lambda\Psi(x;a)\|_{\HH}\lesssim\|\Psi(x;a)\|_{\HH}\,.
\end{align*}
The same bound holds for differences of solutions. Subtracting the equations at $y$ and $x$, we obtain
\begin{align*}
	&(H_x-\ii/2)\bigl(\Psi(y;a)-\Psi(x;a)\bigr)\\
	&\qquad=G(y;a)-G(x;a)-(y-x)\Lambda\Psi(y;a)\,.
\end{align*}
By~\eqref{inv:eq:regular-inverse}, $\Psi$ and thus $\Lambda\Psi$ are continuous in $x$. Setting $y=x+h$ and dividing by $h$, we see that the difference quotients converge locally uniformly in $x$ as $h\to0$. Thus $\Psi$ is continuously differentiable in $x$ and
\begin{align}\label{inv:eq:regular-inverse-derivative}
	\partial_x \Psi(x;a)=(H_x-\ii/2)^{-1}\bigl(\partial_xG(x;a)-\Lambda \Psi(x;a)\bigr)\,.
\end{align}
The $L^2$ bound on $\mathcal C^-$ and Cauchy--Schwarz in~\eqref{inv:eq:continuous-rearranged} and~\eqref{inv:eq:discrete-rearranged} give uniform bounds on $G$ and its first derivatives for $x\in\R$ and $|a|\leq1$. By~\eqref{inv:eq:regular-inverse} and~\eqref{inv:eq:regular-inverse-derivative}, these bounds also hold for $\Psi$.

\subsection{Reconstruction of the potential}\label{inv:sec:reconstruction}
To reconstruct the potential, we again use the expansion~\eqref{inv:eq:source}. Writing $N(x,\lambda;a)$ and $\Psi_j(x;a)$ for the solution of the inverse equations, we put
\begin{align}\label{inv:eq:qdef}
	Q(x,a):=\sum_{j=1}^K\Psi_j(x;a)+\frac1{2\pi\ii}\int_0^\infty \beta(\lambda)N(x,\lambda;a)\dd\lambda.
\end{align}
We now choose $a$ as a function of $x$ by solving the initial value problem
\begin{align}\label{inv:eq:phaseODE}
	a'(x)=2\ii \left( \re Q(x,a(x))\right) a(x),\qquad a(0)=1.
\end{align}
By~\eqref{inv:eq:qdef}, $Q$ is $C^1$ in $x$ and affine in $a$. Thus~\eqref{inv:eq:phaseODE} has a unique local solution, which extends globally since $(|a|^2)'=0$. We now write
\begin{equation*}
	Q(x):=Q(x,a(x)) \,, \qquad N(x,\lambda):=N(x,\lambda;a(x)) \,, \qquad \Psi_j(x):=\Psi_j(x;a(x))\,.
\end{equation*}
We will show that the reconstructed potential is
\begin{align*}
	2\re Q\,.
\end{align*}

The preceding bounds and~\eqref{inv:eq:qdef}--\eqref{inv:eq:phaseODE} give $Q,a'\in L^\infty$. Moreover, $N-a(x)\e_x$ and the $\Psi_j$ are continuously differentiable in $x$ with bounded derivatives in $L^2(0,\infty)$ and $\C$, respectively. Since $\beta(\lambda)/\lambda$ is bounded, \eqref{inv:eq:differential} gives $C^1$ dependence of $N$ on $x$ in $H^1_{\loc}([0,\infty))$ and, uniformly in $x$,
\begin{align}\label{inv:eq:N-H1}
	\|\overline{\e_x}N-a(x)\|_{H^1(0,\infty)}^2=\|N-a(x)\e_x\|_2^2+\|(\ii\partial_\lambda+x)N\|_2^2\lesssim1\,.
\end{align}
Thus $N$ is bounded by Sobolev embedding.

The following proposition shows, in particular, that the reconstructed potential belongs to $L^2(\R)$.

\begin{proposition}\label{inv:prop:global-bound}
	As $|x|\to\infty$,
	\begin{align*}
		Q(x)=O(|x|^{-1})\,,\qquad \Psi_j(x)=\frac{\ii}{x}+O(|x|^{-2})\,,\qquad 1\leq j\leq K\,.
	\end{align*}
	In particular, $Q,\Psi_j\in L^2(\R)$. Moreover, as $x\to+\infty$,
	\[
		\sup_{\lambda>0}\left|\overline{\e_x(\lambda)}N(x,\lambda)-a(x)\right|=O(x^{-1})\,.
	\]
\end{proposition}
\begin{proof}
	For $v(\lambda)=\beta(\lambda)$ or $v(\lambda)=\beta(\lambda)/(\lambda-\lambda_j)$, integration by parts and \eqref{inv:eq:N-H1} give
	\begin{align*}
		\int_0^\infty v(\lambda)N(x,\lambda)\dd\lambda=\frac{\ii}{x}\int_0^\infty\e_x(\lambda)\partial_\lambda\bigl(v\overline{\e_x}N\bigr)(\lambda)\dd\lambda=O(|x|^{-1})\,.
	\end{align*}
	Since the right-hand side of~\eqref{inv:eq:rows} is bounded, $\Psi_j(x)=O(|x|^{-1})$. Substituting this back into~\eqref{inv:eq:rows} gives
	\begin{align*}
		-\ii(x+\gamma_j)\Psi_j(x)=1+O(|x|^{-1})\,.
	\end{align*}
	This proves the assertion for $\Psi_j$ and, by~\eqref{inv:eq:qdef}, for $Q$.

	To prove the last assertion, we extend $\beta N$ by zero to $\R$. Then $\mathcal C^-(\beta N)=-C_-(\beta N)$ on $(0,\infty)$. For $x>0$ the symbol $x-\eta$ of $\ii\partial_\lambda+x$ is at least $x$ on $\eta<0$. Hence
	\begin{align*}
		x\|\mathcal C^-(\beta N)\|_2\leq\|(\ii\partial_\lambda+x)(\beta N)\|_2=\|\partial_\lambda(\overline{\e_x}\beta N)\|_2\lesssim1\,.
	\end{align*}
	Multiplying~\eqref{inv:eq:differential} by $\e^{-\ii x\lambda}/(\ii\lambda)$ and integrating, we obtain
	\begin{align*}
		&\overline{\e_x(\lambda)}N(x,\lambda)-a(x)\\
		&\qquad=\frac{\ii}{2\pi}\int_\lambda^\infty\e^{-\ii x\mu}\frac{\overline{\beta(\mu)}}{\mu}\left(1+\mathcal C^-(\beta N)(\mu)+\sum_{j=1}^K\frac{\Psi_j(x)}{\lambda_j-\mu}\right)\dd\mu\,.
	\end{align*}
	The terms with $\mathcal C^-(\beta N)$ and $\Psi_j$ are $O(x^{-1})$ uniformly in $\lambda$ by Cauchy--Schwarz and the preceding estimates. For the remaining term, putting $v(\mu)=\overline{\beta(\mu)}/\mu$ and integrating by parts gives
	\begin{align*}
		\sup_{\lambda>0}\left|\int_\lambda^\infty\e^{-\ii x\mu}v(\mu)\dd\mu\right|&\leq\frac{\|v\|_\infty+\|v'\|_1}{x}\,.\qedhere
	\end{align*}
\end{proof}

\subsection{Recovery of the scattering data}

Recall that we obtained~\eqref{inv:eq:differential} and~\eqref{inv:eq:rows} by eliminating $m_1$. We now put
\begin{align*}
	M(x,k):=1+\mathcal C(\beta N(x,\cdot))(k)+\sum_{j=1}^K\frac{\Psi_j(x)}{\lambda_j-k}\,.
\end{align*}
Since $\beta\in C_c^\infty(0,\infty)$ and $K<\infty$, $M(x,\cdot)$ is analytic at zero.

We recover the analogue of Proposition~\ref{prop:josttwopoint} from the inverse equations.

\begin{lemma}\label{inv:lem:product-M}
	For regular data, $x,y\in\R$ and $k\in\rho(\Lambda)$,
	\begin{align}\label{inv:eq:product-M}
		\begin{aligned}
			&\frac{M(x,k)\overline{M(y,\bar k)}-a(x)\overline{a(y)}}{k}\\
			&\quad=\bigl(\ii(x-y)-\partial_k\bigr)\biggl[\sum_{j=1}^K\frac{\Psi_j(x)\overline{\Psi_j(y)}}{|\lambda_j|(\lambda_j-k)} +\int_0^\infty\frac{N(x,\lambda)\overline{N(y,\lambda)}-a(x)\overline{a(y)}\e^{\ii(x-y)\lambda}}{\lambda-k}\dd\lambda\biggr]\,.
		\end{aligned}
	\end{align}
\end{lemma}

\begin{proof}
	\emph{Step 1.} For $\lambda>0$, \eqref{inv:eq:differential} and the definition of $M$ give
	\begin{align*}
		(\partial_\lambda-\ii x)N(x,\lambda)=\frac{\overline{\beta(\lambda)}}{2\pi\ii\lambda}M(x,\lambda-0\ii)\,,
	\end{align*}
	and
	\begin{align*}
		M(x,\lambda+0\ii)-M(x,\lambda-0\ii)=\beta(\lambda)N(x,\lambda)\,.
	\end{align*}
	Since $\beta N(x,\cdot)\in H^1(\R)$ after extension by zero, the boundary values are attained uniformly.

	Applying these identities at $x$ and $y$, we obtain
	\begin{align*}
		&\bigl(\ii(x-y)-\partial_\lambda\bigr)\bigl(N(x,\lambda)\overline{N(y,\lambda)}\bigr)\\
		&\qquad=\frac{\beta(\lambda)N(x,\lambda)\overline{M(y,\lambda-0\ii)}-\overline{\beta(\lambda)}M(x,\lambda-0\ii)\overline{N(y,\lambda)}}{2\pi\ii\lambda}\\
		&\qquad=\frac{M(x,\lambda+0\ii)\overline{M(y,\lambda-0\ii)}-M(x,\lambda-0\ii)\overline{M(y,\lambda+0\ii)}}{2\pi\ii\lambda}\,.
	\end{align*}

	At $\lambda_j$, by~\eqref{inv:eq:rows},
	\begin{align*}
		M(x,k)=\frac{\Psi_j(x)}{\lambda_j-k}-\ii(x+\gamma_j)\Psi_j(x)+O(|k-\lambda_j|)\,.
	\end{align*}
	Since $-\ii(x+\gamma_j)+\ii(y+\overline{\gamma_j})=|\lambda_j|^{-1}-\ii(x-y)$, we have
	\begin{align*}
		&M(x,k)\overline{M(y,\bar k)}\\
		&\quad=\Psi_j(x)\overline{\Psi_j(y)}\left(\frac1{(\lambda_j-k)^2}+\frac{|\lambda_j|^{-1}-\ii(x-y)}{\lambda_j-k}\right)+O(1)\,.
	\end{align*}
	Thus, using $1/k=1/\lambda_j+(\lambda_j-k)/\lambda_j^2+O(|k-\lambda_j|^2)$, we obtain
	\begin{align*}
		\frac{M(x,k)\overline{M(y,\bar k)}}k=\bigl(\ii(x-y)-\partial_k\bigr)\frac{\Psi_j(x)\overline{\Psi_j(y)}}{|\lambda_j|(\lambda_j-k)}+O(1)\,.
	\end{align*}

	From $M(x,k)\overline{M(y,\bar k)}/k$ we subtract $M(x,0)\overline{M(y,0)}/k$ and the sum of the displayed terms at the $\lambda_j$. Since $M$ is analytic at zero, the resulting function is analytic in each half-plane, continuous up to either side of the real axis and $O(|k|^{-1})$ at infinity. Applying Cauchy's formula in the upper and lower half-discs of radius $R$, adding and letting $R\to\infty$, we obtain
	\begin{align*}
		&\frac{M(x,k)\overline{M(y,\bar k)}-M(x,0)\overline{M(y,0)}}k\\
		&\quad=\int_0^\infty\frac{(\ii(x-y)-\partial_\lambda)\bigl(N(x,\lambda)\overline{N(y,\lambda)}\bigr)}{\lambda-k}\dd\lambda+\bigl(\ii(x-y)-\partial_k\bigr)\sum_{j=1}^K\frac{\Psi_j(x)\overline{\Psi_j(y)}}{|\lambda_j|(\lambda_j-k)}\,.
	\end{align*}
	As $(\ii(x-y)-\partial_\lambda)\e^{\ii(x-y)\lambda}=0$, we may subtract $a(x)\overline{a(y)}\e^{\ii(x-y)\lambda}$ from $N(x,\lambda)\overline{N(y,\lambda)}$ in the integral. The difference vanishes for $\lambda$ beyond the support of $\beta$. Integrating by parts gives~\eqref{inv:eq:product-M} with the additional term
	\begin{align*}
		\frac{M(x,0)\overline{M(y,0)}-N(x,0+)\overline{N(y,0+)}}k
	\end{align*}
	on the right. By continuity this also holds for $k<0$ away from the poles.

	\medskip
	\noindent\emph{Step 2.} We show that the two products at zero agree. Multiplying the identity just obtained by $k$ and letting $k\to-\infty$, we obtain
	\begin{align}\label{inv:eq:two-point-endpoints}
		\begin{aligned}
			&\ii(x-y)\biggl[\sum_{j=1}^K\frac{\Psi_j(x)\overline{\Psi_j(y)}}{|\lambda_j|}+\int_0^\infty\bigl(N(x,\lambda)\overline{N(y,\lambda)}-a(x)\overline{a(y)}\e^{\ii(x-y)\lambda}\bigr)\dd\lambda\biggr]\\
			&\qquad \qquad \qquad \qquad=a(x)\overline{a(y)}-1+M(x,0)\overline{M(y,0)}-N(x,0+)\overline{N(y,0+)}\,.
		\end{aligned}
	\end{align}
	Taking $y=x$ gives
	\begin{align*}
		|M(x,0)|=|N(x,0+)|\,.
	\end{align*}
	Thus the additional term vanishes on the diagonal. Taking $y=x$ and $k<0$ away from the poles gives
	\begin{align}\label{inv:eq:diagonal-product}
		|M(x,k)|^2=-k\sum_{j=1}^K\frac{|\Psi_j(x)|^2}{|\lambda_j|(\lambda_j-k)^2}-k\int_0^\infty\frac{|N(x,\lambda)|^2}{(\lambda-k)^2}\dd\lambda\,,
	\end{align}
	where we used $-k\int_0^\infty(\lambda-k)^{-2}\dd\lambda=1$. Since $|N(x,\lambda)|=1$ for $\lambda$ beyond the support of $\beta$, we have $|M(x,k)|^2\gtrsim |k|$ as $k\uparrow 0$. Thus $M(x,0)\ne0$, since otherwise analyticity would give $|M(x,k)|^2=O(k^2)$ as $k\to0$.

	We may therefore write
	\begin{align*}
		N(x,0+)=\omega(x)M(x,0)\,,\qquad |\omega(x)|=1\,.
	\end{align*}
	Since $x\mapsto N(x,\cdot)$ is $C^1$ in $H^1_{\mathrm{loc}}([0,\infty))$, $N(\cdot,0+)$, $M(\cdot,0)$ and hence $\omega$ are $C^1$.

	Substituting in~\eqref{inv:eq:two-point-endpoints}, differentiating in $x$ and setting $y=x$, we obtain, using $a'=2\ii \re Q a$ by~\eqref{inv:eq:phaseODE},
	\begin{align*}
		\ii|M(x,0)|^2\omega'(x)\overline{\omega(x)}=\int_0^\infty\bigl(|N(x,\lambda)|^2-1\bigr)\dd\lambda+\sum_{j=1}^K\frac{|\Psi_j(x)|^2}{|\lambda_j|}-2 \re Q(x)\,.
	\end{align*}
	To see that the right-hand side vanishes, we use~\eqref{inv:eq:diagonal-product} once more. By~\eqref{inv:eq:qdef}, we have as $k\to-\infty$
	\begin{align*}
		M(x,k)=1-\frac{Q(x)}k+O(|k|^{-2})\,,\qquad |M(x,k)|^2=1-\frac{2\re Q(x)}k+O(|k|^{-2})\,.
	\end{align*}
	Subtracting $1=-k\int_0^\infty(\lambda-k)^{-2}\dd\lambda$ from~\eqref{inv:eq:diagonal-product} and comparing the coefficients of $1/k$ gives the required identity, the analogue of Corollary~\ref{cor:localtrace}. Hence $\omega$ is constant and the two products at zero agree.
\end{proof}

We first show that $Q\in L^2_+(\R)$. In view of \eqref{inv:eq:qdef}, we define, for $g\in C_c^\infty(0,\infty)\oplus\C^K\subset\HH$,
\begin{align}\label{reg:eq:homotopy-transform}
	(\mathcal T g)(x)\coloneqq \frac1{\sqrt{2\pi}}\left(\int_0^\infty g_0(\lambda)N(x,\lambda)\dd\lambda+\sum_{j=1}^K\frac{g_j\Psi_j(x)}{|\lambda_j|}\right).
\end{align}
For $h\in C_c^\infty(\R)$ the formal adjoint is given by
\begin{align*}
	(\mathcal T^*h)_0(\lambda)=\frac1{\sqrt{2\pi}}\int_\R h(x)\overline{N(x,\lambda)}\dd x\,,\qquad (\mathcal T^*h)_j=\frac1{\sqrt{2\pi}}\int_\R h(x)\overline{\Psi_j(x)}\dd x\,.
\end{align*}
Since $N$ is bounded and $(\mathcal T^*h)_0=\widehat{\overline a h}$ for all sufficiently large $\lambda$, we have $\mathcal T^*h\in\HH$.

We use the leading term in \eqref{inv:eq:product-M} as $k\to-\infty$ to prove the Plancherel formula and differentiate the identity in $x$ and $y$ to determine the action of $\BOop$ on the range of $\mathcal T$.

\begin{proposition}\label{inv:prop:plancherel}
	For regular data, $\mathcal T$ extends to a bounded operator from $\HH$ to $L^2(\R)$ and, for $h\in L^2(\R)$,
	\begin{align}\label{inv:direct:identity}
		\norm{\mathcal T^*h}_{\HH}^2=\norm{C_+h}_2^2\,.
	\end{align}
	In particular, $\ran\mathcal T=L^2_+(\R)$ and $Q\in L^2_+(\R)$.
\end{proposition}

\begin{proof}
	\eqref{inv:direct:identity} amounts to showing that
	\begin{align*}
		\mathcal T\mathcal T^*=C_+\,.
	\end{align*}
	Multiplying~\eqref{inv:eq:product-M} by $k$ and letting $k\to-\infty$, we obtain, for $x\ne y$,
	\begin{align*}
		&\int_0^\infty\bigl(N(x,\lambda)\overline{N(y,\lambda)}-a(x)\overline{a(y)}\e^{\ii(x-y)\lambda}\bigr)\dd\lambda\\
		&\qquad+\sum_{j=1}^K\frac{\Psi_j(x)\overline{\Psi_j(y)}}{|\lambda_j|}=\frac{a(x)\overline{a(y)}-1}{\ii(x-y)}\,.
	\end{align*}
	Let $h\in C_c^\infty(\R)$. By the formula for $C_+$ and $|a|=1$,
	\begin{align*}
		C_+h(x)-a(x)C_+(\overline a h)(x)=\frac1{2\pi\ii}\int_\R\frac{a(x)\overline{a(y)}-1}{x-y}h(y)\dd y\,.
	\end{align*}
	The integral is absolutely convergent since $a'$ is bounded. Multiplying the preceding two-point identity by $\overline{h(x)}h(y)/(2\pi)$ and integrating in $x$ and $y$, we thus obtain
	\begin{align*}
		\|\mathcal T^*h\|_{\HH}^2-\|C_+(\overline a h)\|_2^2&=\langle C_+h-aC_+(\overline a h),h\rangle\\
		&=\|C_+h\|_2^2-\|C_+(\overline a h)\|_2^2\,.
	\end{align*}

	Thus $\mathcal T^*$ extends by density to $L^2(\R)$ and $\mathcal T$ extends by duality to $\HH$. Since $\mathcal T\mathcal T^*=C_+$ and $\mathcal T^*$ vanishes on $L^2_-(\R)$, we have $\ran\mathcal T=L^2_+(\R)$. In particular, by~\eqref{inv:eq:qdef},
	\begin{equation*}
		Q=\mathcal T\left(\frac{\beta}{\ii\sqrt{2\pi}},\big(\sqrt{2\pi}\,|\lambda_j|\big)_{j=1}^K\right)\in L^2_+(\R)\,.\qedhere
	\end{equation*}
\end{proof}

We now define the reconstructed potential as
\begin{equation}\label{eq:qreconstructed}
	q:=2\re Q \,.
\end{equation}

\begin{lemma}\label{inv:lem:regular-spatial}
	Let the scattering data be regular and let $g\in\dom\Lambda$. Then
	\begin{align*}
		\mathcal T g\in\dom\BOop\,,\qquad \BOop\mathcal T g=\mathcal T\Lambda g\,.
	\end{align*}
	Moreover, for $\lambda>0$ and $1\leq j\leq K$,
	\begin{align}\label{inv:eq:spatial-eigenfunctions}
		(D-\lambda)N(\cdot,\lambda)=C_+\bigl(qN(\cdot,\lambda)\bigr)\,,\qquad \BOop\Psi_j=\lambda_j\Psi_j\,.
	\end{align}
	The equation for $N$ holds in the sense of distributions in $x$.
\end{lemma}

\begin{proof}
	Let $\widehat h\in C_c^\infty(0,\infty)$. We first show that
	\begin{align*}
		\|\mathcal T^*\BOop h-\Lambda\mathcal T^*h\|_{\HH}^2=0\,.
	\end{align*}
	The first assertion will then follow by duality.

	\medskip
	\noindent\emph{Step 1.} By Proposition~\ref{inv:prop:plancherel}, $\ran\mathcal T=L^2_+(\R)$, so
	\begin{align*}
		\mathcal T^*\BOop h=\mathcal T^*(Dh-C_+(qh))=\mathcal T^*((D-q)h)\,.
	\end{align*}
	We put
	\begin{align*}
		W(x,\lambda)\coloneqq (D-q-\lambda)N(x,\lambda)\,,\qquad W_j(x)\coloneqq (D-q-\lambda_j)\Psi_j(x)\,.
	\end{align*}
	The formula for $\mathcal T^*$ applies by density to $h$ and $(D-q)h$ in $L^1\cap L^2$. Integrating by parts in $x$, we obtain in $L^2(0,R)$ for every $R>0$,
	\begin{align*}
		&\sqrt{2\pi}\bigl((\mathcal T^*\BOop h)_0(\lambda)-\lambda(\mathcal T^*h)_0(\lambda)\bigr)\\
		&\qquad=\int_\R\bigl((D-q-\lambda)h\bigr)(x)\overline{N(x,\lambda)}\dd x=\int_\R h(x)\overline{W(x,\lambda)}\dd x\,.
	\end{align*}
	We argue similarly for the discrete components. Since $Da=qa$ by~\eqref{inv:eq:phaseODE}, we have
	\begin{align*}
		W(x,\lambda)=(D-q-\lambda)\bigl(N(x,\lambda)-a(x)\e_x(\lambda)\bigr)\,.
	\end{align*}
	Thus $W$ vanishes for $\lambda$ beyond the support of $\beta$, so $\mathcal T^*h\in\dom\Lambda$. Expanding the square gives
	\begin{align}\label{inv:eq:W-square}
		\begin{aligned}
			&2\pi\|\mathcal T^*\BOop h-\Lambda\mathcal T^*h\|_{\HH}^2\\
			&\quad=\int_{\R^2}\overline{h(x)}h(y)\left(\int_0^\infty W(x,\lambda)\overline{W(y,\lambda)}\dd\lambda+\sum_{j=1}^K\frac{W_j(x)\overline{W_j(y)}}{|\lambda_j|}\right)\dd x\dd y\,.
		\end{aligned}
	\end{align}
	Here Fubini's theorem applies since~\eqref{inv:eq:N-H1} and the bounds on the $x$-derivatives of $N-a(x)\e_x$ and the $\Psi_j$ give, uniformly in $x$,
	\begin{align}\label{inv:eq:W-bound}
		\|W(x,\cdot)\|_2^2+\sum_{j=1}^K\frac{|W_j(x)|^2}{|\lambda_j|}\lesssim1\,.
	\end{align}

	\medskip
	\noindent\emph{Step 2.} For $k$ real and sufficiently negative, we obtain the products in~\eqref{inv:eq:W-square} by applying $D_x-q(x)-k$ and $-D_y-q(y)-k$ to~\eqref{inv:eq:product-M}. We first move $-a(x)\overline{a(y)}/k$ to the right. Since $Da=qa$, applying the two operators to $a(x)\overline{a(y)}/k$ gives $ka(x)\overline{a(y)}$. The point is that both operators commute with $\ii(x-y)-\partial_k$, since
	\begin{align*}
		[D_x,\ii(x-y)]=[-D_y,\ii(x-y)]=1\,,\qquad [-k,-\partial_k]=-1\,.
	\end{align*}
	We may therefore apply both operators inside the square brackets, differentiating under the integral by Step 1. We have
	\begin{align*}
		(D_x-q(x)-k)N(x,\lambda)&=W(x,\lambda)+(\lambda-k)N(x,\lambda)\,,\\
		(D_x-q(x)-k)\bigl(a(x)\e_x(\lambda)\bigr)&=(\lambda-k)a(x)\e_x(\lambda)\,.
	\end{align*}
	Using the conjugate identities in $y$, we see that the only term retaining the denominator $\lambda-k$ is
	\begin{align*}
		\frac{W(x,\lambda)\overline{W(y,\lambda)}}{\lambda-k}\,.
	\end{align*}
	The remaining terms are polynomial in $k$. Since $\partial_k(\lambda-k)^{-1}=O(|k|^{-2})$ uniformly for $\lambda \geq 0$ as $k\to -\infty$, only multiplication by $\ii(x-y)$ contributes to the coefficient of $1/k$. We argue similarly for the sum.

	On the other hand, by~\eqref{inv:eq:qdef}, $q=Q+\overline Q$ and~\eqref{inv:eq:W-bound},
	\begin{align*}
		(D-q-k)M(x,k)&=-k-\overline{Q(x)}+\mathcal C(\beta W(x,\cdot))(k)+\sum_{j=1}^K\frac{W_j(x)}{\lambda_j-k}\\
		&=-k-\overline{Q(x)}-\frac{b(x)}k+O(|k|^{-2})\,,
	\end{align*}
	uniformly in $x$, where
	\begin{align*}
		b(x)=\frac1{2\pi\ii}\int_0^\infty\beta(\lambda)W(x,\lambda)\dd\lambda+\sum_{j=1}^K W_j(x)\,.
	\end{align*}

	Comparing the coefficients of $1/k$ in the differentiated identity, we obtain
	\begin{align*}
		&-\ii(x-y)\left(\int_0^\infty W(x,\lambda)\overline{W(y,\lambda)}\dd\lambda+\sum_{j=1}^K\frac{W_j(x)\overline{W_j(y)}}{|\lambda_j|}\right)\\
		&\qquad=\overline{Q(x)}Q(y)+b(x)+\overline{b(y)}\,.
	\end{align*}
	Taking $y=x$ gives
	\begin{align*}
		|Q(x)|^2+2\re b(x)=0\,.
	\end{align*}
	Thus the terms containing $\frac12 h(x)$ cancel in the formula for $C_+$, and we obtain
	\begin{align*}
		&-\frac1{2\pi\ii}\int_\R\frac{\overline{Q(x)}Q(y)+b(x)+\overline{b(y)}}{x-y}h(y)\dd y\\
		&\qquad=\overline{Q(x)}C_+(Qh)(x)+b(x)C_+h(x)+C_+(\overline b h)(x)\\
		&\qquad=C_+(\overline b h)(x)-\overline{b(x)}h(x)\,.
	\end{align*}
	Here we used $C_+h=h$ and $C_+(Qh)=Qh$, since $Q\in L^2_+$ by Proposition~\ref{inv:prop:plancherel}. The integral is absolutely convergent by~\eqref{inv:eq:W-bound}. Thus~\eqref{inv:eq:W-square} gives
	\begin{align*}
		\|\mathcal T^*\BOop h-\Lambda\mathcal T^*h\|_{\HH}^2=\langle C_+(\overline b h)-\overline b h,h\rangle=0\,.
	\end{align*}

	Hence, for $g\in\dom\Lambda$,
	\begin{align*}
		\langle\mathcal T g,\BOop h\rangle=\langle g,\mathcal T^*\BOop h\rangle_{\HH}=\langle g,\Lambda\mathcal T^*h\rangle_{\HH}=\langle\mathcal T\Lambda g,h\rangle\,.
	\end{align*}
    By density, this holds for every $h\in H^1_+=\dom\BOop$. Since $\BOop$ is self-adjoint, it follows that $\mathcal T g\in\dom\BOop$ and $\BOop\mathcal T g=\mathcal T\Lambda g$.
    
	Taking $g_j=1$ and all other components zero gives $\BOop\Psi_j=\lambda_j\Psi_j$. With $g=(g_0,0)$ and $g_0\in C_c^\infty(0,\infty)$ we obtain, in the sense of distributions in $x$,
	\begin{align*}
		\int_0^\infty g_0(\lambda)\bigl[(D-\lambda)N(\cdot,\lambda)-C_+\bigl(qN(\cdot,\lambda)\bigr)\bigr]\dd\lambda=0\,.
	\end{align*}
	Since $N$ is bounded and continuous in $\lambda$, dominated convergence implies continuity of $N(\cdot,\lambda)$ in $L^2_{\loc}(\R)$ and of $qN(\cdot,\lambda)$ in $L^2(\R)$. This proves~\eqref{inv:eq:spatial-eigenfunctions} for every $\lambda>0$.
\end{proof}

To identify the solutions of~\eqref{inv:eq:spatial-eigenfunctions}, we need only determine their normalisations. For this we use the asymptotics as $x\to+\infty$ in Proposition~\ref{inv:prop:global-bound}.

\begin{proposition}\label{reg:prop:identification}
	For regular data, let $q$ be given by~\eqref{eq:qreconstructed}. Then $\mathcal T$ is unitary from $\HH$ onto $L^2_+(\R)$ and
	\begin{align*}
		\mathcal T^{-1}\BOop\mathcal T=\Lambda
	\end{align*}
	as self-adjoint operators. Moreover,
	\begin{align*}
		N(x,\lambda)=m_\e(x,\lambda-0\ii)\,,\qquad \Psi_j(x)=\phi_j(x)
	\end{align*}
	for $\lambda>0$ and $1\leq j\leq K$, respectively, and
	\begin{align*}
		\mathscr S_0(q)=\bigl(\beta,\{\lambda_j,\gamma_j\}_{j\geq1}\bigr)\,.
	\end{align*}
\end{proposition}

\begin{proof}
	Since $N$ is bounded and $qN(\cdot,\lambda)\in L^2(\R)$, Lemma~\ref{inv:lem:regular-spatial} implies local absolute continuity of $N(\cdot,\lambda)$. By~\eqref{inv:eq:phaseODE} and Proposition~\ref{inv:prop:global-bound}, we have
	\begin{align*}
		a(x)=\exp\left(\ii\int_0^xq(y)\dd y\right)\,,\qquad \e^{-\ii x\lambda}a(x)^{-1}N(x,\lambda)\to1\quad\text{as }x\to+\infty\,.
	\end{align*}
	Thus $N(x,\lambda)=m_\e(x,\lambda-0\ii)$ by Lemma~\ref{lem:uniqueme-current}.

	By Lemma~\ref{inv:lem:regular-spatial} and Proposition~\ref{inv:prop:global-bound}, $\Psi_j$ is an eigenfunction at $\lambda_j$ with $x\Psi_j(x)\to\ii$ as $x\to+\infty$. The eigenfunction with normalisation~\eqref{eq:eigennormalisationL2} has the same leading term $\ii/x$ by Theorem~\ref{thm:fixptdecay}(b). Since $\lambda_j$ is simple, the two coincide.

	By~\eqref{eqn:Phif-current} and~\eqref{reg:eq:homotopy-transform}, initially for $g_0\in C_c^\infty(0,\infty)$ and then by density,
	\begin{align*}
		\mathcal T g=\Phi^*g_0+\frac1{\sqrt{2\pi}}\sum_{j=1}^K\frac{g_j\Psi_j}{|\lambda_j|}\,.
	\end{align*}
	By Theorem~\ref{thm:meFT-current}, $\Phi^*$ is an isometry onto the absolutely continuous subspace of $\BOop$. Since the $\lambda_j$ are distinct, these terms are mutually orthogonal and
	\begin{align*}
		\|\mathcal T g\|_2^2=\|g_0\|_2^2+\frac1{2\pi}\sum_{j=1}^K\frac{|g_j|^2\|\Psi_j\|_2^2}{|\lambda_j|^2}=\|g\|_{\HH}^2\,.
	\end{align*}
	By Proposition~\ref{inv:prop:plancherel}, $\ran\mathcal T=L^2_+(\R)$, so $\mathcal T$ is unitary. Lemma~\ref{inv:lem:regular-spatial} now gives
	\begin{align*}
		\Lambda\subseteq\mathcal T^{-1}\BOop\mathcal T\,.
	\end{align*}
	The inclusion is an equality by self-adjointness. Hence $\lambda_1,\ldots,\lambda_K$ are all the eigenvalues of $\BOop$ and $\Psi_j=\phi_j$.

	Finally, by~\eqref{inv:eq:qdef} and Proposition~\ref{inv:prop:plancherel},
	\begin{align*}
		C_+q=\sum_{j=1}^K\phi_j+\frac1{\ii\sqrt{2\pi}}\Phi^*\beta\,.
	\end{align*}
	Applying $\Phi$ gives $\ii\sqrt{2\pi}\,\Phi(C_+q)=\beta$, as in~\eqref{eqn:betadef-current}. Moreover, by~\eqref{inv:eq:rows},
	\begin{align*}
		x\phi_j-\ii+\gamma_j\phi_j=\ii\sum_{\ell\ne j}\frac{\phi_\ell}{\lambda_\ell-\lambda_j}+\frac1{\sqrt{2\pi}}\Phi^*\left(\frac{\beta}{\cdot-\lambda_j}\right).
	\end{align*}
	The right-hand side is orthogonal to $\phi_j$, so $\gamma_j$ is the norming constant by~\eqref{eq:normingconstantdefinition}.
\end{proof}		

\begin{proof}[Proof of Theorem~\ref{inv:thm:main}]
	By Proposition~\ref{thm:directcontinuity} and Theorem~\ref{inv:new:prop:injectivity}, $\mathscr S_0$ is continuous and injective. Together with Proposition~\ref{inv:new:thm:closure}, this shows that $\mathscr S_0$ is a homeomorphism onto its closed range. By Proposition~\ref{reg:prop:identification}, this range contains the regular data, which are dense in $\mathrm S_{\mathrm{data}}$. This completes the proof.
\end{proof}

\begin{example}
	Take $\beta=0$ and a single negative eigenvalue $\lambda_1$, with $\gamma_1=-x_0-\ii/(2\lambda_1)$ for some $x_0\in\R$. By~\eqref{inv:eq:rows} and~\eqref{inv:eq:qdef},
	\begin{align*}
		Q(x,a)=\Psi_1(x;a)=\frac{\ii}{x+\gamma_1}\,.
	\end{align*}
	Thus we recover the one-soliton potential
	\begin{align}\label{eq:inversesoliton}
		q(x)=2 \re Q(x,a(x)) = \frac{-4\lambda_1}{1+4\lambda_1^2(x-x_0)^2}.
	\end{align}
	By~\eqref{eq:massidentity}, $\norm q_2^2=-4\pi\lambda_1$. Thus, as $\lambda_1\uparrow0$, $q\to0$ in $L^2(\R)$ for any choice of $x_0$, whereas $\im\gamma_1\to\infty$. This is why, in the definition of convergence in $\mathrm S_{\mathrm{data}}$, we require $\gamma_j^{(n)}\to\gamma_j$ only for $\lambda_j<0$.
\end{example}

\newpage

\part{Time evolution}

Our aim in this part is to determine the evolution of the scattering data and to construct the homeomorphism in Theorem~\ref{thm:intro-homeomorphism}. We then prove Theorem~\ref{thm:intro-soliton-resolution} on modified soliton resolution. In the course of the proof we determine the large-time distribution of the mass (Corollary~\ref{thm:intro-mass-distribution}).

\section{Evolution of the scattering data}\label{sec:timeevolution}\label{sec:timeconstruction}

Let $q\in C(\R;L^2(\R;\R))$ be the Benjamin--Ono solution with initial value $q_0$ \cite{ionescu_global_2007},
\begin{align}\label{eq:BOtime}
	\partial_t q=H \partial_x^2 q-\partial_x(q^2)\,,\qquad \|q(t)\|_2=\|q_0\|_2\,.
\end{align}
We denote the initial Jost functions, scattering data and distorted Fourier transform without a time subscript, and those associated with $q(t)$ by a subscript $t$.

Badreddine, Killip and Vi\c{s}an \cite[Propositions 3.8--3.9]{badreddine_asymptotic_2026} construct a strongly continuous unitary family of operators $U(t)$ in $L^2_+(\R)$ by solving
\begin{align}\label{eq:evolutionp}
	\partial_tU(t)h=P(t)U(t)h,\qquad U(0)h=h,
\end{align}
first for regular initial data and then passing to the limit in $L^2$. Here
\begin{align}\label{eq:timegenerator}
	P(t):=-\ii\partial_x^2-2\partial_xC_+(q(t)\,\cdot)+2(C_+ (\partial_x q)(t))\,\cdot\,,
\end{align}
where $(C_+\partial_xq)h=\partial_x((C_+q)h)-(C_+q)\partial_x h$. For $h\in H^1_+$, \eqref{eq:evolutionp} holds in $H^{-1}_+$. Moreover, $U(t)$ preserves $H^1_+$ and
\begin{align}\label{eq:timeLaxidentities}
	L_{q(t)}U(t)=U(t)L_{q_0}\,,\qquad C_+q(t)=U(t)C_+q_0\,.
\end{align}
By~\eqref{eq:sr-graph}, \eqref{eq:BOtime} and \eqref{eq:timeLaxidentities}, we have $\|U(t)h\|_{H^1}\lesssim_{\|q_0\|_2}\|h\|_{H^1}$ uniformly in $t$. For $f,g\in H^1_+$, integration by parts in \eqref{eq:timegenerator} gives
\begin{align}\label{eq:timeform}
	\sclp{P(t)f,g}&=\ii\sclp{\partial_x f,\partial_x g}+2\sclp{(C_-q(t))f,\partial_x g}-2\sclp{\partial_x f,(C_-q(t))g}\,.
\end{align}
$P(t)$ is skew-symmetric and, by Sobolev embedding,
\begin{align*}
	\|P(t)f\|_{H^{-1}}\lesssim(1+\|q_0\|_2)\|f\|_{H^1}\,.
\end{align*}

\begin{proposition}\label{prop:timeinvariants}
	For each negative eigenvalue $\lambda_j$,
	\begin{align}\label{eq:discretetime}
		\lambda_{j,t}=\lambda_j\,,\qquad \phi_{j,t}=U(t)\phi_j\,,\qquad \gamma_{j,t}=\gamma_j+2t\lambda_j\,.
	\end{align}
	Moreover, for every $k\in\rho(L_{q_0})$,
	\begin{align}\label{eq:inhomogeneoustime}
		m_{1,t}(k)-1=U(t)(m_1(k)-1)\,.
	\end{align}
	In particular, $\partial_t\phi_{j,t}=P(t)\phi_{j,t}$ and $\partial_tm_{1,t}=P(t)(m_{1,t}-1)$ in distributions.
\end{proposition}

\begin{proof}
	By \eqref{eq:timeLaxidentities} the eigenvalues are fixed and \eqref{eq:inhomogeneoustime} follows from
	\begin{align*}
		m_{1,t}(k)-1=(L_{q(t)}-k)^{-1}C_+q(t)=U(t)(L_{q_0}-k)^{-1}C_+q_0\,.
	\end{align*}
	Using \eqref{eq:Laurentnorming} to compare the residues and constant terms at $\lambda_j$ in \eqref{eq:inhomogeneoustime}, we find $\phi_{j,t}=U(t)\phi_j$ and
	\begin{align}\label{eq:timenormingLaurent}
		(x+\gamma_{j,t})\phi_{j,t}-\ii=U(t)\bigl((x+\gamma_j)\phi_j-\ii\bigr)\,.
	\end{align}
	Set $w_{j,t}=x\phi_{j,t}-\ii$. Since $t\mapsto\gamma_{j,t}$ is continuous by Theorem~\ref{inv:thm:main}, \eqref{eq:timenormingLaurent} and the uniform bound on $U(t)$ in $H^1_+$ give a locally uniform $H^1$ bound on $w_{j,t}$. By \eqref{eq:timegenerator} we may write
	\begin{align*}
		P(t)=2\partial_x L_{q(t)}+\ii\partial_x^2+2\partial_x(C_+q(t))\,.
	\end{align*}
	Since $(L_{q(t)}-\lambda_j)w_{j,t}=\ii(C_+q(t)-\phi_{j,t})$ by \eqref{eq:eigenpositionidentity}, we obtain in distributions
	\begin{align}\label{eq:timenormingcommutator}
		P(t)w_{j,t}-xP(t)\phi_{j,t}&=2\lambda_j\phi_{j,t}+2\ii\bigl(\partial_x(C_+q(t))-\partial_x\phi_{j,t}\bigr)\notag\\
		&\quad+2\ii\partial_x\phi_{j,t}-2\ii\partial_x(C_+q(t))\notag\\
		&=2\lambda_j\phi_{j,t}\,.
	\end{align}

	By \eqref{eq:evolutionp} and \eqref{eq:timenormingcommutator},
	\begin{align*}
		\partial_tw_{j,t}=xP(t)\phi_{j,t}=P(t)w_{j,t}-2\lambda_j\phi_{j,t}\,.
	\end{align*}
	Both $w_{j,t}$ and $\phi_{j,t}$ are locally bounded in $H^1$ with time derivatives locally bounded in $H^{-1}$. Thus we can differentiate \eqref{eq:normingconstantdefinition} by duality. Using \eqref{eq:timeform}, we obtain
	\begin{align*}
		\|\phi_j\|_2^2\frac{\dd\gamma_{j,t}}{\dd t}&=-\frac{\dd}{\dd t}\sclp{w_{j,t},\phi_{j,t}}\\
		&=\sclp{P(t)w_{j,t}-\partial_tw_{j,t},\phi_{j,t}}=2\lambda_j\|\phi_j\|_2^2\,.
	\end{align*}

	This proves \eqref{eq:discretetime}.
\end{proof}

The phase in \eqref{draft:eq:beta-evolution} arises from our choice $a(0)=1$. Varying the lower endpoint and suppressing the dependence on $q_0$, we write
\begin{align}\label{eq:phasefrominitialdata}
	\Theta(t,x):=\lim_{R\to\infty}\int_x^R\bigl(q_0(y)-q(t,y)\bigr)\dd y\,,\qquad \theta(t):=\Theta(t,0)\,.
\end{align}

\begin{proposition}\label{prop:scatteringtime}\label{thm:timereconstruction}
	The limit in \eqref{eq:phasefrominitialdata} exists for every $t,x\in\R$ and
	\begin{align}\label{eq:timeflux}
		\Theta(t,\cdot)=\int_0^t\bigl(|D|q(s)-q(s)^2\bigr)\dd s\,.
	\end{align}
	The map $(q_0,t)\mapsto\Theta(t,\cdot)$ is continuous from $L^2(\R;\R)\times\R$ to $H^1(\R)$. The scattering coefficient and the scattering matrix satisfy
	\begin{align}\label{eq:auxiliarytimedata}
		\beta_t(\lambda)=\e^{\ii t\lambda^2+\ii\theta(t)}\beta(\lambda)\quad\text{for a.e. }\lambda>0\,,\qquad \Gamma_t=\Gamma\,.
	\end{align}
	Moreover, for $g\in L^2(0,\infty)$,
	\begin{align}\label{eq:timeintertwining}
		U(t)\Phi^*g=\Phi_t^*(\e^{\ii t\lambda^2+\ii\theta(t)}g)\,.
	\end{align}
\end{proposition}

\begin{proof}
	\emph{Step 1.} We denote the right-hand side of \eqref{eq:timeflux} by $F(t,\cdot)$ and show that the limit in \eqref{eq:phasefrominitialdata} exists and equals $F(t,x)$. The integral exists in $H^{-1}$ and depends continuously on $(q_0,t)$ by continuous dependence of the flow, since
	\begin{align*}
		\||D|v\|_{H^{-1}}\leq\|v\|_2\,,\qquad \|v^2-w^2\|_{H^{-1}}\lesssim\|v^2-w^2\|_1\leq(\|v\|_2+\|w\|_2)\|v-w\|_2\,.
	\end{align*}
	By $H\partial_x=|D|$ and \eqref{eq:BOtime},
	\begin{align}\label{eq:timeprimitive}
		\partial_xF(t,\cdot)=\int_0^t\partial_s q(s)\dd s=q(t)-q_0\,.
	\end{align}
	Applying $\|v\|_{H^1}^2\leq\|v\|_{H^{-1}}^2+2\|\partial_xv\|_2^2$ to the integral and to differences gives the asserted $H^1$ continuity. In particular, $F(t,R)\to0$ as $R\to+\infty$, so
	\begin{align*}
		\int_x^R\bigl(q_0(y)-q(t,y)\bigr)\dd y=F(t,x)-F(t,R)\to F(t,x)\,.
	\end{align*}
	Thus $\Theta(t,x)=F(t,x)$, which proves \eqref{eq:timeflux}. By \eqref{draft:eq:phase},
	\begin{align}\label{eq:timegauge}
		\e^{\ii\theta(t)}a_{q(t)}(x)&=a_{q_0}(x)\exp\left(\ii\theta(t)+\ii\int_0^x(q(t,y)-q_0(y))\dd y\right)\notag\\
		&=a_{q_0}(x)\e^{\ii\Theta(t,x)}\,.
	\end{align}

	\medskip
	\emph{Step 2.} To use the asymptotics \eqref{eq:menormalisation} as $x\to+\infty$, we translate $h\in L^2_+$ to the right. We claim that
	\begin{align}\label{eq:timepacket}
		\Phi^*\widehat h=\lim_{R\to+\infty}a_{q_0}(R)\e^{\ii RL_{q_0}}h(\cdot-R)\qquad\text{in }L^2(\R)\,.
	\end{align}
	By density it suffices to consider $\widehat h\in C_c^\infty(0,\infty)$. By Theorem~\ref{thm:meFT-current} and \eqref{eqn:fspectraldecomp-current},
	\begin{align*}
		\frac{(\e^{-\ii RL_{q_0}}\Phi^*\widehat h)(x+R)}{a_{q_0}(R)}&=\frac1{\sqrt{2\pi}}\int_0^\infty\widehat h(\lambda)\frac{\e^{-\ii R\lambda}m_\e(x+R,\lambda-0\ii)}{a_{q_0}(R)}\dd\lambda\\
		&\to\frac1{\sqrt{2\pi}}\int_0^\infty\e^{\ii x\lambda}\widehat h(\lambda)\dd\lambda=h(x)\,.
	\end{align*}
	Indeed, by \eqref{eq:menormalisation} the quotient in the integrand tends to $\e^{\ii x\lambda}$, since for fixed $x$,
	\begin{align*}
		\frac{a_{q_0}(x+R)}{a_{q_0}(R)}=\exp\left(\ii\int_R^{R+x}q_0(y)\dd y\right)\to1\,.
	\end{align*}
	The Jost function is bounded on $\R\times\supp\widehat h$, so the convergence holds locally in $L^2$ by dominated convergence. By \eqref{eq:unitarity-current} and Plancherel the left-hand side has norm $\|h\|_2$. Hence the convergence holds in $L^2(\R)$, proving \eqref{eq:timepacket}.

	\medskip
	\emph{Step 3.} Let $\widehat h\in C_c^\infty(0,\infty)$ and put $h_R(s,x)\coloneqq (\e^{\ii sD^2}h)(x-R)$. We show that for each fixed $t$,
	\begin{align}\label{eq:timeamplitudepde}
		\lim_{R\to+\infty}\|U(t)h_R(0)-h_R(t)\|_2=0\,.
	\end{align}
	Since $\partial_sh_R=-\ii\partial_x^2h_R$, the first term in \eqref{eq:timeform} cancels upon differentiation. Thus, by \eqref{eq:evolutionp} and \eqref{eq:timeform},
	\begin{align*}
		\left|\frac{\dd}{\dd s}\sclp{U(s)h_R(0),h_R(s)}\right|&\leq 2\|U(s)h_R(0)\|_{H^1}\bigl(\|(C_+q(s))\partial_x h_R(s)\|_2\\
		&\qquad+\|(C_-q(s))h_R(s)\|_2\bigr)\,.
	\end{align*}
	For fixed $s$, $h_R(s)$ and its spatial derivative are translates of Schwartz functions. Hence the last two norms tend to zero by dominated convergence. The right-hand side is bounded uniformly in $s,R$ since $\|q(s)\|_2=\|q_0\|_2$, $U(s)$ is uniformly bounded on $H^1_+$ and $\|h_R(s)\|_{H^2}=\|h\|_{H^2}$. Integrating from $0$ to $t$ gives
	\begin{align*}
		\sclp{U(t)h_R(0),h_R(t)}\to\|h\|_2^2\,,
	\end{align*}
	which proves \eqref{eq:timeamplitudepde} by unitarity.

	By \eqref{eq:timeLaxidentities}, \eqref{eq:timepacket} and \eqref{eq:timeamplitudepde},
	\begin{align*}
		U(t)\Phi^*\widehat h&=\lim_{R\to+\infty}a_{q_0}(R)\e^{\ii RL_{q(t)}}U(t)h_R(0)\\
		&=\lim_{R\to+\infty}a_{q_0}(R)\e^{\ii RL_{q(t)}}h_R(t)\\
		&=\e^{\ii\theta(t)}\Phi_t^*(\e^{\ii t\lambda^2}\widehat h)\,.
	\end{align*}
	In the last equality we applied \eqref{eq:timepacket} to $q(t)$ and $\e^{\ii tD^2}h$, using
	\begin{align*}
		\frac{a_{q_0}(R)}{a_{q(t)}(R)}=\e^{\ii\theta(t)-\ii\Theta(t,R)}\to\e^{\ii\theta(t)}
	\end{align*}
	by \eqref{eq:timegauge}. This proves \eqref{eq:timeintertwining} by density. Taking adjoints and using unitarity gives
	\begin{align}\label{eq:forwardtimeintertwining}
		\Phi_tU(t)h=\e^{\ii t\lambda^2+\ii\theta(t)}\Phi h\,,\qquad h\in L^2_+\,.
	\end{align}
	Taking $h=C_+q_0$ in \eqref{eq:forwardtimeintertwining} gives the evolution of $\beta$ by \eqref{eqn:betadef-current} and \eqref{eq:timeLaxidentities}. Finally, \eqref{eq:GammaphaseL2} gives $\Gamma_t=\Gamma$.
\end{proof}

\begin{remark}\label{rem:timewu}
	If $q_0,q(t)\in L^1$, then \eqref{eq:phasefrominitialdata} gives
	\begin{align*}
		\theta(t)=\int_0^\infty q_0(x)\dd x-\int_0^\infty q(t,x)\dd x\,.
	\end{align*}
	On the common domain of our construction and Wu's, Remark~\ref{rem:wucomparison}, \eqref{eq:m0mebetarel} and \eqref{eq:auxiliarytimedata} give
	\begin{align*}
		\beta_{\mathrm{Wu},t}(\lambda)&=\exp\left(\ii\int_0^\infty q(t,x)\dd x\right)\beta_t(\lambda)\\
		&=\e^{\ii t\lambda^2}\exp\left(\ii\int_0^\infty q_0(x)\dd x\right)\beta(\lambda)=\e^{\ii t\lambda^2}\beta_{\mathrm{Wu}}(\lambda)\,.
	\end{align*}
	This agrees with the evolution law derived formally by Wu \cite[Section~7]{wu_jost_2017}.
\end{remark}

\section{Linearisation of the flow}\label{sec:passagetime}

We now construct the homeomorphism $\mathscr S\colon L^2(\R;\R)\to\mathrm S_{\mathrm{data}}$ of Theorem~\ref{thm:intro-homeomorphism} that linearises the Benjamin--Ono flow. By Propositions~\ref{prop:timeinvariants} and~\ref{prop:scatteringtime}, it suffices to modify the scattering coefficient $\beta$ so as to remove the additional phase $\e^{\ii\theta(t)}$ from its evolution. For $\beta\ne0$ we shall fix the phase by choosing a reference potential on each orbit of the Benjamin--Ono flow.

\begin{lemma}\label{lem:passagetime}
	There is a continuous map
	\begin{align*}
		\tau\colon L^2(0,\infty)\setminus\{0\}\to\R
	\end{align*}
	such that
	\begin{align}\label{eq:passagecovariance}
		\tau(\omega\e^{\ii t\lambda^2}\beta)=\tau(\beta)+t
	\end{align}
	for every $\beta\in L^2(0,\infty)\setminus\{0\}$, $t\in\R$ and $\omega\in\C$ with $|\omega|=1$.
\end{lemma}

\begin{proof}
	Given $\beta\in L^2(0,\infty)\setminus\{0\}$, let $h$ vanish on $(-\infty,0)$ and put
	\begin{align*}
		h(\lambda^2):=\frac{\beta(\lambda)}{\sqrt{2\lambda}}\,,\qquad \lambda>0\,.
	\end{align*}
	By Plancherel,
	\begin{align*}
		\|\widehat h\|_2^2=\|h\|_2^2=\int_0^\infty|h(\lambda^2)|^2\,2\lambda\dd\lambda=\|\beta\|_2^2\,.
	\end{align*}
	Moreover, $\widehat h$ is the boundary value of a nonzero Hardy function in $\C_-$. By boundary uniqueness \cite{Garnett}, $\widehat h$ cannot vanish on an interval. Thus there is a unique $\tau(\beta)\in\R$ such that
	\begin{align*}
		\int_{-\infty}^{\tau(\beta)}|\widehat h(s)|^2\dd s=\frac12\|\beta\|_2^2\,.
	\end{align*}

	If $\beta^{(n)}\to\beta\ne0$ in $L^2$ and $h_n$ is defined correspondingly, then
	\begin{align*}
		\left|\int_{-\infty}^{\tau(\beta^{(n)})}|\widehat h(s)|^2\dd s-\frac12\|\beta^{(n)}\|_2^2\right|\leq\bigl\||\widehat h|^2-|\widehat h_n|^2\bigr\|_1\to0
	\end{align*}
	by Plancherel. Hence
	\begin{align*}
		\int_{-\infty}^{\tau(\beta^{(n)})}|\widehat h(s)|^2\dd s\to\int_{-\infty}^{\tau(\beta)}|\widehat h(s)|^2\dd s\,,
	\end{align*}
	which implies $\tau(\beta^{(n)})\to\tau(\beta)$ by strict monotonicity.

	Finally, replacing $\beta(\lambda)$ by $\omega\e^{\ii t\lambda^2}\beta(\lambda)$ replaces $h(r)$ by $\omega\e^{\ii t r}h(r)$ and hence $\widehat h(s)$ by $\omega\widehat h(s-t)$. This gives \eqref{eq:passagecovariance}.
\end{proof}

We now use the map $\tau$ to define the scattering transform $\mathscr S$. Let
\begin{align*}
	\mathscr S_0(q_0)=\bigl(\beta,\{\lambda_j,\gamma_j\}_{j\geq1}\bigr)
\end{align*}
and suppose first that $\beta\ne0$. Putting $\tau=\tau(\beta)$, we obtain from Proposition~\ref{prop:scatteringtime} and \eqref{eq:passagecovariance} that
\begin{align*}
	\tau(\beta_t)=\tau+t\,.
\end{align*}
We therefore take $q(-\tau)$ as our reference potential and set
\begin{align}\label{eq:passagedata}
	\boxed{\ b(\lambda):=\e^{\ii\tau\lambda^2}\beta_{-\tau}(\lambda)\,. \,}
\end{align}
If $\beta=0$, we put $b=0$. Leaving the discrete scattering data unchanged, we define
\begin{align*}
	\mathscr S(q_0):=\bigl(b,\{\lambda_j,\gamma_j\}_{j\geq1}\bigr)\,.
\end{align*}

We shall show that $\mathscr S$ is a homeomorphism from $L^2(\R;\R)$ onto $\mathrm S_{\mathrm{data}}$ and that
\begin{align}\label{eq:passageevolution}
	\mathscr S(q(t))=\bigl(\e^{\ii t\lambda^2}b,\{\lambda_j,\gamma_j+2t\lambda_j\}_{j\geq1}\bigr)
\end{align}
for every $t\in\R$.

\begin{proof}[Proof of Theorem~\ref{thm:intro-homeomorphism}]
	By Proposition~\ref{prop:scatteringtime} and \eqref{eq:passagedata}, for $\beta\ne0$,
	\begin{align*}
		b=\e^{\ii\theta(-\tau)}\beta\,.
	\end{align*}
	In particular, $|b|=|\beta|$ and, by \eqref{eq:passagecovariance}, $\tau(b)=\tau(\beta)$. Thus the trace formula \eqref{eq:traceformulaintro} holds with $\beta$ replaced by $b$.

	As $t-\tau(\beta_t)=-\tau$, we have
	\begin{align*}
		b_t=\e^{\ii(\tau+t)\lambda^2}\beta_{-\tau}=\e^{\ii t\lambda^2}b\,.
	\end{align*}
	This also holds for $\beta=0$. Together with Proposition~\ref{prop:timeinvariants} this proves \eqref{eq:passageevolution}.

	Conversely, given data with $b\ne0$, put $\tau=\tau(b)$. Since $\tau(\e^{-\ii\tau\lambda^2}b)=0$ and the maps agree at passage time zero, the evolution law gives
	\begin{align}\label{eq:passageinverse}
		&\mathscr S(q(0))=\bigl(b,\{\lambda_j,\gamma_j\}_{j\geq1}\bigr)\notag\\
		&\quad\Leftrightarrow\quad\mathscr S_0(q(-\tau))=\bigl(\e^{-\ii\tau\lambda^2}b,\{\lambda_j,\gamma_j-2\tau\lambda_j\}_{j\geq1}\bigr)\,.
	\end{align}
	Theorem~\ref{inv:thm:main} determines $q(-\tau)$ uniquely, and the Benjamin--Ono flow then determines $q(0)$ uniquely. For $b=0$ we simply use $\mathscr S_0^{-1}$.

	For $\beta\ne0$, continuity of $\mathscr S$ follows from \eqref{eq:passagedata} and continuity of its inverse from \eqref{eq:passageinverse}, by Theorem~\ref{inv:thm:main}, Proposition~\ref{prop:scatteringtime}, Lemma~\ref{lem:passagetime} and continuous dependence of the Benjamin--Ono flow on the initial value and time.

	At $\beta=0$ both assertions follow from Theorem~\ref{inv:thm:main}, since $\|b\|_2=\|\beta\|_2$ and the discrete data are unchanged.
\end{proof}

\section{Modified soliton resolution}\label{sec:soliton-resolution}

Our goal in this section is to prove Theorem~\ref{thm:intro-soliton-resolution} concerning the long-time behaviour of a solution of the BO equation. Throughout, we fix $q_0\in L^2(\R;\R)$ and write $\mathscr S_0(q_0)=(\beta,\{\lambda_j,\gamma_j\}_{j\geq1})$. We denote by $q_{\mathrm{sol}}$ the solution of \eqref{eqn:BOeqn} with initial value
\begin{align*}
	q_{\mathrm{sol}}(0) =\mathscr S_0^{-1}\bigl(0,\{\lambda_j,\gamma_j\}_{j\geq1}\bigr)\,.
\end{align*}
Note that, by \eqref{eq:qhardyreconstruction}, \eqref{eq:eigennormalisationL2} and \eqref{eq:timeLaxidentities}, we have
\begin{align}\label{eq:sr-splitting}
	C_+q(t)=\sum_{j\geq1}\phi_{j,t}+U(t)P_{\mathrm{ac}}(L_{q_0})C_+q_0\,,
\end{align}
where $U(t)$ is the strongly continuous unitary family of operators in $L^2_+(\R)$ from \eqref{eq:evolutionp}. We first compare the second term in \eqref{eq:sr-splitting} with the free evolution up to a time-dependent phase factor. This leads to the asymptotic velocity formula in Lemma~\ref{lem:sr-velocity}, which we use both to determine the phase of the radiation and to show that the difference between the sum in \eqref{eq:sr-splitting} and $C_+q_{\mathrm{sol}}(t)$ tends to zero in $L^2$ as $|t|\to\infty$. This proves the modified soliton resolution (Theorem~\ref{thm:intro-soliton-resolution}) in $L^2$. We then pass to the $H^s$ case using estimates for powers of the Lax operator and interpolation.

\subsection{Preliminary asymptotics on the absolutely continuous subspace}

We first compare $U(t)$ on the absolutely continuous subspace with the linearised flow. The asymptotics of the Jost functions at high energies give the phase $a_{q(t)}$. We shall subsequently use \eqref{eq:timegauge} to recover $a_{q_0}$.

Recall that the distorted Fourier transform $\Phi$ and the scattering matrix $\Gamma$ were defined in \eqref{eqn:Phif-current} and \eqref{eq:Gamma}, respectively. We apply these constructions to our fixed $q_0$ and define the operators $W_\pm:L^2_+\to L^2_+$ by
\begin{align}\label{eq:sr-wave-operators}
	\widehat{W_-f} :=\Phi f\,,\qquad \widehat{W_+f} :=\overline\Gamma\,\Phi f\,.
\end{align}
By \eqref{eq:unitarity-current} and $|\Gamma|=1$, these are partial isometries satisfying
\begin{align*}
	W_\pm^*W_\pm=P_{\mathrm{ac}}(L_{q_0})\,,\qquad W_\pm W_\pm^*=1\,.
\end{align*}
The following lemma is a preliminary version of Lemma \ref{lem:sr-phase} below.

\begin{lemma}\label{lem:sr-comparison}
	Let $f$ belong to the absolutely continuous subspace of $L_{q_0}$. Then
	\begin{align}\label{eq:sr-moving}
		\lim_{t\to\pm\infty}\norm[2]{\e^{-\ii\theta(t)}U(t)f-a_{q(t)}\e^{\ii tD^2}W_\mp f}=0\,.
	\end{align}
\end{lemma}

\begin{proof}
	We fix $\sigma\in\{1,-1\}$ and consider the limit $t\to\sigma\infty$.

	\medskip
	\emph{Step 1.} We derive a representation of the difference in \eqref{eq:sr-moving} in terms of $m_{1,t}$.

	Since $f$ belongs to the absolutely continuous subspace of $L_{q_0}$, we have
	\begin{align*}
		\1_{[\delta,\delta^{-1}]}(L_{q_0})f\to f \qquad\text{in }L^2\quad\text{as }\delta\downarrow0\,.
	\end{align*}
	Both operators in \eqref{eq:sr-moving} have norm at most one, uniformly in $t$. Thus, by an approximation argument, we may assume that
	\begin{align*}
		f=\1_{[\delta,\delta^{-1}]}(L_{q_0})f
	\end{align*}
	for some $0<\delta<1$. By Theorem~\ref{thm:meFT-current} and \eqref{eq:sr-wave-operators}, this implies that
	\begin{align*}
		\supp\widehat{W_{-\sigma}f}\subset[\delta,\delta^{-1}]\,.
	\end{align*}

	We set
	\begin{align*}
		w:=\begin{cases}
			\beta & \text{if}\ \sigma=1\,,\\
			\overline\Gamma\,\beta & \text{if}\ \sigma=-1\,.
		\end{cases}
	\end{align*}
	By Lemma~\ref{lem:scatobjsGamma}, Theorem~\ref{thm:meFT-current}, Proposition~\ref{prop:scatteringtime} and \eqref{eq:sr-wave-operators},
	\begin{align*}
		\e^{-\ii\theta(t)}(U(t)f)(x) =\frac1{\sqrt{2\pi}}\int_\delta^\infty \e^{\ii t\mu^2}\widehat{W_{-\sigma}f}(\mu) m_{\e,t}(x,\mu-\sigma0\ii)\dd\mu\,.
	\end{align*}
	Integrating the identities in Proposition~\ref{prop:jostdifferentialL2} from infinity and using Theorem~\ref{thm:highenergyL2} and Proposition~\ref{prop:scatteringtime}, we deduce for $\mu\geq\delta$,
	\begin{align*}
		&\e^{-\ii x\mu}m_{\e,t}(x,\mu-\sigma0\ii)-a_{q(t)}(x)\\
		&\quad=-\frac{\e^{-\ii\theta(t)}}{2\pi\ii}\int_\mu^\infty \e^{-\ii x\lambda-\ii t\lambda^2} \overline{w(\lambda)}\frac{m_{1,t}(x,\lambda-\sigma0\ii)}{\lambda}\dd\lambda\,.
	\end{align*}
	The integral converges absolutely by Lemma~\ref{cor:uniform-m1} and Cauchy--Schwarz. Substituting this and setting $\xi=\lambda-\mu$, so that $\lambda^2-\mu^2=2\lambda\xi-\xi^2$, we obtain
	\begin{align*}
		&\e^{-\ii\theta(t)}(U(t)f)(x) -a_{q(t)}(x)(\e^{\ii tD^2}W_{-\sigma}f)(x)\\
		&\quad=-\frac{\e^{-\ii\theta(t)}}{(2\pi)^{3/2}\ii} \int_\delta^\infty \frac{m_{1,t}(x,\lambda-\sigma0\ii)}{\lambda}\int_0^\infty\e^{-\ii x\xi-\ii t(2\lambda\xi-\xi^2)}\overline{w(\lambda)} \widehat{W_{-\sigma}f}(\lambda-\xi)\dd\xi\dd\lambda\,.
	\end{align*}
	We may interchange the integrals since $\widehat{W_{-\sigma}f}\in L^1$ and the preceding estimate is uniform for $\mu\geq\delta$.

	\medskip
	\emph{Step 2.} We put
	\begin{align*}
		G(\xi,\lambda):=\overline{w(\lambda)}\widehat{W_{-\sigma}f}(\lambda-\xi)\,,\qquad \xi>0\,,\quad\lambda>\delta\,.
	\end{align*}
	Then $\|G\|_2\leq\|w\|_2\|f\|_2$. Since we integrated from $\mu$ to infinity, $\xi=\lambda-\mu>0$. We put
	\begin{align*}
		k=\lambda-\sigma\ii\varepsilon\,,\qquad \varepsilon\geq0\,,
	\end{align*}
	where at $\varepsilon=0$ we take the boundary value at $\lambda-\sigma0\ii$. For $\varepsilon>0$ and $\sigma t>0$ we therefore gain exponential decay in the very half-plane from which we take the boundary value of $m_{1,t}$,
	\begin{align*}
		\e^{-\ii t(2k\xi-\xi^2)}=\e^{-2|t|\varepsilon\xi}\e^{-\ii t(2\lambda\xi-\xi^2)}\,.
	\end{align*}
	We keep $G$ fixed and put
	\begin{align*}
		F(\varepsilon,x):=\int_\delta^\infty\frac{m_{1,t}(x,k)}{k}\int_0^\infty\e^{-\ii x\xi-\ii t(2k\xi-\xi^2)}G(\xi,\lambda)\dd\xi\dd\lambda\,.
	\end{align*}
	By Step~1,
	\begin{align*}
		\|\e^{-\ii\theta(t)}U(t)f-a_{q(t)}\e^{\ii tD^2}W_{-\sigma}f\|_2=(2\pi)^{-3/2}\|F(0,\cdot)\|_2\,.
	\end{align*}
	Thus it suffices to show that $\|F(0,\cdot)\|_2\to0$ as $t\to\sigma\infty$.

	Since $|k|\geq\lambda$, Lemma~\ref{cor:uniform-m1} and conservation of mass give, by Cauchy--Schwarz in $\lambda$ and Plancherel in $x$, for every $G\in L^2((0,\infty)\times(\delta,\infty))$ and uniformly in $\sigma t>0$ and $\varepsilon\geq0$,
	\begin{align}\label{eq:sr-onesided}
		\|F(\varepsilon,\cdot)\|_2\lesssim_{\delta,\|q_0\|_2}\|\e^{-2|t|\varepsilon\xi}G\|_2\,.
	\end{align}

	Choose $G_n\in C_c^\infty((0,\infty)\times(\delta,\infty))$ with $G_n\to G$ in $L^2$ and denote by $F_n$ the corresponding integral. By~\eqref{eq:sr-onesided},
	\begin{align*}
		\|F(0,\cdot)-F_n(0,\cdot)\|_2\lesssim_{\delta,\|q_0\|_2}\|G-G_n\|_2\,.
	\end{align*}

	Since $k\mapsto m_{1,t}(x,k)$ is holomorphic in each open half-plane, the Cauchy--Riemann equations give, for $\varepsilon>0$,
	\begin{align*}
		\partial_\varepsilon\left(\frac{m_{1,t}(x,k)}{k}\e^{-2\ii tk\xi}\right)=-\sigma\ii\partial_\lambda\left(\frac{m_{1,t}(x,k)}{k}\e^{-2\ii tk\xi}\right)\,.
	\end{align*}
	Since $G_n$ is smooth and compactly supported, we can differentiate under the integral and integrate by parts in $\lambda$ without a boundary term. Hence
	\begin{align*}
		\partial_{\varepsilon} F_n(\varepsilon,x)=\sigma\ii\int_\delta^\infty\frac{m_{1,t}(x,k)}{k}\int_0^\infty\e^{-\ii x\xi-\ii t(2k\xi-\xi^2)}\partial_\lambda G_n(\xi,\lambda)\dd\xi\dd\lambda\,.
	\end{align*}

	For fixed $t$, Theorem~\ref{thm:L2sourceboundary}(c) gives $F_n(\varepsilon,x)\to F_n(0,x)$ locally uniformly in $x$ as $\varepsilon\downarrow0$. Integrating from $\eta$ to $\varepsilon$ and applying Fatou's lemma as $\eta\downarrow0$, we obtain
	\begin{align*}
		\|F_n(0,\cdot)\|_2&\leq\|F_n(\varepsilon,\cdot)\|_2+\int_0^{\varepsilon}\|\partial_r F_n(r,\cdot)\|_2\dd r\,.
	\end{align*}
	Thus, applying~\eqref{eq:sr-onesided} to $G_n$ and $\partial_\lambda G_n$, we find
	\begin{align*}
		\|F(0,\cdot)\|_2\lesssim_{\delta,\|q_0\|_2}\|G-G_n\|_2+\|\e^{-2|t|\varepsilon\xi}G_n\|_2+\varepsilon\|\partial_\lambda G_n\|_2\,.
	\end{align*}

	For fixed $n$ and $\varepsilon>0$ the middle term tends to zero by dominated convergence as $t\to\sigma\infty$. We then let $\varepsilon\downarrow0$ and finally $n\to\infty$, proving~\eqref{eq:sr-moving}.
\end{proof}

\subsection{Asymptotic velocity}
We next show that the part of the solution corresponding to the spectral parameter $\lambda$ travels at velocity $-2\lambda$. As we shall see, for the absolutely continuous part this follows from Lemma~\ref{lem:sr-comparison}. We now prove this assertion on the entire orthogonal complement of $\ker L_{q_0}$.

\begin{lemma}\label{lem:sr-velocity}
	Let $f\in L^2_+$ be orthogonal to $\ker L_{q_0}$ and let $\chi$ be a bounded measurable function continuous at $-2\lambda_j$ for every $\lambda_j<0$. Then
	\begin{align}\label{eq:sr-velocity}
		\lim_{|t|\to\infty}\norm[2]{\chi(x/t)U(t)f-U(t)\chi(-2L_{q_0})f}=0\,.
	\end{align}
\end{lemma}

\begin{proof}[Proof]
	\emph{Step 1.} We first record two consequences of the free evolution formula. We fix $\sigma\in\{1,-1\}$ and consider the limit $t\to\sigma\infty$. For a Schwartz function $u$ on $\R$ and $\sigma t>0$, we have
	\begin{align*}
		(\e^{\ii tD^2}u)(x)&=\frac{\e^{\ii\sigma\pi/4}}{\sqrt{4\pi|t|}}\int_\R\e^{-\ii(x-y)^2/(4t)}u(y)\dd y=\frac{\e^{\ii\sigma\pi/4-\ii x^2/(4t)}}{\sqrt{2|t|}}\bigl(\e^{-\ii y^2/(4t)}u\bigr)^\wedge\left(-\frac{x}{2t}\right)\,.
	\end{align*}
	The second identity extends to $u\in L^2(\R)$ by Plancherel. Thus, by dominated convergence we obtain, for any $u\in L^2(\R)$,
	\begin{align}\label{eq:sr-free}
		&\left\|(\e^{\ii tD^2}u)(x)-\frac{\e^{\ii\sigma\pi/4-\ii x^2/(4t)}}{\sqrt{2|t|}}\widehat u\left(-\frac{x}{2t}\right)\right\|_{L^2_x}=\|(\e^{-\ii y^2/(4t)}-1)u(y)\|_{L^2_y}\to0\,.
	\end{align}
	For the second consequence, let $\chi$ be a bounded measurable function on $\R$. Applying \eqref{eq:sr-free} with $\chi(-2D)u$ instead of $u$ gives
	\begin{align*}
		\left\|(\e^{\ii tD^2}\chi(-2D)u)(x)-\chi(x/t)\frac{\e^{\ii\sigma\pi/4-\ii x^2/(4t)}}{\sqrt{2|t|}}\widehat u\left(-\frac{x}{2t}\right)\right\|_{L^2_x}\to0\,.
	\end{align*}
	Combining this with \eqref{eq:sr-free} (applied with $u$) and using the fact that $\chi(-2D)$ commutes with $\e^{\ii tD^2}$, we obtain
	\begin{align}\label{eq:sr-cut}
		\bigl\|\bigl(\chi(x/t)-\chi(-2D)\bigr)\e^{\ii tD^2}u\bigr\|_2\to0\,.
	\end{align}

	\medskip
	\emph{Step 2.} We now prove \eqref{eq:sr-velocity} for $\chi$ as in the statement of the lemma.

	Let $f$ belong to the absolutely continuous subspace of $L_{q_0}$. By \eqref{eq:diag2-current} and \eqref{eq:sr-wave-operators},
	\begin{align*}
		W_\pm\chi(-2L_{q_0})=\chi(-2D)W_\pm\,.
	\end{align*}
	Thus, by Lemma~\ref{lem:sr-comparison}, as $t\to\pm\infty$, the norm in \eqref{eq:sr-velocity} equals
	\begin{align*}
		\bigl\|\bigl(\chi(x/t)-\chi(-2D)\bigr)\e^{\ii tD^2}W_\mp f\bigr\|_2+o(1)\to0
	\end{align*}
	by \eqref{eq:sr-cut}.

	For $\lambda_j<0$, by \eqref{eq:discretetime} and \eqref{eq:timenormingLaurent},
	\begin{align}\label{eq:sr-pole}
		\phi_{j,t}=\frac{\ii+U(t)\bigl((x+\gamma_j)\phi_j-\ii\bigr)}{x+2t\lambda_j+\gamma_j}\,.
	\end{align}
	With $y=x+2t\lambda_j$ we have
	\begin{align*}
		\frac{\chi(y/t-2\lambda_j)-\chi(-2\lambda_j)}{y+\gamma_j}\to0\qquad\text{in }L^2_y\cap L^\infty_y\,.
	\end{align*}
	Indeed, the numerator tends to zero uniformly on compact intervals and the quotient is bounded by $2\sup|\chi|/|y+\gamma_j|$, where $\im\gamma_j>0$. Multiplying \eqref{eq:sr-pole} by $\chi(x/t)-\chi(-2\lambda_j)$ and using unitarity proves \eqref{eq:sr-velocity} for $f=\phi_j$. Both operators in \eqref{eq:sr-velocity} have norm at most $\sup|\chi|$, so the general case follows by density.
\end{proof}

\subsection{The phase of the radiation}

We now strengthen Lemma~\ref{lem:sr-comparison} by replacing the time-dependent phase factor $\e^{\ii\theta(t)}a_{q(t)}$ by $a_{q_0}$ and, at the same time, $W_\mp f$ by $W_\pm f$. To understand the connection between these two changes, we recall from \eqref{eq:timegauge} that
\begin{align*}
	\e^{\ii\theta(t)}a_{q(t)}(x)=a_{q_0}(x)\e^{\ii\Theta(t,x)}\,,
\end{align*}
where $\Theta$ was introduced in \eqref{eq:phasefrominitialdata}. Let $f$ belong to the absolutely continuous subspace of $L_{q_0}$. By \eqref{eq:sr-moving} and then \eqref{eq:sr-free} with $x=-2t\xi$, we have, as $t\to\pm\infty$,
\begin{align}\label{eq:sr-to-phase}
	\norm[2]{U(t)f-a_{q_0}\e^{\ii tD^2}W_\pm f}\
	&=\norm[L^2_x]{\e^{\ii\Theta(t,x)}(\e^{\ii tD^2}W_\mp f)(x)-(\e^{\ii tD^2}W_\pm f)(x)}+o(1)\notag\\
	&=\norm[L^2_\xi]{\e^{\ii\Theta(t,-2t\xi)}\widehat{W_\mp f}(\xi)-\widehat{W_\pm f}(\xi)}+o(1)\,.
\end{align}
We shall see that the phase factor on the right-hand side of \eqref{eq:sr-to-phase} precisely compensates for the change from $W_\mp f$ to $W_\pm f$.

\begin{lemma}\label{lem:sr-phase}
	Let $f$ belong to the absolutely continuous subspace of $L_{q_0}$. Then
	\begin{align}\label{eq:sr-comparison}
		\lim_{t\to\pm\infty}\norm[2]{U(t)f-a_{q_0}\e^{\ii tD^2}W_\pm f}=0\,.
	\end{align}
\end{lemma}

\begin{proof}
	Our main task is to show that, as $t\to\pm\infty$,
	\begin{align}\label{eq:sr-phase}
		\Theta(t,-2t\xi)\to\mp\frac1{2\pi}\int_\xi^\infty|\beta(\lambda)|^2\frac{\dd\lambda}\lambda\qquad\text{in }L^1_{\loc}(0,\infty)\,.
	\end{align}
	We establish \eqref{eq:sr-phase} in the first three steps and deduce \eqref{eq:sr-comparison} in the fourth.

	\medskip
	\emph{Step 1.} Put $Q(s):=C_+q(s)$. Since
	\begin{align*}
		q(s)^2=2|Q(s)|^2+2\re\bigl(Q(s)^2\bigr)\,,
	\end{align*}
	we first consider the contribution of $2|Q(s)|^2$ to the formula for $\Theta(t,\cdot)$ in \eqref{eq:timeflux}. By \eqref{eq:sr-velocity} with $f=Q(0)$ and $\chi=\1_{(-\infty,0)}$, we find
	\begin{align*}
		\1_{\{xt<0\}}Q(t)=U(t)P_{\mathrm{ac}}(L_{q_0})Q(0)+o_{L^2}(1)\,.
	\end{align*}
	Taking absolute values in \eqref{eq:sr-moving} for $f=P_{\mathrm{ac}}(L_{q_0})Q(0)$ and using \eqref{eq:sr-free}, \eqref{eq:sr-wave-operators} and \eqref{eqn:betadef-current}, we obtain
	\begin{align*}
		\sqrt{2|t|}\,|Q(t,-2t\xi)|\to\frac{|\beta(\xi)|}{\sqrt{2\pi}}\qquad\text{in }L^2_\xi(0,\infty)\,.
	\end{align*}
	Hence, by Cauchy--Schwarz,
	\begin{align}\label{eq:sr-density}
		2|t|\,|Q(t,-2t\xi)|^2\to\frac{|\beta(\xi)|^2}{2\pi}\qquad\text{in }L^1_\xi(0,\infty)\,.
	\end{align}

	In \eqref{eq:timeflux} we integrate in $s$ with $x=-2t\xi$ fixed. At time $s=rt$, $0<r<1$, this point lies on the ray $x=-2s\lambda$ with $\lambda=\xi/r$. Putting $s=rt$ and then $\lambda=\xi/r$, we obtain in $L^1(0,\infty)$
	\begin{align}\label{eq:sr-integral}
		2\int_0^t|Q(s,-2t\xi)|^2\dd s&=\pm\int_0^1 2|rt|\,|Q(rt,-2rt(\xi/r))|^2\frac{\dd r}r\notag\\
		&\to\pm\frac1{2\pi}\int_0^1|\beta(\xi/r)|^2\frac{\dd r}r=\pm\frac1{2\pi}\int_\xi^\infty|\beta(\lambda)|^2\frac{\dd\lambda}\lambda\,.
	\end{align}
	Indeed, $h\mapsto r^{-1}h(\cdot/r)$ is an isometry on $L^1(0,\infty)$. Thus \eqref{eq:sr-density} gives convergence in $L^1_\xi(0,\infty)$ for each $r>0$. Since
	\begin{align*}
		\int_0^\infty 2|t|\,|Q(rt,-2t\xi)|^2\dd\xi\leq\|Q(0)\|_2^2\,,
	\end{align*}
	dominated convergence in $r$ gives \eqref{eq:sr-integral}.

	\medskip
	\emph{Step 2.} To estimate the remaining terms in \eqref{eq:timeflux} we first show that
	\begin{align}\label{eq:sr-low}
		\lim_{R\to\infty}\sup_{s\in\R}\|(1+R|D|)^{-1}q(s)\|_2=0\,.
	\end{align}
	By Lemma~\ref{lem:zero-source}, $Q(0)\in(\ker L_{q_0})^\perp=\overline{\ran L_{q_0}}$. Since $Q(s)=U(s)Q(0)$ and both $U(s)$ and $(1+R|D|)^{-1}$ are contractions, it suffices to prove the estimate for $U(s)L_{q_0}h$ with $h\in H^1_+$. By \eqref{eq:timeLaxidentities} and Plancherel,
	\begin{align*}
		\|(1+R|D|)^{-1}U(s)L_{q_0}h\|_2&=\|(1+R|D|)^{-1}\bigl(DU(s)h-C_+(q(s)U(s)h)\bigr)\|_2\\
		&\quad\leq R^{-1}\|h\|_2+\left(\int_0^\infty\frac{\dd\xi}{(1+R\xi)^2}\right)^{1/2}\frac{\|q(s)U(s)h\|_1}{\sqrt{2\pi}}\\
		&\quad\leq\left(R^{-1}+\frac{\|q_0\|_2}{\sqrt{2\pi R}}\right)\|h\|_2\,.
	\end{align*}
	This proves \eqref{eq:sr-low} by density, since $q(s)$ is real.

	\medskip
	\emph{Step 3.} To separate the two terms in $q(s)^2$ we average in $x$ with the Poisson kernel $\rho_R(x):=R/(\pi(R^2+x^2))$. Since $Q(s)$ has positive Fourier support and $\e^{-R|\xi+\eta|}=\e^{-R|\xi|}\e^{-R|\eta|}$ for $\xi,\eta\geq0$, we have
	\begin{align*}
		\rho_R*Q(s)^2=(\rho_R*Q(s))^2\,.
	\end{align*}
	Thus, by \eqref{eq:timeflux},
	\begin{align}\label{eq:sr-averaged}
		&\Theta(t,\cdot)+2\rho_R*\int_0^t|Q(s)|^2\dd s\notag\\
		&\quad=\Theta(t,\cdot)-\rho_R*\Theta(t,\cdot)+\int_0^t\rho_R*|D|q(s)\dd s-2\re\int_0^t(\rho_R*Q(s))^2\dd s\,.
	\end{align}
	Since $\partial_x\Theta(t,\cdot)=q(t)-q_0$ by \eqref{eq:timeprimitive}, Plancherel gives
	\begin{align*}
		\|\Theta(t,\cdot)-\rho_R*\Theta(t,\cdot)\|_2&=\left\|\frac{1-\e^{-R|D|}}{|D|}(q(t)-q_0)\right\|_2\\
		&\lesssim R\sup_s\|(1+R|D|)^{-1}q(s)\|_2\,,
	\end{align*}
	whereas
	\begin{align*}
		\left\|\int_0^t\rho_R*|D|q(s)\dd s\right\|_2&\leq |t|\sup_s\||D|\e^{-R|D|}q(s)\|_2\\
		&\lesssim\frac{|t|}R\sup_s\|(1+R|D|)^{-1}q(s)\|_2\,.
	\end{align*}
	We therefore choose $R=\sqrt{2|t|}$. Since $\|v(-2t\,\cdot)\|_2=R^{-1}\|v\|_2$, both terms tend to zero in $L^2_\xi$ by \eqref{eq:sr-low}. For the last term in \eqref{eq:sr-averaged} we have
	\begin{align*}
		\frac2{R^2}\left\|\int_0^t(\rho_R*Q(s))^2\dd s\right\|_1\leq\sup_s\|\e^{-R|D|}Q(s)\|_2^2\to0
	\end{align*}
	again by \eqref{eq:sr-low}. Thus this term tends to zero in $L^1_\xi$.

	In the variable $\xi$ the kernel on the left of \eqref{eq:sr-averaged} is $R^2\rho_R(R^2\xi)=\rho_{1/R}(\xi)$. After extension by zero to $\R$, convolution with $\rho_{1/R}$ preserves the limit in \eqref{eq:sr-integral} by Young's inequality and the approximate identity property. For $\delta>0$ the contribution from $\xi<0$ to the convolution on $(\delta,\infty)$ has $L^1$ norm at most
	\begin{align*}
		\left\|2\int_0^t|Q(s,-2t\,\cdot)|^2\dd s\right\|_{L^1(\R)}\int_\delta^\infty\rho_{1/R}(y)\dd y=\|Q(0)\|_2^2\int_\delta^\infty\rho_{1/R}(y)\dd y\to0\,.
	\end{align*}

	This proves \eqref{eq:sr-phase} since $L^2$ convergence implies $L^1$ convergence on compact intervals.

	\medskip
	\emph{Step 4.} Fix either sign and let $t_n\to\pm\infty$. By a diagonal argument, we may pass to a subsequence along which the convergence in \eqref{eq:sr-phase} holds almost everywhere on $(0,\infty)$. In view of \eqref{eq:GammaphaseL2}, the phase factors $\e^{\ii\Theta(t_n,-2t_n\xi)}$ therefore converge to $\overline{\Gamma(\xi)}$ for the upper sign and to $\Gamma(\xi)$ for the lower sign. Thus, by \eqref{eq:sr-wave-operators},
	\[
		\e^{\ii\Theta(t_n,-2t_n\xi)}\widehat{W_\mp f}(\xi)\to\widehat{W_\pm f}(\xi)\qquad\text{for almost every }\xi>0\,.
	\]
	Since both sides have absolute value $|(\Phi f)(\xi)|$ on $(0,\infty)$ and vanish on $(-\infty,0)$, dominated convergence gives convergence in $L^2(\R)$. Thus \eqref{eq:sr-to-phase} implies the desired convergence along the subsequence and hence, by the subsequence criterion, \eqref{eq:sr-comparison}.
\end{proof}

\subsection{The solitons}

For each negative eigenvalue $\lambda_j$, let $q_j$ be the one-soliton solution with initial scattering data $(0,\{(\lambda_j,\gamma_j)\})$; see \eqref{eq:inversesoliton}. By \eqref{eq:discretetime}, its time evolution is given by
\begin{align*}
	q_j(t,x)&=\frac{-4\lambda_j}{1+4\lambda_j^2(x+2t\lambda_j+\re\gamma_j)^2}\,.
\end{align*}
In particular,
\begin{align*}
	C_+q_j(t,x)=\frac{\ii}{x+2t\lambda_j+\gamma_j}\,.
\end{align*}

We apply Lemma~\ref{lem:sr-velocity} to $f=(x+\gamma_j)\phi_j-\ii$ in \eqref{eq:sr-pole}. By \eqref{eq:normingconstantdefinition} we have $f\perp\phi_j$. Moreover, by \eqref{eq:eigenpositionidentity},
\begin{align*}
	(L_{q_0}-\lambda_j)f=\ii(C_+q_0-\phi_j)\,,
\end{align*}
so $f\perp\ker L_{q_0}$ by Lemma~\ref{lem:zero-source}. Choose an open interval $I$ about $-2\lambda_j$ whose closure contains no other point of $\sigma(-2L_{q_0})$. Then $\1_I(-2L_{q_0})f=0$ and hence
\begin{align*}
	\|\1_I(x/t)U(t)f\|_2\to0\,.
\end{align*}
By \eqref{eq:sr-pole} and $\im\gamma_j=-1/(2\lambda_j)>0$, we have
\begin{align}\label{eq:sr-soliton}
	\|\phi_{j,t}-C_+q_j(t)\|_2\leq\frac{\|\1_I(x/t)U(t)f\|_2}{\im\gamma_j}+\frac{C_{I,j}}{|t|}\|f\|_2\to0\,.
\end{align}

We denote the normalised eigenfunctions of $L_{q_{\mathrm{sol}}(t)}$ by $\phi^{\mathrm{sol}}_{j,t}$. Since the two solutions have the same discrete data, \eqref{eq:sr-soliton} holds for $\phi^{\mathrm{sol}}_{j,t}$ with the same $q_j$. By orthogonality and \eqref{eq:eigennormalisationL2},
\begin{align}\label{eq:sr-tailbound}
	\Bigl\|\sum\nolimits_{j\notin F}\phi_{j,t}\Bigr\|_{2}^2=2\pi\sum_{j\notin F}|\lambda_j|
\end{align}
for every finite set $F$ of indices, and likewise for $\phi^{\mathrm{sol}}_{j,t}$. By~\eqref{eq:sr-soliton},
\begin{align*}
	\Bigl\|\sum\nolimits_{j\in F}(\phi_{j,t}-\phi^{\mathrm{sol}}_{j,t})\Bigr\|_2\to0\,.
\end{align*}
Since $C_+q_{\mathrm{sol}}(t)=\sum_{j\geq1}\phi^{\mathrm{sol}}_{j,t}$ by \eqref{eq:sr-splitting}, \eqref{eq:sr-tailbound} gives
\begin{align*}
	\limsup_{|t|\to\infty}\Bigl\|\sum\nolimits_{j\geq1}\phi_{j,t}-C_+q_{\mathrm{sol}}(t)\Bigr\|_{2}\leq2\left(2\pi\sum_{j\notin F}|\lambda_j|\right)^{1/2}\,.
\end{align*}
Letting $F$ increase to the full index set and using $\sum_{j\geq1}|\lambda_j|<\infty$, we obtain
\begin{align}\label{eq:sr-pp}
	\lim_{|t|\to\infty}\Bigl\|\sum\nolimits_{j\geq1}\phi_{j,t}-C_+q_{\mathrm{sol}}(t)\Bigr\|_{2}=0\,.
\end{align}

\subsection{Proof of Theorem~\ref{thm:intro-soliton-resolution}}

By \eqref{eqn:betadef-current} and \eqref{eq:sr-wave-operators}, the profiles in \eqref{eq:sr-profiles} are given by
\[
	u_\pm=W_\pm C_+q_0\,.
\]
Thus, if we put
\[
	T_\pm(t):=U(t)P_{\mathrm{ac}}(L_{q_0})-a_{q_0}\e^{\ii tD^2}W_\pm\,,
\]
then \eqref{eq:sr-splitting} gives
\begin{align}\label{eq:sr-modified}
	&C_+\bigl(q(t)-q_{\mathrm{sol}}(t)\bigr)-a_{q_0}\e^{\ii tD^2}u_\pm=\biggl(\sum_{j\geq1}\phi_{j,t}-C_+q_{\mathrm{sol}}(t)\biggr)+T_\pm(t)C_+q_0\,.
\end{align}
Since both solutions are real-valued, taking twice the real part of the left side gives the difference in the theorem. We shall show that each of the two terms on the right tends to zero in $H^s$ as $t\to\pm\infty$.

\begin{proof}[Proof for $s=0$]
	The first term tends to zero in $L^2$ by \eqref{eq:sr-pp}. Since $W_\pm P_{\mathrm{ac}}(L_{q_0})=W_\pm$, applying Lemma~\ref{lem:sr-phase} to $P_{\mathrm{ac}}(L_{q_0})f$ gives
	\begin{align}\label{eq:sr-strong}
		\lim_{t\to\pm\infty}\|T_\pm(t)f\|_2=0\qquad\text{for every } f\in L^2_+\,.
	\end{align}
	Taking $f=C_+q_0$ proves the assertion.
\end{proof}

\begin{proof}[Proof for $s>0$]
	We deduce convergence in $H^s$ from the $L^2$ convergence just proved. Let $n:=\lfloor s\rfloor+1$, so that $n-1\leq s<n$. We use the interpolation inequality
	\begin{align}\label{eq:sr-interpolation}
		\|v\|_{H^s}\leq\|v\|_2^{1-s/n}\|v\|_{H^n}^{s/n}\,,\qquad v\in H^n\,.
	\end{align}

	\emph{Step 1.} By~\eqref{eq:timeLaxidentities},
	\begin{align*}
		\|L_{q(t)}^kC_+q(t)\|_2=\|L_{q_0}^kC_+q_0\|_2\,,\qquad 0\leq k<n\,.
	\end{align*}
	Applying~\eqref{eq:sr-graph} successively, we obtain a uniform bound on $q(t)$ in $H^{n-1}$. Thus, uniformly in $t$,
	\begin{align*}
		\dom L_{q(t)}^n=H^n_+\,,\qquad \|v\|_{H^n}\asymp\|v\|_2+\|L_{q(t)}^nv\|_2\,,\qquad v\in H^n_+\,.
	\end{align*}

	For $q_{\mathrm{sol}}(0)$ the spectral measure in \eqref{eqn:Cqspectralmeasure} is supported in a bounded subset of $(-\infty,0]$. Thus $C_+q_{\mathrm{sol}}(0)$ belongs to the domain of every power of $L_{q_{\mathrm{sol}}(0)}$, and the same argument gives uniform bounds on $q_{\mathrm{sol}}(t)$ in $H^k$ for every integer $k\geq0$.

	\medskip
	\emph{Step 2.} We consider the first term on the right side of \eqref{eq:sr-modified}. We give the estimate for $\phi_{j,t}$. The same argument applies to $\phi^{\mathrm{sol}}_{j,t}$. By \eqref{eq:sr-graph}, orthogonality and \eqref{eq:eigennormalisationL2}, we have, uniformly in $t$ and the index set $E$,
	\begin{align}\label{eq:sr-sobolev-tail}
		\Bigl\|\sum_{j\in E}\phi_{j,t}\Bigr\|_{H^n}^2&\lesssim\sum_{j\in E}(1+|\lambda_j|^{2n})\|\phi_{j,t}\|_2^2\lesssim\sum_{j\in E}|\lambda_j|\,.
	\end{align}
	Here we used that the negative eigenvalues are bounded. For infinite $E$, apply the finite-set estimate to differences of partial sums and use $\sum_{j\geq1}|\lambda_j|<\infty$. The partial sums are then Cauchy in $H^n$ and their limit agrees with the $L^2$ sum. Applying~\eqref{eq:sr-sobolev-tail} to both families with $E$ the full index set gives a uniform $H^n$ bound on the difference in~\eqref{eq:sr-pp}. By \eqref{eq:sr-interpolation} it therefore tends to zero in $H^s$.

	\medskip
	\emph{Step 3.} We now show that
	\[
		\lim_{t\to\pm\infty}\|T_\pm(t)f\|_{H^s}=0\qquad\text{for every }f\in H^s_+\,.
	\]
	For $f\in H^n_+$, by \eqref{eq:timeLaxidentities}, \eqref{eq:diag2-current} and \eqref{eq:sr-wave-operators}, we have
	\begin{align*}
		L_{q(t)}^n U(t)P_{\mathrm{ac}}(L_{q_0})f&=U(t)P_{\mathrm{ac}}(L_{q_0})L_{q_0}^nf\,,\\
		D^n W_\pm f&=W_\pm L_{q_0}^nf\,.
	\end{align*}
	Since $U(t)$ is unitary and $W_\pm$ are contractions on $L^2_+$, \eqref{eq:sr-graph} gives, uniformly in $t$,
	\begin{align*}
		\|U(t)P_{\mathrm{ac}}(L_{q_0})f\|_{H^n}+\|W_\pm f\|_{H^n}&\lesssim\|f\|_2+\|L_{q_0}^nf\|_2\lesssim\|f\|_{H^n}\,.
	\end{align*}

	Multiplication by $a_{q_0}$ is bounded on $H^n$. Indeed, $|a_{q_0}|=1$ and
	\[
		\partial_x(a_{q_0}v)=a_{q_0}(\partial_x v+\ii q_0v)\,.
	\]
	For $1\leq k\leq n$ we have $\|q_0v\|_{H^{k-1}}\lesssim\|q_0\|_{H^{k-1}}\|v\|_{H^k}$ by Sobolev embedding for $k=1$ and the algebra property of $H^{k-1}$ for $k\geq2$. The assertion follows by induction.

	Since $\e^{\ii tD^2}$ is unitary on $H^n$, it follows that $T_\pm(t)$ are uniformly bounded from $H^n_+$ to $H^n$. For $f\in H^n_+$, applying \eqref{eq:sr-interpolation} to $T_\pm(t)f$ and using \eqref{eq:sr-strong} gives convergence to zero in $H^s$. By interpolation between $L^2_+$ and $H^n_+$ in the domain and between $L^2$ and $H^n$ in the range, we obtain
	\[
		\|T_\pm(t)f\|_{H^s}+\|W_\pm f\|_{H^s}\lesssim\|f\|_{H^s}\,,\qquad f\in H^s_+\,,
	\]
	uniformly in $t$. Density gives convergence for all $f\in H^s_+$. Taking $f=C_+q_0$ gives $u_\pm\in H^s_+$ and proves convergence of the second term in \eqref{eq:sr-modified}.
\end{proof}

\begin{remark}\label{rem:sr-tail}
	\leavevmode
	For any finite set $F$ of indices and $s\geq0$,
	\begin{align}\label{eq:sr-tail}
		\lim_{|t|\to\infty}\Bigl\|q_{\mathrm{sol}}(t)-\sum\nolimits_{j\in F}q_j(t)\Bigr\|_{H^s}^2=\sum_{j\notin F}\|q_j(0)\|_{H^s}^2\,.
	\end{align}
	Indeed, for $q_{\mathrm{sol}}$ we may take any integer $n>s$ in \eqref{eq:sr-sobolev-tail}. For fixed $j$, the choice $E=\{j\}$ gives a uniform $H^n$ bound on $\phi^{\mathrm{sol}}_{j,t}$. The same holds for $C_+q_j(t)$ since $q_j(t)$ is a translate of $q_j(0)\in H^n$. Hence \eqref{eq:sr-soliton} holds in $H^s$ by \eqref{eq:sr-interpolation}, and for finite $E\supset F$,
	\begin{align*}
		\limsup_{|t|\to\infty}\Bigl\|q_{\mathrm{sol}}(t)-\sum\nolimits_{j\in E}q_j(t)\Bigr\|_{H^s}\lesssim\biggl(\sum_{j\notin E}|\lambda_j|\biggr)^{1/2}\,.
	\end{align*}
	Since $q_j(t,x)=q_j(0,x+2t\lambda_j)$ and the velocities are distinct, the Riemann--Lebesgue lemma gives $\sclp[H^s]{q_j(t),q_k(t)}\to0$ for $j\ne k$. Applying this observation to the sum over $E\setminus F$ and letting $E$ increase to the full index set proves \eqref{eq:sr-tail}.

	For $s=0$ the right side is $4\pi\sum_{j\notin F}|\lambda_j|$. However, the infinite sum of the $q_j(t)$ need not belong to $L^2$. For instance, take $\lambda_j=-1/(2j^2)$ and $\gamma_j=\ii j^2$. For fixed $t$ and large $x$,
	\begin{align*}
		\sum_{j\geq1}q_j(t,x)=\sum_{j\geq1}\frac{2j^2}{(x-t/j^2)^2+j^4}\gtrsim\sum_{\sqrt{x}\leq j\leq2\sqrt{x}}\frac1x\gtrsim\frac1{\sqrt{x}}\,.
	\end{align*}
\end{remark}

\subsection{Distribution of mass}\label{sec:time-mass-distribution}

For bounded continuous $\chi$, Pan and Tian~\cite[Theorem~5.3 and (10.21)]{pan_tian_2026} give the corresponding limit for $|C_+q(t)|^2$ with spectral measure $\nu$. We give a short proof for $q(t)^2$ based on Lemma~\ref{lem:sr-velocity}.

\begin{corollary}\label{thm:intro-mass-distribution}
	Let $\nu$ denote the spectral measure for $L_{q_0}$ associated with $C_+q_0$. Then, for every bounded continuous function $\chi\colon\R\to\R$,
	\begin{align*}
		\lim_{|t|\to\infty}\int_\R\chi(x/t)q(t,x)^2\dd x=2\int_\R\chi(-2\lambda)\dd\nu(\lambda)\,.
	\end{align*}
	In particular,
	\begin{align*}
		\lim_{|t|\to\infty}\int_{xt<0}q(t,x)^2\dd x=\frac1\pi \, \|\beta\|_2^2\,,\qquad \lim_{|t|\to\infty}\int_{xt>0} q(t,x)^2\dd x=4\pi\sum_{j\geq1}|\lambda_j|\,,
	\end{align*}
	and, for every $\ell(t)\geq0$ such that $\ell(t)/|t|\to0$ as $|t|\to\infty$,
	\begin{align*}
		\lim_{|t|\to\infty}\int_{|x|\leq\ell(t)}q(t,x)^2\dd x=0\,.
	\end{align*}
\end{corollary}

\begin{proof}
	Let $\chi\colon\R\to\R$ be a bounded measurable function that is continuous at $-2\lambda_j$ for every $\lambda_j<0$. By Lemma~\ref{lem:zero-source}, $C_+q_0\perp\ker L_{q_0}$. Since $C_-q(t)\perp L^2_+$, \eqref{eq:sr-velocity} gives
	\begin{align*}
		\int_\R\chi(x/t)q(t,x)^2\dd x&=2\re\sclp{\chi(x/t)C_+q(t),q(t)}\\
		&=2\re\sclp{U(t)\chi(-2L_{q_0})C_+q_0,C_+q(t)}+o(1)\\
		&=2\sclp{\chi(-2L_{q_0})C_+q_0,C_+q_0}+o(1)\\
		&=2\int_\R\chi(-2\lambda)\dd\nu(\lambda)+o(1)\,.
	\end{align*}
	The characteristic functions of the two half-lines satisfy the assumptions on $\chi$ in Lemma~\ref{lem:sr-velocity}. The corresponding limits follow from \eqref{eqn:Cqspectralmeasure}. Since $|b|=|\beta|$, they are the same for $\mathscr S$ and $\mathscr S_0$.

	For the last assertion we choose $\delta>0$ distinct from the velocities $-2\lambda_j$. Then
	\begin{align*}
		\limsup_{|t|\to\infty}\int_{|x|\leq\ell(t)}q(t,x)^2\dd x\leq2\nu([-\delta/2,\delta/2])\,.
	\end{align*}
	Letting $\delta\downarrow0$ and using $\nu(\{0\})=0$ completes the proof.
\end{proof}

\subsection*{Acknowledgement}
The second author is grateful to P.~G\'erard for his remark that the soliton resolution result should extend to $H^s$ for all $s\geq 0$.

\subsection*{Funding}
Partial support was provided through the German Research Foundation grants EXC-2111-390814868 and TRR 352-Project-ID 470903074 (R.L.F. \& L.R.), by the European Research Council (ERC) under the European Union’s Horizon 2020 research and innovation programme (grant agreement No. 101097172 – GEOEDP, L.R.) and from OpenAI through the ChatGPT for Academic Researchers program (R.L.F. \& L.R.).	

\subsection*{Use of AI} 
This project began over two years ago. We initially developed the forward scattering theory under $L^1\cap L^2$ assumptions. The use of a phase factor $a$ to treat the $L^2$ problem and a first solution of the inverse problem were developed by GPT-6 Astra under the guidance of the authors in early October. The arguments were further simplified, and the manuscript written and structured, with assistance from the model. The authors take full responsibility for the final version of the paper.
\par

\end{document}